\documentclass[12pt]{article}
\usepackage[T1]{fontenc}
\usepackage{fouriernc}
\usepackage{amsmath,amssymb,amsthm,amsfonts}
\usepackage{xcolor}
\usepackage{array}
\usepackage{longtable}
\usepackage{enumitem}
\usepackage[paperwidth=595.276bp,paperheight=841.89bp,left=72bp,right=72bp,top=72bp,bottom=72bp,headsep=20bp,footskip=36bp]{geometry}
\usepackage{fancyhdr}
\usepackage{caption,booktabs}
\usepackage{cite}
\usepackage{etoolbox}
\usepackage[hidelinks]{hyperref}

\fancypagestyle{plain}{\fancyhf{}\fancyfoot[C]{\thepage}}
\makeatletter
\def\@dnfnsymbol#1{\ensuremath{\ifcase#1\or *\or \dagger\or \ddagger\or
  \mathsection\or \mathparagraph\or \|\or **\or \dagger\dagger\or \ddagger\ddagger\or
  \mathsection\mathsection\or \mathparagraph\mathparagraph\or ***\or
  \dagger\dagger\dagger\else\@ctrerr\fi}}
\renewcommand{\thefootnote}{\@dnfnsymbol\c@footnote}
\patchcmd{\@maketitle}{\vskip 2em}{\vskip -1.5em}{}{}
\makeatother

\setlist[enumerate,1]{label={\rm (\Alph*)},ref={\rm (\Alph*)},leftmargin=2.4em,itemsep=1pt,topsep=3pt}
\setlist[enumerate,2]{label={\rm (\roman*)},ref={\rm (\roman*)},leftmargin=2.2em,itemsep=0pt,topsep=1pt}
\newenvironment{steps}{\begin{enumerate}[label={\rm (\arabic*)},ref={\rm (\arabic*)}]}{\end{enumerate}}

\theoremstyle{plain}
\newtheorem{theorem}{Theorem}
\newtheorem{lemma}[theorem]{Lemma}
\newtheorem{proposition}[theorem]{Proposition}
\newtheorem{corollary}[theorem]{Corollary}
\theoremstyle{definition}
\newtheorem{remark}[theorem]{Remark}
\newtheorem{definition}[theorem]{Definition}
\newtheorem{example}[theorem]{Example}

\newtheorem*{theoremA}{Theorem A}
\newtheorem*{theoremB}{Theorem B}
\newtheorem*{theoremC}{Theorem C}

\newcommand{\C}{\mathbb{C}}
\newcommand{\Z}{\mathbb{Z}}
\newcommand{\Der}{\operatorname{Der}}
\newcommand{\Aut}{\operatorname{Aut}}
\newcommand{\QDer}{\operatorname{QDer}}
\newcommand{\QAut}{\operatorname{QAut}}
\newcommand{\Stab}{\operatorname{Stab}}
\newcommand{\supp}{\operatorname{supp}}
\newcommand{\wid}{\operatorname{w}}
\newcommand{\img}{\operatorname{im}}
\newcommand{\ad}{\operatorname{ad}}
\newcommand{\id}{\mathrm{id}}
\newcommand{\WW}{\mathcal W(a,b)}
\newcommand{\Wm}{\mathcal W(a,-1)}
\newcommand{\Wu}[1]{\mathcal W_{#1}(a,-1)}
\newcommand{\Lp}{\C[t^{\pm1}]}
\newcommand{\Witt}{\mathbf W}
\newcommand{\I}{\mathcal I}
\newcommand{\DI}{D_{\mathcal I}}
\newcommand{\Nn}{\mathfrak N}
\newcommand{\Oo}{\mathfrak O}
\newcommand{\Ee}{\mathfrak E}
\newcommand{\Uu}{\mathfrak U}
\newcommand{\U}{\mathbb U}

\newcommand{\doi}[1]{\href{https://doi.org/#1}{doi:\detokenize{#1}}}
\newcommand{\arxiv}[1]{\href{https://arxiv.org/abs/#1}{arXiv:#1}}
\renewcommand{\arraystretch}{1.22}
\allowdisplaybreaks
\begin{document}

\title{Transposed $\delta$-Poisson structures on\\ 
the Witt-type algebras $\mathcal{W}(a,b)$
\footnote{Corresponding author: Ivan Kaygorodov.}
\footnote{The work is supported by FCT 2023.08031.CEECIND and UID/00212/2025.
The original concept, theoretical framework, and primary results were developed by the authors; while Aristotle (https://aristotle.harmonic.fun/) acted as a non-human research assistant, assisting in error verification, proof simplification and formal verification in Lean. The complete Lean~4 formalization of the results of this paper is available at \url{https://github.com/ivan8kaygorodov/WabLean}.}}
\author{Ivan Kaygorodov\footnote{CMA-UBI, University of Beira Interior, Covilh\~a, Portugal;
\ \texttt{kaygorodov.ivan@gmail.com}},
Roman Lubkov\footnote{Saint Petersburg State University, Saint Petersburg, Russia;
\ \texttt{RomanLubkov@yandex.ru}},
and Ilya Shiringovskiy\footnote{Saint Petersburg State University, Saint Petersburg, Russia;
\ \texttt{shiringovskiy@gmail.com}}}
\date{}
\maketitle

\begin{abstract}
We study transposed $\delta$-Poisson structures on the Witt-type Lie algebras $\mathcal{W}(a,b)$, that is, on the semi-direct products of the Witt algebra with its modules of tensor densities. All such structures were found earlier; each of them is given by a finitely supported sequence of structure constants in the standard basis $\{L_n,I_n\}_{n\in\mathbb{Z}}$. We find when two such structures give isomorphic algebras and present a list of normal forms of these algebras. We describe the quasi-automorphisms and the automorphisms of the Lie algebras $\mathcal{W}(a,b)$. For every transposed $\delta$-Poisson algebra on $\mathcal{W}(a,b)$ we calculate its quasi-derivations, $\delta$-derivations, derivations, quasi-automorphisms, and automorphisms. Finally, we prove that neither the Lie algebras $\mathcal{W}(a,b)$ nor the transposed $\delta$-Poisson algebras on them have local or $2$-local derivations and automorphisms other than the usual ones.
\end{abstract}



\setcounter{tocdepth}{1}
\makeatletter
\patchcmd{\l@section}{\addvspace{1.0em \@plus\p@}}{\addvspace{0.3em \@plus\p@}}{}{}
\makeatother
\tableofcontents

\newpage
\phantomsection
\addcontentsline{toc}{section}{Introduction}
\section*{Introduction}

\noindent{\bf Transposed $\delta$-Poisson algebras.}
Transposed Poisson algebras were introduced by Bai, Bai, Guo, and Wu~\cite{bbgw23} as a dual version of Poisson algebras: a commutative associative product $\cdot$ and a Lie bracket $[\ ,\ ]$ on the same space are related by the identity
\begin{center}
$2\,z\cdot[x,y]=[z\cdot x,y]+[x,z\cdot y].$
\end{center}
Ferreira, Kaygorodov, and Lopatkin~\cite{fkl21} observed that this identity means that every multiplication operator $y\mapsto z\cdot y$ is a $\frac12$-derivation of the Lie algebra, and developed a method for the description of all transposed Poisson structures on a given Lie algebra by means of its $\frac12$-derivations. This method gave the transposed Poisson structures on Witt-type, generalized Witt, Block, Galilean, solvable, and not-finitely graded Witt-type algebras~\cite{kkh23w,kkh23g,klz23,aae24,kks25}. The classification of low-dimensional transposed Poisson algebras, bialgebras, and some generalizations of the variety of transposed Poisson algebras were studied in~\cite{lb24,sar24}; for a survey of results and open problems see~\cite{bfk24,k24}.
For $\delta\in\C$, an algebra $\bigl(L,\cdot,[\ ,\ ]\bigr)$ with a commutative associative product and a Lie bracket is called a \emph{transposed $\delta$-Poisson algebra}~\cite{aks26,det26} if
\begin{equation}\label{eq:TdP}
x\cdot[y,z]=\delta\bigl([x\cdot y,z]+[y,x\cdot z]\bigr);
\end{equation}
thus, transposed Poisson algebras are the transposed $\frac12$-Poisson algebras, and~\eqref{eq:TdP} says that every multiplication operator is a $\delta$-derivation of the Lie algebra. The notion of a $\delta$-derivation goes back to Filippov~\cite{fil99}; for some recent results on $\delta$-derivations see~\cite{zz25}. Both derivations and $\delta$-derivations are special cases of quasi-derivations (or generalized derivations), introduced by Leger and Luks~\cite{ll00}. Kaygorodov, Khudoyberdiyev, and Shermatova~\cite{kks26} described the quasi-derivations of the Witt algebra and of some related algebras and, as a consequence, all transposed $\delta$-Poisson structures on them.

\noindent{\bf The algebras $\WW$.}
Let $a,b\in\C$. The Lie algebra $\WW$ is the semi-direct product of the Witt algebra and its tensor density module $I(a,b)$; it has the basis $\{L_n,I_n\}_{n\in\Z}$ and the multiplication table
\begin{equation}\label{eq:bracket}
[L_n,L_m]=(n-m)L_{n+m},\qquad [L_n,I_m]=-(m+a+bn)I_{n+m},\qquad [I_n,I_m]=0 .
\end{equation}
The modules $I(a,b)$ are the modules of the intermediate series, which play an important role in the representation theory of the Virasoro algebra~\cite{mat92}; the corresponding extensions of the Virasoro algebra were studied by Ovsienko and Roger~\cite{or98}. Particular cases of $\WW$ are the centerless twisted Heisenberg--Virasoro algebra $\mathcal W(0,0)$~\cite{adkp88,bil03} and the centerless algebra $W(2,2)\cong\mathcal W(0,-1)$~\cite{zd09}. Derivations, biderivations, and quasi-derivations of $\WW$ were studied in~\cite{tan18,kks26}, and the transposed Poisson algebra $\mathcal W(a,-1)$ with the multiplication $L_n\cdot L_m=L_{n+m}$, $L_n\cdot I_m=I_{n+m}$ was considered in~\cite{ls26}.
By~\cite[Corollary~24]{kks26}, every non-zero transposed $\delta$-Poisson structure on $\WW$ is one of the following four products (we write only the non-zero products of basis elements; $\alpha_i,\beta_i\in\C$, and only finitely many of them are non-zero):

\begin{longtable}{lll}
{\rm (TP)} & $b=-1$, $\delta=\frac12$: & $L_n\cdot L_m=\sum\limits_i\alpha_iL_{n+m+i}+\sum\limits_i\beta_iI_{n+m+i}$,\quad $L_n\cdot I_m=\sum\limits_i\alpha_iI_{n+m+i}$;\\[2mm]
{\rm (D)} & $b\neq\pm1$, $\delta=\frac1{1-b}$: & $L_n\cdot L_m=\sum\limits_i\beta_iI_{n+m+i}$;\\[2mm]
{\rm (S)} & $b=1$, $\delta=1$: & $L_n\star L_m=\sum\limits_i(n+m+i+a)\beta_iI_{n+m+i}$;\\[2mm]
{\rm (Z)} & $b=1$, $a\in\Z$, $\delta=0$: & $I_{-a}\circ I_{-a}=w$, where $w\in\WW$.
\end{longtable}

\noindent
Local and $2$-local derivations and automorphisms go back to Kadison~\cite{kad90} and \v{S}emrl~\cite{sem97}; they were studied for many classes of Lie algebras~\cite{ak16,akr15,cw15}.

\noindent{\bf Main results.}
In the present paper we finish the study of the transposed $\delta$-Poisson structures on $\WW$. To make the formulas shorter, a finitely supported sequence $(\alpha_i)_{i\in\Z}$ is written as the Laurent polynomial $\sum_i\alpha_it^i$. The main results of the paper are summarized below.

\begin{theoremA}[Theorems~\ref{thm:iso}, \ref{thm:normalB}, \ref{thm:typeIII}, \ref{thm:classcirc}, and~\ref{thm:classification}]
Two transposed $\delta$-Poisson algebras on $\WW$ with products of the same type are isomorphic if and only if their parameters $(\alpha_i,\beta_i)$, resp. $w$, lie in the same orbit of an explicit action of the group $\Aut\WW$. Every transposed $\delta$-Poisson algebra on $\WW$ is isomorphic to exactly one algebra from the explicit list of Theorem~\ref{thm:classification}. In particular, for $a\notin\Z$ the transposed $1$-Poisson algebras $\bigl(\mathcal W(a,0),\cdot\bigr)$ and $\bigl(\mathcal W(a,1),\star\bigr)$ with the same sequence $(\beta_i)$ are isomorphic.
\end{theoremA}

\begin{theoremB}[Theorems~\ref{thm:LieQAut}, \ref{thm:TPQDer}, \ref{thm:TPQAut}, \ref{thm:der-classes}, \ref{thm:aut-classes}, and Corollaries~\ref{cor:LieAut}, \ref{cor:TPdelta}, \ref{cor:TPAut}]
The quasi-automorphisms and the automorphisms of the Lie algebras $\WW$ are described explicitly. For $b=-1$, every quasi-automorphism of $\Wm$ is a pair $(R_{w^2}f,R_wf)$, where $f$ is an automorphism and $R_w$ is the multiplication by an invertible element $w$ with respect to the product $L_n\cdot L_m=L_{n+m}$, $L_n\cdot I_m=I_{n+m}$. For every transposed $\delta$-Poisson algebra on $\WW$, its quasi-derivations, $\delta$-derivations, derivations, quasi-automorphisms, and automorphisms are described explicitly.
\end{theoremB}

\begin{theoremC}[Theorems~\ref{thm:LieLocDer}, \ref{thm:TPLocDer}, \ref{thm:2locder}, \ref{thm:LieLocAut}, \ref{thm:TPLocAut}, and~\ref{thm:2locaut}]
The Lie algebras $\WW$ and all transposed $\delta$-Poisson algebras on them have no local or $2$-local derivations and automorphisms other than their derivations and automorphisms.
\end{theoremC}

\noindent{\bf Methods.}
All proofs are elementary and use only the basis $\{L_n,I_n\}_{n\in\Z}$ and the known description of quasi-derivations~\cite{kks26}. Conjugating quasi-derivations by a quasi-automorphism we again obtain quasi-derivations; comparing them with the list of~\cite{kks26}, we see that every quasi-automorphism preserves the abelian ideal spanned by $\{I_n\}_{n\in\Z}$. This reduces the description of quasi-automorphisms to the Witt algebra and to a short computation with structure constants. After that, the isomorphism problem becomes an orbit problem for an explicit action of $\Aut\WW$ on the sequences $(\alpha_i)$, $(\beta_i)$. For $b=-1$ the main step is a normal form lemma: one can subtract from $(\beta_j)$ any sequence $\bigl(-(j+a)\sum_ik_{j-i}\alpha_i\bigr)_j$, and the shortest representative supported in a fixed set of consecutive integers is unique. Finally, for local and $2$-local maps we use test elements of the form $L_n+L_m+\sum_jy_jI_j$ and $L_n+L_{n+1}+L_{n+2}+\sum_jy_jI_j$: the condition that a map agrees with a derivation (or an automorphism) at such an element gives a linear recurrence for a few unknown coefficients, and these recurrences are solved explicitly. In particular, our results agree with the description of the derivations and automorphisms of the transposed Poisson algebra $\Wu{(1,0)}$ obtained in~\cite{ls26}.

The paper is organized as follows. In Section~\ref{sec:prel} we fix the notation and collect the known results that we use. In Section~\ref{sec:lieaut} we describe the quasi-automorphisms and the automorphisms of $\WW$. Section~\ref{sec:iso} is devoted to the isomorphism problem. In Sections~\ref{sec:der} and~\ref{sec:aut} we describe the (quasi-)derivations and the (quasi-)automorphisms of all transposed $\delta$-Poisson algebras on $\WW$, and in Section~\ref{sec:local} we study their local and $2$-local derivations and automorphisms.

\newpage
\section{Preliminaries}\label{sec:prel}

All algebras and vector spaces are considered over the field of complex numbers $\C$.

\subsection{Definitions}

\begin{definition}\label{def:tdp}
Let $\delta\in\C$. A triple $\bigl(L,\cdot,[\ ,\ ]\bigr)$ is called a \emph{transposed $\delta$-Poisson algebra} if $(L,\cdot)$ is a commutative associative algebra, $\bigl(L,[\ ,\ ]\bigr)$ is a Lie algebra, and the identity~\eqref{eq:TdP} holds. Given a Lie algebra $\bigl(L,[\ ,\ ]\bigr)$, a commutative associative product $\cdot$ on $L$ satisfying~\eqref{eq:TdP} is called a \emph{transposed $\delta$-Poisson structure} on $L$. Transposed $\frac12$-Poisson algebras are called \emph{transposed Poisson algebras}.
\end{definition}

\begin{definition}\label{def:maps}
Let $\bigl(L,[\ ,\ ]\bigr)$ be a Lie algebra, possibly with an additional commutative associative product $\cdot$. By a multiplication of $L$ we mean each of the operations $[\ ,\ ]$ and $\cdot$.
\begin{enumerate}
\item A pair $(D,F)$ of linear maps is a \emph{quasi-derivation} if $D(x* y)=F(x)* y+x* F(y)$ for every multiplication $*$ of $L$; a linear map $d$ is a \emph{derivation} if $(d,d)$ is a quasi-derivation.
\item Let $\delta\in\C$. A linear map $\varphi$ is a \emph{$\delta$-derivation} if $\varphi(x* y)=\delta\bigl(\varphi(x)* y+x* \varphi(y)\bigr)$ for every multiplication $*$ of $L$.
\item A pair $(\mathsf A,F)$ of bijective linear maps is a \emph{quasi-automorphism} if $\mathsf A(x* y)=F(x)* F(y)$ for every multiplication $*$ of $L$; a linear map $f$ is an \emph{automorphism} if $(f,f)$ is a quasi-automorphism. Two transposed $\delta$-Poisson algebras $\bigl(L,\cdot,[\ ,\ ]\bigr)$ and $\bigl(L,\cdot',[\ ,\ ]\bigr)$ with the same Lie bracket are isomorphic if there is an automorphism $f$ of $\bigl(L,[\ ,\ ]\bigr)$ such that $f(x\cdot y)=f(x)\cdot'f(y)$.
\item A linear map $\Delta$ is a \emph{local derivation} $($resp. \emph{local automorphism}$)$ if for every $x\in L$ there is a derivation $($resp. an automorphism$)$ $g_x$ such that $\Delta(x)=g_x(x)$.
\item A map $\Delta$ $($not necessarily linear$)$ is a \emph{$2$-local derivation} $($resp. \emph{$2$-local automorphism}$)$ if for all $x,y\in L$ there is a derivation $($resp. an automorphism$)$ $g_{x,y}$ such that $\Delta(x)=g_{x,y}(x)$ and $\Delta(y)=g_{x,y}(y)$.
\end{enumerate}
\end{definition}

For $\delta\neq0$, a linear map $\varphi$ is a $\delta$-derivation if and only if $(\delta^{-1}\varphi,\varphi)$ is a quasi-derivation; and a product $\cdot$ satisfies~\eqref{eq:TdP} if and only if all multiplication operators $y\mapsto x\cdot y$ are $\delta$-derivations of the Lie algebra. We denote by $\QDer$ and $\QAut$ the sets of quasi-derivations and quasi-automorphisms.

\subsection{The algebras $\WW$ and the notation}
Let $\WW$ be the Lie algebra with the multiplication table~\eqref{eq:bracket}. The subspace $\I={\rm span}\{I_n\}_{n\in\Z}$ is an abelian ideal of $\WW$, and the quotient $\WW/\I$ is the Witt algebra $\Witt$ with the basis $\{L_n\}_{n\in\Z}$ and the multiplication $[L_n,L_m]=(n-m)L_{n+m}$.

\medskip
\noindent{\bf Sequences and Laurent polynomials.}
We shall write finitely supported sequences of complex numbers as Laurent polynomials: a sequence $(P_i)_{i\in\Z}$ is written as $P=\sum_iP_it^i\in\Lp$, and $P_i$ always denotes the coefficient of $t^i$ in $P$. For $P\neq0$ we put
\begin{center}
$\supp P=\{i:P_i\neq0\}$,\quad $\deg^+P=\max\supp P$,\quad $\deg^-P=\min\supp P$,\quad $\wid(P)=\deg^+P-\deg^-P$;
\end{center}
the number $\wid(P)$ is called the \emph{width} of $P$, and $P$ is a \emph{monomial} if $\wid(P)=0$. For $J\subset\Z$ we put $\Lp_J={\rm span}\{t^j:j\in J\}$. By $\U_n$ we denote the group of $n$-th roots of unity $(n\geq1)$, and $\U_0=\C^*$. For $c\in\C$ let $D_c$ be the linear map
\begin{center}
$D_c\colon\Lp\to\Lp,\qquad D_c(t^n)=(n+c)t^n$;
\end{center}
then $D_0=t\frac{d}{dt}$ is a derivation of $\Lp$, $D_c=D_0+c\,\id$, and
\begin{equation}\label{eq:Dc-Leibniz}
D_c(PQ)=D_0(P)\,Q+P\,D_c(Q)\qquad(P,Q\in\Lp).
\end{equation}
The map $D_c$ is bijective if $c\notin\Z$; if $c\in\Z$, then $\ker D_c=\C t^{-c}$ and $\img D_c=\{P:P_{-c}=0\}$. For $\varepsilon\in\{\pm1\}$ and $\gamma\in\C^*$ we put $\phi_{\varepsilon,\gamma}(P)(t)=P(\gamma t^{\varepsilon})$, i.e. $\phi_{\varepsilon,\gamma}(t^n)=\gamma^nt^{\varepsilon n}$.

\medskip
\noindent{\bf Elements of $\WW$.}
An element $x=\sum_nx_nL_n+\sum_ny_nI_n$ of $\WW$ is written as $x=P+Q\eta$, where $P=\sum_nx_nt^n$ and $Q=\sum_ny_nt^n$; thus $L_n=t^n$ and $I_n=t^n\eta$. We call $P$ the \emph{Witt part} and $Q$ the \emph{$\I$-part} of $x$. In this notation the multiplication table~\eqref{eq:bracket} becomes
\begin{equation}\label{eq:bracketA}
[P+Q\eta,\,P'+Q'\eta]=\bigl(D_0(P)P'-PD_0(P')\bigr)+\bigl(P'D_a(Q)-PD_a(Q')+b\,D_0(P')Q-b\,D_0(P)Q'\bigr)\eta ;
\end{equation}
for example, $[t^n,t^m\eta]=-(m+a+bn)t^{n+m}\eta$, which is $[L_n,I_m]=-(m+a+bn)I_{n+m}$. For $a\in\Z$ we denote by $\varepsilon_a(x)=y_{-a}$ the coefficient of $I_{-a}$ in $x$. Let us mention the following simple properties of $\WW$.

\begin{lemma}\label{lem:basic}
The following statements hold.
\begin{enumerate}
\item $\WW\cong\mathcal W(a+k,b)$ for every $k\in\Z$, via $L_n\mapsto L_n$, $I_m\mapsto I_{m-k}$.
\item $\WW$ is perfect unless $b=1$ and $a\in\Z$; in the latter case $[\WW,\WW]=\ker\varepsilon_a$.
\item The center of $\WW$ is $\C I_{-a}$ if $b=0$ and $a\in\Z$, and it is zero otherwise.
\end{enumerate}
\end{lemma}

\begin{proof}
Statement {\rm (A)} is~\cite[Lemma~19]{kks26}; it is checked directly by~\eqref{eq:bracket}.
For $k\neq0$ we have $L_k=\frac1k[L_k,L_0]$; moreover, $L_0=\frac12[L_1,L_{-1}]$, and $I_m=-\frac1{m+a}[L_0,I_m]$ if $m+a\neq0$.
If $a\in\Z$, then $[L_1,I_{-a-1}]=(1-b)I_{-a}$; this gives {\rm (B)} for $b\neq1$.
If $b=1$ and $a\in\Z$, then $[L_n,I_{-a-n}]=0$ for all $n$, so $\varepsilon_a$ vanishes on the products of basis elements, and $[\WW,\WW]=\ker\varepsilon_a$.
Let now $z$ be a central element.
Since $[L_0,L_n]=-nL_n$ and $[L_0,I_m]=-(m+a)I_m$, we have $z=xL_0+yI_{-a}$, where $y=0$ if $a\notin\Z$.
Then $0=[L_1,z]=xL_1-by\,I_{1-a}$ gives $x=0$ and $by=0$.
Conversely, if $b=0$ and $a\in\Z$, then $[L_n,I_{-a}]=-bn\,I_{n-a}=0$, i.e., $I_{-a}$ is central.
This proves {\rm (C)} (for $a=0$ it is also noted in~\cite[Section~4]{kks26}).
\end{proof}

\medskip
\noindent{\bf The standard product.}
On the vector space $\WW$ we consider the commutative associative product
\begin{center}
$L_n\cdot L_m=L_{n+m}$,\qquad $L_n\cdot I_m=I_{n+m}$,\qquad $I_n\cdot I_m=0$,
\end{center}
that is, $(P+Q\eta)(P'+Q'\eta)=PP'+(PQ'+P'Q)\eta$. It has the identity element $L_0$, and the set of invertible elements is $\WW^\times=\{ct^{k}+Q\eta : c\in\C^*,\ k\in\Z,\ Q\in\Lp\}$. For $w\in\WW$ we denote by $R_w(x)=wx$ the multiplication by $w$; if $w=\sum_i\alpha_iL_i+\sum_i\beta_iI_i$, then
\begin{center}
$R_w(L_n)=\sum_i\alpha_iL_{n+i}+\sum_i\beta_iI_{n+i},\qquad R_w(I_n)=\sum_i\alpha_iI_{n+i}$.
\end{center}
For $b=-1$ the space $\Wm$ with the standard product is a transposed Poisson algebra~\cite{ls26}. We shall use the following identities.

\begin{lemma}\label{lem:Rw}
Let $b=-1$ and $u,w,x,y\in\Wm$. Then
\begin{center}
$2w[x,y]=[wx,y]+[x,wy]$,\qquad $[wx,wy]=w^2[x,y]$,\qquad $[u,wx]-w[u,x]=\bigl([u,w]-w[u,L_0]\bigr)x$.
\end{center}
\end{lemma}
\begin{proof}
All three identities are bilinear (resp. quadratic) in the arguments and are checked directly by~\eqref{eq:Dc-Leibniz} and~\eqref{eq:bracketA}. For instance, for $u=t^n$, $w=t^i\eta$ and $x=t^m$ both sides of the third identity are equal to $-(i+a)\,t^{n+m+i}\eta$.
\end{proof}

In particular, for $b=-1$ every operator $R_w$ is a $\frac12$-derivation of $\Wm$.

\subsection{Known results}
In this subsection we recall the results of~\cite{kks26} that will be used below. Let $\DI$ be the derivation $\DI(L_n)=0$, $\DI(I_n)=I_n$, and let $\Oo=\Oo_{a,b}$ be the following space of linear maps vanishing on $\I$ (it is zero if $a\notin\Z$ or $b\notin\{0,1,2\}$):
\begin{center}
\begin{tabular}{lll}
$b=0$, $a\in\Z$: & $\Oo={\rm span}\{O_1,O_2\}$, & $O_1(L_n)=I_{n-a}$, \ $O_2(L_n)=nI_{n-a}$;\\
$b=1$, $a\in\Z$: & $\Oo=\C\, O_3$, & $O_3(L_n)=n^2I_{n-a}$;\\
$b=2$, $a\in\Z$: & $\Oo=\C\, O_4$, & $O_4(L_n)=n^3I_{n-a}$.
\end{tabular}
\end{center}

\begin{theorem}[{see~\cite[Proposition~20]{kks26} and~\cite{tan18}}]\label{thm:LieDer}
$\Der\WW=\ad\WW\oplus\C\DI\oplus\Oo$. In particular, $\Der\Wm=\{\ad z+\nu\DI: z\in\Wm,\ \nu\in\C\}$.
\end{theorem}

We put $\Nn=\ad\I+\Oo$. It is easy to see that $\Nn$ is exactly the space of derivations $N$ of $\WW$ with $N(\WW)\subset\I$ and $N(\I)=0$; in particular, $N^2=0$ and $\bigl[N(x),N(y)\bigr]=0$ for all $N\in\Nn$. In the notation above, for $k\in\Lp$ we have
\begin{equation}\label{eq:adk}
\ad(k\eta)(P+Q\eta)=\bigl(PD_a(k)+b\,D_0(P)k\bigr)\eta,\qquad\text{i.e.}\qquad [I_i,L_n]=(i+a+bn)I_{n+i}.
\end{equation}

\begin{theorem}[{see~\cite[Proposition~20]{kks26} and~\cite{fkl21}}]\label{thm:half}
A linear map $\varphi$ is a $\frac12$-derivation of $\Wm$ if and only if $\varphi=R_w$ for some $w\in\Wm$; in that case $w=\varphi(L_0)$. For $b\neq-1$, the $\frac12$-derivations of $\WW$ are the maps $c\,\id$, $c\in\C$.
\end{theorem}

\begin{theorem}[{see~\cite[Theorem~7]{kks26}}]\label{thm:WittQDer}
A pair $(D,F)$ of linear maps is a quasi-derivation of the Witt algebra if and only if $F=\ad p+R_v$ and $D=\ad p+2R_v$ for some $p,v\in\Lp$; here $R_v(L_n)=\sum_iv_iL_{n+i}$.
\end{theorem}

To describe the quasi-derivations of $\WW$, for $v,K\in\Lp$ we define the linear maps
\begin{center}
\begin{tabular}{lll}
$R'_v(L_n)=\sum_iv_iL_{n+i}$, & $R'_v(I_n)=-b\sum_iv_iI_{n+i}$; &\\
$T_v(L_n)=2\sum_iv_iL_{n+i}$, & $T_v(I_n)=(1-b)\sum_iv_iI_{n+i}$; &\\
$R_{K\eta}(L_n)=\sum_iK_iI_{n+i}$, & $R_{K\eta}(I_n)=0$. &
\end{tabular}
\end{center}
Note that $R_{K\eta}$ is the multiplication by $K\eta$ with respect to the standard product, and for $b=-1$ we have $R'_v=R_v$ and $T_v=2R_v$. We also need the following \emph{exceptional pairs} $(\Xi',\Xi)$ of linear maps (here $K,w\in\Lp$; the maps are zero on the basis elements that are not mentioned).

{\small
\begin{longtable}{p{0.22\linewidth}p{0.71\linewidth}}
\toprule
case & the pair $(\Xi',\Xi)$\\
\midrule
\endfirsthead
\toprule
case & the pair $(\Xi',\Xi)$\\
\midrule
\endhead
\bottomrule
\endfoot
{\rm (E1)} $b=0$ & $\mathfrak p_0(K)$: \ $\Xi'(L_n)=\sum_i(n+i+a)K_iI_{n+i}$, \ $\Xi(L_n)=\sum_inK_iI_{n+i}$\\
{\rm (E2)} $b=0$, $a\notin\Z$ & $\mathfrak a(K)$: \ $\Xi'=0$, \ $\Xi(L_n)=\sum_i\frac{K_i}{n+i+a}I_{n+i}$;\\
& $\mathfrak q_0(w)$: \ $\Xi'(I_n)=\sum_iw_iI_{n+i}$, \ $\Xi(I_n)=\sum_i\frac{n+a}{n+i+a}w_iI_{n+i}$\\
{\rm (E3)} $b=0$, $a\in\Z$ & $(0,\Phi)$, where $\Phi\colon\WW\to\C I_{-a}$ is any linear map\\
{\rm (E4)} $b=1$ & $\mathfrak p_1(K)$: \ $\Xi'(L_n)=\sum_in(n+i+a)K_iI_{n+i}$, \ $\Xi(L_n)=\sum_in^2K_iI_{n+i}$\\
{\rm (E5)} $b=1$, $a\notin\Z$ & $\mathfrak q_1(w)$: \ $\Xi'(I_n)=\sum_i\frac{n+i+a}{n+a}w_iI_{n+i}$, \ $\Xi(I_n)=\sum_iw_iI_{n+i}$\\
{\rm (E6)} $b=1$, $a\in\Z$ & $(\Phi',0)$, where $\Phi'(x)=\varepsilon_a(x)\,u$ for some $u\in\WW$\\
{\rm (E7)} $b=2$ & $\mathfrak p_2(K)$: \ $\Xi'(L_n)=\sum_i(n-1)(n+i+a)(n+i+a+1)K_iI_{n+i}$,\\
& \phantom{$\mathfrak p_2(K)$:} \ $\Xi(L_n)=\sum_in(n-1)(n+i+a+1)K_iI_{n+i}$
\end{longtable}}

\noindent Let $\Ee_{a,b}$ be the span of the pairs listed for the given $(a,b)$; in particular, $\Ee_{a,b}=0$ for $b\notin\{0,1,2\}$.
The description of~\cite[Theorem~23]{kks26} is given for $a=0$ if $a\in\Z$, and the general case reduces to it by Lemma~\ref{lem:basic}{\rm (A)}.
Moreover, \cite[Theorem~23]{kks26} lists the maps $F$, while we need the pairs $(D,F)$; in particular, the pairs {\rm (E6)} with $F=0$ do not appear in its formulation: they exist since $\mathcal W(a,1)$ is not perfect for $a\in\Z$, see Lemma~\ref{lem:basic}{\rm (B)} and the proof of~\cite[Theorem~23]{kks26}.

\begin{theorem}[{see~\cite[Theorem~23]{kks26}}]\label{thm:LieQDer}
A pair $(D,F)$ of linear maps is a quasi-derivation of $\WW$ if and only if
\begin{center}
$D=d+T_v+(1-b)R_{K\eta}+\Xi',\qquad F=d+R'_v+R_{K\eta}+\Xi$
\end{center}
for some $d\in\Der\WW$, $v,K\in\Lp$, and $(\Xi',\Xi)\in\Ee_{a,b}$. In particular, the following statements hold.
\begin{enumerate}
\item A pair $(D,F)$ is a quasi-derivation of $\Wm$ if and only if $F=\ad z+\nu\DI+R_w$ and $D=\ad z+\nu\DI+2R_w$ for some $z,w\in\Wm$ and $\nu\in\C$; this decomposition is unique, and $w=(D-F)(L_0)$.
\item For $b\notin\{-1,0,1,2\}$, every quasi-derivation of $\WW$ is of the form $\bigl(d+T_v+(1-b)R_{K\eta},\ d+R'_v+R_{K\eta}\bigr)$.
\end{enumerate}
\end{theorem}

\begin{corollary}[{see~\cite{kks26}}]\label{cor:LieDelta}
Let $\delta\in\C$. A linear map $\varphi$ is a $\delta$-derivation of $\WW$ if and only if one of the following holds:
\begin{enumerate}
\item $\delta=1$ and $\varphi\in\Der\WW$;
\item $\delta=\frac12$, and $\varphi=R_w$ $(w\in\Wm)$ if $b=-1$, resp. $\varphi=c\,\id$ $(c\in\C)$ if $b\neq-1$;
\item $b\notin\{0,\pm1\}$, $\delta=\frac1{1-b}$, and $\varphi=R_{K\eta}$ $(K\in\Lp)$;
\item $b=1$, $a\in\Z$, $\delta=0$, and $\varphi(x)=\varepsilon_a(x)\,u$ $(u\in\WW)$;
\item $\varphi=0$.
\end{enumerate}
\end{corollary}

Now we can formulate the description of the transposed $\delta$-Poisson structures on $\WW$ obtained in~\cite[Corollary~24]{kks26} (for $a\in\Z$ the case of~\cite{kks26} is reduced to our case by Lemma~\ref{lem:basic}(A)).

\begin{theorem}[{see~\cite[Corollary~24]{kks26}}]\label{thm:TdPstructures}
Let $a,b,\delta\in\C$. A non-zero product on $\WW$ is a transposed $\delta$-Poisson structure if and only if it is one of the following products (we give the non-zero products of basis elements and the same products in the notation $x=P+Q\eta$, $y=P'+Q'\eta$):
\begin{enumerate}
\item $b\neq1$, $\delta=\frac1{1-b}$, and $\cdot=\cdot_u$ for some non-zero $u=A+B\eta$, where $A=0$ if $b\neq-1$:
\begin{center}
$L_n\cdot_u L_m=\sum_iA_iL_{n+m+i}+\sum_iB_iI_{n+m+i}$,\qquad $L_n\cdot_u I_m=\sum_iA_iI_{n+m+i}$,\qquad $x\cdot_uy=uxy$;
\end{center}
for $b\neq-1$ we write $\cdot_B=\cdot_{B\eta}$, so that $L_n\cdot_BL_m=\sum_iB_iI_{n+m+i}$ and $x\cdot_By=BPP'\eta$;
\item $b=1$, $\delta=1$, and $\cdot=\star_B$ for some non-zero $B\in\Lp$:
\begin{center}
$L_n\star_BL_m=\sum_i(n+m+i+a)B_iI_{n+m+i}$,\qquad $x\star_By=D_a(BPP')\eta$;
\end{center}
\item $b=1$, $a\in\Z$, $\delta=0$, and $\cdot=\circ_w$ for some non-zero $w\in\WW$:
\begin{center}
$I_{-a}\circ_wI_{-a}=w$,\qquad $x\circ_wy=\varepsilon_a(x)\varepsilon_a(y)\,w$.
\end{center}
\end{enumerate}
The parameters are uniquely determined by the product: $u=L_0\cdot_uL_0$ and $w=I_{-a}\circ_wI_{-a}$, while $B$ is determined by the two elements $L_0\star_BL_0=D_a(B)\eta$ and $L_0\star_BL_1=D_a(tB)\eta$.
\end{theorem}

For $b=-1$ and $u=A+B\eta$ we denote by $\Wu{u}=\Wu{(A,B)}$ the transposed Poisson algebra $(\Wm,\cdot_u)$; note that $\cdot_B=\cdot_{B\eta}$, i.e. $(\Wm,\cdot_B)=\Wu{(0,B)}$, and $\Wu{(1,0)}$ is the transposed Poisson algebra of~\cite{ls26}. The product $\cdot_u$ is unital if and only if $u\in\Wm^\times$; in this case $u^{-1}$ is the identity element. For $\delta$ different from the values listed in Theorem~\ref{thm:TdPstructures}, the only transposed $\delta$-Poisson structure on $\WW$ is the zero product; the automorphisms, derivations, and related maps of the corresponding algebra are those of the Lie algebra $\WW$.

\section{Quasi-automorphisms and automorphisms of $\WW$}\label{sec:lieaut}

In this section we describe the quasi-automorphisms and the automorphisms of the Lie algebras $\WW$. The idea is simple: conjugating quasi-derivations by a quasi-automorphism we again obtain quasi-derivations, and the known description of quasi-derivations (Theorem~\ref{thm:LieQDer}) shows that every quasi-automorphism preserves the ideal $\I$. This reduces the problem to the Witt algebra and to the action on $\I$, where everything can be computed in the basis.

\begin{lemma}\label{lem:conj}
Let $(\mathsf A,F)$ be a quasi-automorphism of a Lie algebra $L$. Then the following statements hold.
\begin{enumerate}
\item The pair $(\mathsf A^{-1},F^{-1})$ is a quasi-automorphism; and if $(D,G)$ is a quasi-derivation of $L$, then $(\mathsf AD\mathsf A^{-1},FGF^{-1})$ is a quasi-derivation of $L$.
\item Let $H=F\mathsf A^{-1}$. Then $(\ad u\circ H,\ H\circ\ad u)$ is a quasi-derivation of $L$ for every $u\in L$.
\end{enumerate}
\end{lemma}
\begin{proof}
(A) The first assertion is obvious. For the second one, $\mathsf AD\mathsf A^{-1}[Fx,Fy]=\mathsf AD[x,y]=\mathsf A\bigl([Gx,y]+[x,Gy]\bigr)=[FGx,Fy]+[Fx,FGy]$, and $F$ is surjective.

(B) Write $u=Fu_0$, $x=Fx_0$, $y=Fy_0$. Then $H[x,y]=H\mathsf A[x_0,y_0]=F[x_0,y_0]$, and similarly $H[u,x]=F[u_0,x_0]$, $H[u,y]=F[u_0,y_0]$. Hence
\begin{center}
$\bigl[u,H[x,y]\bigr]=\mathsf A\bigl[u_0,[x_0,y_0]\bigr]$\quad and\quad $\bigl[H[u,x],y\bigr]+\bigl[x,H[u,y]\bigr]=\mathsf A\Bigl(\bigl[[u_0,x_0],y_0\bigr]+\bigl[x_0,[u_0,y_0]\bigr]\Bigr)$,
\end{center}
and the two expressions coincide by the Jacobi identity.
\end{proof}

The next lemma will be applied to the Witt algebra and to $\Wm$; in both cases $R_v$ denotes the multiplication by $v$ with respect to the standard product $L_nL_m=L_{n+m}$ $($and $L_nI_m=I_{n+m}$, $I_nI_m=0$ for $\Wm)$. Note that the span of $\{L_n\}_{n\in\Z}$ in $\Wm$ is closed under both multiplications and is the Witt algebra; hence the identities of Lemma~\ref{lem:Rw} hold in $\Witt$ as well.

\begin{lemma}\label{lem:commutant}
Let $L$ be either the Witt algebra $\Witt$ or $\Wm$, and let $H\colon L\to L$ be a linear map such that for every $u\in L$ the operator $\ad u\circ H-H\circ\ad u$ is equal to $R_v$ for some $v\in L$ $($depending on $u)$. Then $H=R_h$, where $h=H(L_0)$.
\end{lemma}
\begin{proof}
We consider the case $L=\Wm$; the case of $\Witt$ is contained in steps (1) and (2) below (with $\lambda_m=0$). By Lemma~\ref{lem:Rw}, $\ad u\circ R_h-R_h\circ\ad u=R_{[u,h]-h[u,L_0]}$; hence $K=H-R_{H(L_0)}$ also satisfies the hypothesis, and $K(L_0)=0$. Let $\bigl[u,K(x)\bigr]-K\bigl([u,x]\bigr)=v_ux$. Taking $x=L_0$ we obtain $v_u=-K\bigl([u,L_0]\bigr)$, that is,
\begin{equation}\label{eq:commutant}
\bigl[u,K(x)\bigr]-K\bigl([u,x]\bigr)=-K\bigl([u,L_0]\bigr)\,x\qquad(u,x\in\Wm).
\end{equation}
We show that $K=0$ by choosing suitable $u$ and $x$ in~\eqref{eq:commutant}.
\begin{steps}
\item Let $u=L_0$. Then $K$ commutes with $\ad L_0$. Since $[L_0,L_m]=-mL_m$ and $[L_0,I_m]=-(m+a)I_m$, the map $K$ preserves the eigenspaces of $\ad L_0$, i.e.
\begin{center}
$K(L_m)=\kappa_mL_m+\lambda_mI_{m-a}$,\qquad $K(I_m)=\rho_mI_m+\tau_mL_{m+a}$,
\end{center}
where $\lambda_m=\tau_m=0$ if $a\notin\Z$. Moreover, $\kappa_0=\lambda_0=0$, since $K(L_0)=0$.
\item Let $u=L_n$ and $x=L_m$. Since $[L_n,L_0]=nL_n$, the right-hand side of~\eqref{eq:commutant} is $-n(\kappa_nL_{n+m}+\lambda_nI_{n+m-a})$, and comparing the coefficients of $L_{n+m}$ and $I_{n+m-a}$ we get
\begin{center}
$(n-m)(\kappa_m-\kappa_{n+m})=-n\kappa_n$,\qquad $(n-m)(\lambda_m-\lambda_{n+m})=-n\lambda_n$.
\end{center}
The left-hand sides vanish for $m=n$; hence $\kappa_n=\lambda_n=0$ for all $n$, i.e. $K(L_m)=0$ for all $m$.
\item Let $u=L_n$ and $x=I_m$. Now the right-hand side of~\eqref{eq:commutant} is zero, and comparing the coefficients we get
\begin{center}
$(m+a-n)(\rho_m-\rho_{n+m})=0$,\qquad $(m+a-n)(\tau_m-\tau_{n+m})=0$\qquad for all $n,m\in\Z$.
\end{center}
Hence $\rho_m=\rho$ and $\tau_m=\tau$ do not depend on $m$ (if $n=m+a$, we pass from $m$ to $n+m$ through an intermediate index).
\item Let $u=I_k$. Then $[I_k,L_0]=(k+a)I_k$, and the right-hand side of~\eqref{eq:commutant} is $-(k+a)(\rho I_k+\tau L_{k+a})x$. For $x=I_m$, \eqref{eq:commutant} gives $\tau[I_k,L_{m+a}]=-(k+a)\tau I_{k+m+a}$, i.e. $(k-m)\tau=-(k+a)\tau$ for all $k,m$, whence $\tau=0$. For $x=L_m$, it gives $-(k+a-m)\rho I_{k+m}=-(k+a)\rho I_{k+m}$, whence $\rho=0$.
\end{steps}
Thus $K=0$ and $H=R_{H(L_0)}$.
\end{proof}

It is well known~\cite{bav16} that every automorphism of the Witt algebra is of the form $L_n\mapsto\varepsilon\gamma^nL_{\varepsilon n}$, where $\varepsilon=\pm1$ and $\gamma\in\C^*$.

\begin{proposition}\label{prop:WittQAut}
A pair $(\bar{\mathsf A},\bar F)$ of bijective linear maps of $\Witt$ is a quasi-automorphism if and only if there are $\lambda,\gamma\in\C^*$, $k\in\Z$, and $\varepsilon=\pm1$ such that
\begin{center}
$\bar F(L_n)=\lambda\varepsilon\gamma^nL_{\varepsilon n+k}$,\qquad $\bar{\mathsf A}(L_n)=\lambda^2\varepsilon\gamma^nL_{\varepsilon n+2k}$.
\end{center}
\end{proposition}
\begin{proof}
It is easy to see that the listed pairs are quasi-automorphisms: $[\lambda\varepsilon\gamma^nL_{\varepsilon n+k},\lambda\varepsilon\gamma^mL_{\varepsilon m+k}]=\lambda^2\varepsilon\gamma^{n+m}(n-m)L_{\varepsilon(n+m)+2k}$. Conversely, let $H=\bar F\bar{\mathsf A}^{-1}$. By Lemma~\ref{lem:conj}(B) and Theorem~\ref{thm:WittQDer}, for every $u$ we have $\ad u\circ H=\ad p+2R_v$ and $H\circ\ad u=\ad p+R_v$ for some $p,v\in\Witt$; hence $\ad u\circ H-H\circ\ad u=R_v$, and $H=R_h$ by Lemma~\ref{lem:commutant}. Since $H$ is bijective, $h$ is invertible, i.e. $h=\lambda^{-1}L_{-k}$ for some $\lambda\in\C^*$ and $k\in\Z$. The identity $[wx,wy]=w^2[x,y]$ of Lemma~\ref{lem:Rw} holds in $\Witt$ as well; hence $\bar{\mathsf A}[x,y]=[h\bar{\mathsf A}x,h\bar{\mathsf A}y]=h^2[\bar{\mathsf A}x,\bar{\mathsf A}y]$. Therefore, $f=R_{h^2}\bar{\mathsf A}$ satisfies $f[x,y]=h^4[\bar{\mathsf A}x,\bar{\mathsf A}y]=[fx,fy]$, i.e. $f$ is an automorphism of $\Witt$, $f(L_n)=\varepsilon\gamma^nL_{\varepsilon n}$. Now $\bar F=R_{h^{-1}}f$ and $\bar{\mathsf A}=R_{h^{-2}}f$ give the statement.
\end{proof}

Throughout the rest of the paper $\varepsilon=\pm1$, $\gamma,\lambda,\mu\in\C^*$, and $s=\varepsilon a-a$; thus $s=0$ for $\varepsilon=1$, and $s=-2a$ for $\varepsilon=-1$. If $s\in\Z$, we denote by $\sigma_{\varepsilon,s,\gamma,\mu}$ the linear map
\begin{center}
$\sigma_{\varepsilon,s,\gamma,\mu}(L_n)=\varepsilon\gamma^nL_{\varepsilon n}$,\qquad $\sigma_{\varepsilon,s,\gamma,\mu}(I_m)=\mu\gamma^mI_{\varepsilon m+s}$,
\end{center}
i.e. $\sigma_{\varepsilon,s,\gamma,\mu}(P+Q\eta)=\varepsilon\phi_{\varepsilon,\gamma}(P)+\mu t^s\phi_{\varepsilon,\gamma}(Q)\eta$. It is an automorphism of $\WW$: the only non-trivial relation is
\begin{center}
$[\varepsilon\gamma^nL_{\varepsilon n},\mu\gamma^mI_{\varepsilon m+s}]=-\varepsilon\mu\gamma^{n+m}(\varepsilon m+s+a+b\varepsilon n)I_{\varepsilon(n+m)+s}=-(m+a+bn)\mu\gamma^{n+m}I_{\varepsilon(n+m)+s}$,
\end{center}
which holds because $s+a=\varepsilon a$. More generally, we define the following pairs of linear maps $(\Theta',\Theta)$ (called \emph{twists}); here $k,e\in\Z$, and we write only the images of the basis elements.

{\small
\begin{longtable}{p{0.08\linewidth}>{\raggedright\arraybackslash}p{0.86\linewidth}}
{\rm (T1)} & $b\notin\{0,1\}$, and $s-bk\in\Z$:\\
& $\Theta(L_n)=\lambda\varepsilon\gamma^nL_{\varepsilon n+k}$,\qquad $\Theta(I_m)=\lambda\mu\gamma^mI_{\varepsilon m+s-bk}$,\newline $\Theta'(L_n)=\lambda^2\varepsilon\gamma^nL_{\varepsilon n+2k}$,\qquad $\Theta'(I_m)=\lambda^2\mu\gamma^mI_{\varepsilon m+s+(1-b)k}$;\\[1mm]
{\rm (T2)} & $b=0$, and $e\in\Z$ is arbitrary if $a\notin\Z$, resp. $e=s$ if $a\in\Z$:\\
& $\Theta(L_n)=\lambda\varepsilon\gamma^nL_{\varepsilon n+k}$,\qquad $\Theta(I_m)=\frac{m+a}{\varepsilon m+e+a}\,\mu\gamma^mI_{\varepsilon m+e}$,\newline $\Theta'(L_n)=\lambda^2\varepsilon\gamma^nL_{\varepsilon n+2k}$,\qquad $\Theta'(I_m)=\lambda\varepsilon\mu\gamma^mI_{\varepsilon m+k+e}$;\\[1mm]
{\rm (T3)} & $b=1$, and $e\in\Z$ is arbitrary if $a\notin\Z$, resp. $k+e=s$ if $a\in\Z$:\\
& $\Theta(L_n)=\lambda\varepsilon\gamma^nL_{\varepsilon n+k}$,\qquad $\Theta(I_m)=\mu\gamma^mI_{\varepsilon m+e}$,\newline $\Theta'(L_n)=\lambda^2\varepsilon\gamma^nL_{\varepsilon n+2k}$,\qquad $\Theta'(I_m)=\frac{\varepsilon m+k+e+a}{m+a}\,\lambda\varepsilon\mu\gamma^mI_{\varepsilon m+k+e}$.
\end{longtable}}

\noindent If $a\in\Z$, then the fractions in (T2) and (T3) are equal to $\varepsilon$, and we put $\Theta(I_m)=\varepsilon\mu\gamma^mI_{\varepsilon m+s}$ in (T2) and $\Theta'(I_m)=\lambda\mu\gamma^mI_{\varepsilon m+s}$ in (T3) for all $m$. Let us mention some special cases.
\begin{enumerate}
\item For $\lambda=1$ and $k=0$ (and $e=s$ in (T2), (T3)) we obtain $\Theta=\Theta'=\sigma_{\varepsilon,s,\gamma,\mu'}$, where $\mu'=\varepsilon\mu$ in (T2) and $\mu'=\mu$ otherwise.
\item For $b=-1$ the twist (T1) is the pair $(R_{w^2}\sigma_{\varepsilon,s,\gamma,\mu},R_w\sigma_{\varepsilon,s,\gamma,\mu})$ with $w=\lambda L_k$.
\item A twist with $\varepsilon=-1$ may exist even if $2a\notin\Z$ (for instance, for $b\in\{0,1\}$ and every $a\notin\Z$, or for $b=\frac12$, $a=\frac14$, $k=1$), while automorphisms with $\varepsilon=-1$ exist only if $2a\in\Z$.
\end{enumerate}

Let $\Uu$ be the set of quasi-derivations $(N',N)$ of $\WW$ such that $N(\WW)+N'(\WW)\subset\I$ and $N(\I)=N'(\I)=0$. By Theorem~\ref{thm:LieQDer}, $\Uu$ consists of the pairs
\begin{center}
$\bigl(\ad(k\eta)+O+(1-b)R_{K\eta}+\Xi',\ \ad(k\eta)+O+R_{K\eta}+\Xi\bigr)$,
\end{center}
where $k,K\in\Lp$, $O\in\Oo$, and $(\Xi',\Xi)$ is a combination of the pairs $\mathfrak p_0(K')$, $\mathfrak a(K')$, $\mathfrak p_1(K')$, $\mathfrak p_2(K')$ of the table of exceptional pairs. For $b=-1$ we have $\Oo=0$ and $\Ee_{a,-1}=0$, so $\Uu=\Bigl\{\bigl(\ad(k\eta)+2R_{K\eta},\ \ad(k\eta)+R_{K\eta}\bigr):k,K\in\Lp\Bigr\}$.

\begin{lemma}\label{lem:qaut-suff}
The following statements hold.
\begin{enumerate}
\item Every twist $(\Theta',\Theta)$ is a quasi-automorphism of $\WW$.
\item The pair $(\id+N',\id+N)$ is a quasi-automorphism of $\WW$ for every $(N',N)\in\Uu$.
\item If $(\mathsf A_1,F_1)$ and $(\mathsf A_2,F_2)$ are quasi-automorphisms, then so is $(\mathsf A_1\mathsf A_2,F_1F_2)$.
\end{enumerate}
\end{lemma}
\begin{proof}
(A) The relation $\Theta'[L_n,L_m]=[\Theta L_n,\Theta L_m]$ was checked in Proposition~\ref{prop:WittQAut}, and $[\Theta I_n,\Theta I_m]=0$. It remains to check $\Theta'[L_n,I_m]=[\Theta L_n,\Theta I_m]$, i.e.
\begin{center}
$-(m+a+bn)\,\Theta'(I_{n+m})=\lambda\varepsilon\gamma^n\bigl[L_{\varepsilon n+k},\Theta(I_m)\bigr]$.
\end{center}
In (T1) both sides are equal to $-\lambda^2\mu\gamma^{n+m}(m+a+bn)I_{\varepsilon(n+m)+s+(1-b)k}$, because $\varepsilon m+s-bk+a+b(\varepsilon n+k)=\varepsilon(m+a+bn)$. In (T2) both sides are equal to $-\lambda\varepsilon\mu\gamma^{n+m}(m+a)I_{\varepsilon(n+m)+k+e}$, and in (T3) both sides are equal to $-\lambda\varepsilon\mu\gamma^{n+m}\bigl(\varepsilon(n+m)+k+e+a\bigr)I_{\varepsilon(n+m)+k+e}$.

(B) Since $N$ maps $\WW$ to the abelian ideal $\I$, we have $\bigl[N(x),N(y)\bigr]=0$; hence $\bigl[(\id+N)x,(\id+N)y\bigr]=[x,y]+\bigl[N(x),y\bigr]+\bigl[x,N(y)\bigr]=(\id+N')[x,y]$.

Part (C) is obvious.
\end{proof}

\begin{theorem}\label{thm:LieQAut}
Let $a,b\in\C$. A pair $(\mathsf A,F)$ of bijective linear maps of $\WW$ is a quasi-automorphism if and only if
\begin{center}
$F=(\id+N)\,\Theta+\Phi$,\qquad $\mathsf A=(\id+N')\,\Theta'+\Phi'$,
\end{center}
where $(\Theta',\Theta)$ is a twist, $(N',N)\in\Uu$, and the maps $\Phi$, $\Phi'$ are as follows:
\begin{enumerate}
\item $\Phi=0$ unless $b=0$ and $a\in\Z$; in the latter case $\Phi$ is any linear map $\WW\to\C I_{-a}$;
\item $\Phi'=0$ unless $b=1$ and $a\in\Z$; in the latter case $\Phi'(x)=\varepsilon_a(x)\,u$ for some $u\in\WW$.
\end{enumerate}
\end{theorem}
\begin{proof}
\emph{Sufficiency.} By Lemma~\ref{lem:basic}, $\Phi$ takes values in the center of $\WW$ and $\Phi'$ vanishes on $[\WW,\WW]$. Hence the statement follows from Lemma~\ref{lem:qaut-suff}.

\emph{Necessity.} Let $(\mathsf A,F)$ be a quasi-automorphism. We denote by $\bar x$ the Witt part of $x\in\WW$, i.e. the image of $x$ in $\WW/\I\cong\Witt$.
\begin{steps}
\item \emph{We claim that $F(\I)=\I$.} By Theorem~\ref{thm:LieQDer}, the second component $G$ of every quasi-derivation maps $\I$ into $\I$ and induces on $\Witt$ an operator $\bar G=\ad p+R_v$, $p,v\in\Witt$. Let us show that $\bar G^2=0$ implies $\bar G=0$. Write $\bar G(L_n)=\sum_ic_i(n)L_{n+i}$, where $c_i(n)=(i-n)p_i+v_i$, and let $N$ be the largest index such that the polynomial $c_N$ is non-zero. Then the coefficient of $L_{n+2N}$ in $\bar G^2(L_n)$ is $c_N(n)c_N(n+N)$, which is a non-zero polynomial in $n$. Now, by Lemma~\ref{lem:conj}(A), the map $G=F\ad(I_i)F^{-1}$ is the second component of a quasi-derivation, and $G^2=0$. Hence $\bar G=0$, i.e. $F$ maps the image of $\ad(I_i)$ into $\I$ for every $i$. Since $\ad(I_i)(L_n)=(i+a+bn)I_{n+i}$, the images of the maps $\ad(I_i)$ span $\I$, unless $b=1$ and $a\in\Z$; in the latter case they span $\I_0=\I\cap\ker\varepsilon_a$. Applying the same argument to $(\mathsf A^{-1},F^{-1})$, we get $F(\I)=\I$ in the general case. In the exceptional case we have $F(\I_0)\subset\I$ and $\I_0\subset F(\I)$. If $F(I_{-a})\notin\I$, then $\I_0\subset F(\I_0)$, and $F(I_{-a})=\sum_nx_nL_n+\ldots$ commutes with $F(\I_0)\supset\I_0$, since $\bigl[F(I_{-a}),F(y)\bigr]=\mathsf A[I_{-a},y]=0$ for $y\in\I$. But $[\sum_nx_nL_n,I_m]=-\sum_nx_n(m+a+n)I_{n+m}$, and choosing $m\neq-a$ with $m+a+n\neq0$ for all $n$ in the support we get $x_n=0$ for all $n$, a contradiction. Thus $F(\I)=\I$ in all cases.
\item \emph{The Witt part.} For $P\in\Witt={\rm span}\{L_n\}$ let $\bar F(P)$ and $\bar{\mathsf A}(P)$ be the Witt parts of $F(P)$ and $\mathsf A(P)$. Since the Witt part of $[x,y]$ depends only on the Witt parts of $x$ and $y$, we have
\begin{center}
$\bar{\mathsf A}[P,Q]=\bigl[\bar F(P),\bar F(Q)\bigr]$\qquad for all $P,Q\in\Witt$.
\end{center}
By (1), $\bar F$ is bijective, and $\bar{\mathsf A}$ is surjective, since $\Witt$ is perfect. Note that for $b=1$ and $a\in\Z$ the map $\mathsf A$ need not preserve $\I$ (see the map $\Phi'$), so $\bar{\mathsf A}$ is in general not induced by a map of $\WW/\I$. Nevertheless $\bar{\mathsf A}$ is injective. Indeed, let $\bar{\mathsf A}(P)=0$, i.e. $\mathsf A(P)\in\I$. Since $P\in[\WW,\WW]$ and $F(\WW)=\WW$, we have $\mathsf A(P)\in[\WW,\WW]$; hence $\mathsf A(P)$ lies in the span of the elements $[L_n,I_m]$, which is $\I$, resp. $\I_0$ in the exceptional case (see (1) and Lemma~\ref{lem:basic}(B)). As $\mathsf A^{-1}\bigl[F(x),F(y)\bigr]=[x,y]$, by (1) we get
\begin{center}
$\mathsf A^{-1}[L_n,I_m]=\bigl[F^{-1}(L_n),F^{-1}(I_m)\bigr]\in[\WW,\I]\subset\I$,
\end{center}
so $P\in\I\cap\Witt=0$. Thus $(\bar{\mathsf A},\bar F)$ is a quasi-automorphism of $\Witt$ with bijective components. By Proposition~\ref{prop:WittQAut}, there are $\lambda,\gamma,k,\varepsilon$ such that
\begin{center}
$F(L_n)\equiv\lambda\varepsilon\gamma^nL_{\varepsilon n+k}$,\qquad $\mathsf A(L_n)\equiv\lambda^2\varepsilon\gamma^nL_{\varepsilon n+2k}\pmod{\I}$.
\end{center}
\item \emph{The ideal.} Let $G_0$ and $H_0$ be the restrictions of $F$ and $\mathsf A$ to $\I$ (for $b=1$, $a\in\Z$ we do not yet know that $\mathsf A(\I)\subset\I$, and we consider $H_0$ only on $\I_0$). Since $[\I,\I]=0$, the relation $\mathsf A[L_n,I_m]=\bigl[F(L_n),F(I_m)\bigr]$ gives
\begin{equation}\label{eq:qaut-I}
-(m+a+bn)\,H_0(I_{n+m})=\lambda\varepsilon\gamma^n\,\bigl[L_{\varepsilon n+k},G_0(I_m)\bigr].
\end{equation}

Unless $b=1$ and $a\in\Z$, for every $N$ there are $n,m$ with $n+m=N$ and $m+a+bn\neq0$; hence~\eqref{eq:qaut-I} shows $\mathsf A(\I)\subset\I$, and applying this to $(\mathsf A^{-1},F^{-1})$ we see that $H_0$ is a bijection of $\I$. Similarly, $G_0$ is a bijection of $\I$ by (1).

\emph{Case $b\notin\{0,1\}$.} The map $G=F\ad(L_0)F^{-1}$ is the second component of a quasi-derivation, and by (2) it induces on $\Witt$ the operator $\varepsilon\ad L_0+\varepsilon k\,\id$. By Theorem~\ref{thm:LieQDer} (there are no exceptional maps acting on $\I$ for $b\notin\{0,1\}$), $G(I_j)=\bigl(-\varepsilon(j+a+bk)+\nu\bigr)I_j$ for some $\nu\in\C$. On the other hand, $G\circ G_0=G_0\circ\ad L_0$ on $\I$, and $\ad L_0$ acts on $I_m$ by $-(m+a)$. Comparing the eigenvalues we get $G_0(I_m)=c_mI_{\varepsilon m+k'}$ for some $k'\in\Z$ and $c_m\in\C^*$. Now~\eqref{eq:qaut-I} gives $H_0(I_N)=e_NI_{\varepsilon N+k+k'}$, and, for $\tilde c_m=\gamma^{-m}c_m$, $\tilde e_N=\gamma^{-N}e_N$, $N=n+m$, and $c=\varepsilon(k'+a+bk)$,
\begin{center}
$\bigl((1-b)m+a+bN\bigr)\,\tilde e_N=\lambda\bigl((1-b)m+c+bN\bigr)\,\tilde c_m$\qquad for all $m,N\in\Z$.
\end{center}
Suppose that $c\neq a$, and take $m\neq m'$. Eliminating $\tilde e_N$ we get a polynomial identity in $N$,
\begin{center}
$\tilde c_m\bigl((1-b)m+c+bN\bigr)\bigl((1-b)m'+a+bN\bigr)=\tilde c_{m'}\bigl((1-b)m'+c+bN\bigr)\bigl((1-b)m+a+bN\bigr)$.
\end{center}
The right-hand side vanishes at $N=-\bigl((1-b)m+a\bigr)/b$, while the left-hand side there equals $\tilde c_m(c-a)(1-b)(m'-m)\neq0$, a contradiction. Thus $c=a$, i.e. $k'=s-bk$, and then $\tilde e_N=\lambda\tilde c_m$ whenever $(1-b)m+a+bN\neq0$. Hence all $\tilde c_m$ are equal to $\lambda\mu$ for some $\mu\in\C^*$, and $(H_0,G_0)$ is the restriction of the twist (T1) to $\I$.

\emph{Case $b=0$.} Now $[L_r,I_j]=-(j+a)I_{r+j}$, and~\eqref{eq:qaut-I} for $n=0$ and for arbitrary $n$ gives $H_0(I_{n+m})=\gamma^n\,T_{\varepsilon n}H_0(I_m)$ for $m\neq-a$, where $T_r(I_j)=I_{j+r}$. Hence $H_0(I_N)=\gamma^NT_{\varepsilon N}(h)$ for a fixed $h=\sum_jh_jI_j$ and all $N$; in the notation $x=P+Q\eta$ this means that $H_0(Q\eta)$ is the product of $h$ and $\phi_{\varepsilon,\gamma}(Q)\eta$. Since $H_0$ is surjective, $h$ is invertible, i.e. $h=\lambda\varepsilon\mu I_{k+e}$ for some $\mu\in\C^*$ and $e\in\Z$. Now~\eqref{eq:qaut-I} with $n=0$ gives, for $G_0(I_m)=\sum_jg_{m,j}I_j$,
\begin{center}
$\sum_j(j+a)g_{m,j}I_j=(m+a)\mu\gamma^mI_{\varepsilon m+e}$.
\end{center}
If $a\notin\Z$, this gives (T2). If $a\in\Z$, then $\varepsilon m+e+a\neq0$ for $m\neq-a$, i.e. $e=s$, and $G_0(I_m)=\varepsilon\mu\gamma^mI_{\varepsilon m+s}$ modulo $\C I_{-a}$; the components in $\C I_{-a}$ give the map $\Phi$.

\emph{Case $b=1$.} Now $[L_r,I_j]=-(j+a+r)I_{r+j}$. Writing $G_0(I_m)=\gamma^m\sum_ih_{m,i}I_{\varepsilon m+i}$ and comparing~\eqref{eq:qaut-I} for $n=0$ (at the index $n+m$) with~\eqref{eq:qaut-I} for arbitrary $n$, we get
\begin{center}
$(\varepsilon N+i+a+k)(h_{N,i}-h_{m,i})=0$\qquad for all $N,m,i\in\Z$.
\end{center}
For every $i$ choose $N$ with $\varepsilon N+i+a+k\neq0$; then $h_{m,i}=h_{N,i}$ for all $m$. Hence $h_{m,i}=h_i$ does not depend on $m$, and, as in the previous case, $G_0(I_m)=\mu\gamma^mI_{\varepsilon m+e}$ for some $\mu\in\C^*$, $e\in\Z$. Then~\eqref{eq:qaut-I} with $n=0$ gives $(m+a)H_0(I_m)=\lambda\varepsilon\mu\gamma^m(\varepsilon m+e+a+k)I_{\varepsilon m+k+e}$. If $a\notin\Z$, this is (T3). If $a\in\Z$, then for $m=-a$ the left-hand side vanishes, so $k+e=s$; the value $\mathsf A(I_{-a})$ is not determined by~\eqref{eq:qaut-I}, which gives the map $\Phi'$.
\item \emph{The unipotent part.} Composing $(\mathsf A,F)$ with the inverse of the twist $(\Theta',\Theta)$ found above, we obtain a quasi-automorphism of the form $F=\id+N+\Phi$, $\mathsf A=\id+N'+\Phi'$, where $N$ and $N'$ map $\WW$ into $\I$ and vanish on $\I$, and $\Phi$, $\Phi'$ are as in (A) and (B). Since $\bigl[N(x),N(y)\bigr]=0$, $\Phi$ is central, and $\Phi'$ vanishes on $[\WW,\WW]$, the relation $\mathsf A[x,y]=\bigl[F(x),F(y)\bigr]$ gives $N'[x,y]=\bigl[N(x),y\bigr]+\bigl[x,N(y)\bigr]$, i.e. $(N',N)\in\Uu$.
\end{steps}
\end{proof}

Taking $\mathsf A=F$ in Theorem~\ref{thm:LieQAut} we obtain the automorphisms of $\WW$.

\begin{corollary}\label{cor:LieAut}
A linear map $f$ is an automorphism of $\WW$ if and only if
\begin{center}
$f=(\id+N)\circ\sigma_{\varepsilon,s,\gamma,\mu}$,\qquad where $N\in\Nn$, $\varepsilon=\pm1$, $s=\varepsilon a-a\in\Z$, $\gamma,\mu\in\C^*$.
\end{center}
In particular, for $b=-1$ we have $(\varepsilon,s)=(1,0)$, or $(\varepsilon,s)=(-1,-2a)$ if $2a\in\Z$, and $f=\exp(\ad k\eta)\circ\sigma_{\varepsilon,s,\gamma,\mu}$ with $k\in\Lp$, where
\begin{center}
$\exp(\ad k\eta)(L_n)=L_n+\sum_ik_i(i+a-n)I_{n+i}$,\qquad $\exp(\ad k\eta)(I_m)=I_m$.
\end{center}
\end{corollary}
\begin{proof}
The maps $\id+N$, $N\in\Nn$, are automorphisms by Lemma~\ref{lem:qaut-suff}(B). Conversely, let $f$ be an automorphism. Applying Theorem~\ref{thm:LieQAut} to $(f,f)$ and comparing the Witt parts of $F$ and $\mathsf A$, we get $\lambda=1$ and $k=0$. Comparing the actions of $F$ and $\mathsf A$ on $\I$ modulo $\C I_{-a}$, we get $e=s$ in (T2) and (T3); thus $\Theta=\Theta'=\sigma=\sigma_{\varepsilon,s,\gamma,\mu}$ for suitable $\mu$. Now $M=f\sigma^{-1}-\id$ maps $\WW$ into $\I$; since $f\sigma^{-1}$ is an automorphism and $\bigl[M(x),M(y)\bigr]=0$, the map $M$ is a derivation. By Theorem~\ref{thm:LieDer}, $M=\ad(p+k\eta)+\nu\DI+O$; since $M(\WW)\subset\I$, we have $p=0$, and since $M(\I)\subset\C I_{-a}$, we have $\nu=0$. Hence $M\in\Nn$. For $b=-1$ we have $\Nn=\ad(\I)$ and $(\ad k\eta)^2=0$, so $\id+\ad(k\eta)=\exp(\ad k\eta)$.
\end{proof}

For $b=-1$ the quasi-automorphisms can be written in a particularly simple form.

\begin{corollary}\label{cor:LieQAut-m}
A pair $(\mathsf A,F)$ of linear maps is a quasi-automorphism of the Lie algebra $\Wm$ if and only if
\begin{center}
$F=R_w\circ f$\quad and\quad $\mathsf A=R_{w^2}\circ f$
\end{center}
for some $f\in\Aut\Wm$ and some invertible $w\in\Wm^\times$. This decomposition is unique.
\end{corollary}
\begin{proof}
\emph{Sufficiency.} $R_w$ is bijective for $w\in\Wm^\times$, and $[R_wfx,R_wfy]=w^2[fx,fy]=R_{w^2}f[x,y]$ by Lemma~\ref{lem:Rw}.

\emph{Necessity.} Let $(\mathsf A,F)$ be a quasi-automorphism and $H=F\mathsf A^{-1}$. By Lemma~\ref{lem:conj}(B) and Theorem~\ref{thm:LieQDer}(A), for every $u$ we have $\ad u\circ H=d+2R_v$ and $H\circ\ad u=d+R_v$ for some $d\in\Der\Wm$ and $v\in\Wm$; so $\ad u\circ H-H\circ\ad u=R_v$, and $H=R_h$, $h=H(L_0)$, by Lemma~\ref{lem:commutant}. Since $H$ is surjective, $hx=L_0$ for some $x$; hence the Witt part of $h$ is invertible, and $h\in\Wm^\times$. Now $F=R_h\mathsf A$ and, by Lemma~\ref{lem:Rw}, $\mathsf A[x,y]=[h\mathsf Ax,h\mathsf Ay]=h^2[\mathsf Ax,\mathsf Ay]$. The map $f=R_{h^2}\mathsf A$ satisfies $f[x,y]=h^4[\mathsf Ax,\mathsf Ay]=[fx,fy]$, i.e. $f\in\Aut\Wm$, and $F=R_wf$, $\mathsf A=R_{w^2}f$ for $w=h^{-1}$.

\emph{Uniqueness.} If $R_wf=R_{w'}f'$ and $R_{w^2}f=R_{w'^2}f'$, then $R_{w'^2}f'=R_{w^2}f=R_{w}R_{w'}f'$; since $f'$ is surjective, $w'(w'-w)=0$, hence $w'=w$ and $f'=f$.
\end{proof}

\section{The isomorphism problem}\label{sec:iso}

By Theorem~\ref{thm:TdPstructures}, every non-zero transposed $\delta$-Poisson structure on $\WW$ is one of the products $\cdot_u$, $\star_B$, $\circ_w$. In this section we find when two such structures give isomorphic algebras. Recall that an isomorphism of two such algebras is an automorphism of the Lie algebra $\WW$ transforming one product into the other, and all automorphisms of $\WW$ are given by Corollary~\ref{cor:LieAut}. Structures of different types are never isomorphic: for $b\neq1$ there is only one type, and for $b=1$ the image of $\circ_w$ is one-dimensional, while the image of $\star_B$ is infinite-dimensional. For a finitely supported sequence $(\beta_j)_{j\in\Z}$ we keep writing $B=\sum_j\beta_jt^j$; recall that $(\WW,\cdot_B)$ has the multiplication $L_n\cdot_BL_m=\sum_j\beta_jI_{n+m+j}$, and $\Wu{(A,B)}$ has the multiplication
\begin{center}
$L_n\cdot L_m=\sum_i\alpha_iL_{n+m+i}+\sum_j\beta_jI_{n+m+j}$,\qquad $L_n\cdot I_m=\sum_i\alpha_iI_{n+m+i}$.
\end{center}

\subsection{The action of automorphisms}

\begin{lemma}\label{lem:sigma}
Let $\sigma=\sigma_{\varepsilon,s,\gamma,\mu}$ be an automorphism of $\WW$, $N\in\Nn$, and $B\in\Lp$. Then the following statements hold.
\begin{enumerate}
\item For $b\neq1$, the map $\id+N$ is an automorphism of $(\WW,\cdot_B)$, and $\sigma(x\cdot_By)=\sigma(x)\cdot_{B'}\sigma(y)$, where $B'=\mu t^s\phi_{\varepsilon,\gamma}(B)$, i.e. $\beta'_j=\mu\gamma^{\varepsilon(j-s)}\beta_{\varepsilon(j-s)}$.
\item For $b=1$, the map $\id+N$ is an automorphism of $(\WW,\star_B)$, and $\sigma(x\star_By)=\sigma(x)\star_{\varepsilon B'}\sigma(y)$ with $B'$ as above.
\end{enumerate}
\end{lemma}
\begin{proof}
The products $\cdot_B$ and $\star_B$ depend only on the Witt parts of the factors and take values in $\I$, while $N$ does not change the Witt parts and vanishes on $\I$; hence $\id+N$ preserves both products. For basis elements we have
\begin{center}
$\sigma(L_n\cdot_BL_m)=\mu\sum_j\beta_j\gamma^{n+m+j}I_{\varepsilon(n+m+j)+s}=\gamma^{n+m}\sum_j\beta'_jI_{\varepsilon(n+m)+j}=\sigma(L_n)\cdot_{B'}\sigma(L_m)$,
\end{center}
since $\sigma(L_n)\cdot_{B'}\sigma(L_m)=\gamma^{n+m}L_{\varepsilon n}\cdot_{B'}L_{\varepsilon m}$. Similarly, $\sigma(L_n\star_BL_m)=\mu\sum_j(n+m+j+a)\beta_j\gamma^{n+m+j}I_{\varepsilon(n+m+j)+s}$, and the coefficient $n+m+j+a$ equals $\varepsilon\bigl(\varepsilon(n+m+j)+s+a\bigr)$, because $s+a=\varepsilon a$. This gives (B).
\end{proof}

\begin{lemma}\label{lem:transport}
Let $b=-1$, and let $f=\exp(\ad k\eta)\circ\sigma_{\varepsilon,s,\gamma,\mu}$ be an automorphism of $\Wm$. Then $f(x\cdot_uy)=f(x)\cdot_{u'}f(y)$ for all $x,y\in\Wm$, where $u=A+B\eta$, $u'=A'+B'\eta$, and
\begin{center}
$A'(t)=\varepsilon A(\gamma t^{\varepsilon})$,\qquad $B'(t)=\mu t^sB(\gamma t^{\varepsilon})-D_a(kA')$.
\end{center}
\end{lemma}
\begin{proof}
Let $\psi(P+Q\eta)=\phi(P)+\varepsilon\mu t^s\phi(Q)\eta$, $\phi=\phi_{\varepsilon,\gamma}$. Then $\psi$ preserves the standard product and $\sigma=\varepsilon\psi$; hence $\sigma(uxy)=\varepsilon\psi(u)\sigma(x)\sigma(y)$, and $\varepsilon\psi(u)=\varepsilon\phi(A)+\mu t^s\phi(B)\eta$. It remains to consider $E=\exp(\ad k\eta)$. By~\eqref{eq:adk}, $E(P+Q\eta)=P+\bigl(Q+\delta_k(P)\bigr)\eta$, where $\delta_k(P)=PD_a(k)-D_0(P)k$. For $u=A+B\eta$, $x=P+Q\eta$, $y=P'+Q'\eta$, the Witt parts of $E(uxy)$ and $u'E(x)E(y)$ coincide if $A'=A$, and their $\I$-parts coincide if and only if
\begin{center}
$BPP'+\delta_k(APP')=B'PP'+A\bigl(P\delta_k(P')+P'\delta_k(P)\bigr)$.
\end{center}
By~\eqref{eq:Dc-Leibniz}, $\delta_k(APP')-A\bigl(P\delta_k(P')+P'\delta_k(P)\bigr)=-PP'\bigl(AD_a(k)+D_0(A)k\bigr)=-PP'D_a(kA)$; hence the identity holds with $B'=B-D_a(kA)$. Composing the two steps we obtain the statement.
\end{proof}

\begin{theorem}\label{thm:iso}
Let $f=(\id+N)\circ\sigma_{\varepsilon,s,\gamma,\mu}$ be an automorphism of $\WW$, where $N\in\Nn$, and $N=\ad(k\eta)$, $k=\sum_ik_it^i$, if $b=-1$. Then the following statements hold.
\begin{enumerate}
\item Let $b=-1$. Then $f$ is an isomorphism $\Wu{(A,B)}\to\Wu{(A',B')}$ if and only if
\begin{center}
$\alpha'_{\varepsilon i}=\varepsilon\gamma^i\alpha_i$\quad and\quad $\beta'_j=\mu\gamma^{\varepsilon(j-s)}\beta_{\varepsilon(j-s)}-(j+a)\sum_ik_{j-i}\alpha'_i$\qquad for all $i,j\in\Z$,
\end{center}
that is, $A'(t)=\varepsilon A(\gamma t^\varepsilon)$ and $B'(t)=\mu t^sB(\gamma t^\varepsilon)-D_a(kA')$.
\item Let $b\neq\pm1$. Then $f$ is an isomorphism $(\WW,\cdot_B)\to(\WW,\cdot_{B'})$ if and only if $\beta'_j=\mu\gamma^{\varepsilon(j-s)}\beta_{\varepsilon(j-s)}$ for all $j$, that is, $B'(t)=\mu t^sB(\gamma t^\varepsilon)$.
\item Let $b=1$. Then $f$ is an isomorphism $(\WW,\star_B)\to(\WW,\star_{B'})$ if and only if $B'(t)=\varepsilon\mu t^sB(\gamma t^\varepsilon)$.
\end{enumerate}
In particular, the algebras $(\WW,\cdot_B)$ $($for $b\neq1)$, resp. $(\WW,\star_B)$ $($for $b=1)$, and $(\WW,\cdot_{B'})$, resp. $(\WW,\star_{B'})$, are isomorphic if and only if
\begin{equation}\label{eq:B-act}
B'(t)=\mu\,t^{s}B(\gamma t^{\varepsilon})\quad\text{for some } \gamma,\mu\in\C^*\text{ and }(\varepsilon,s)=(1,0),\text{ or }(\varepsilon,s)=(-1,-2a)\text{ if }2a\in\Z.
\end{equation}
\end{theorem}
\begin{proof}
(A) By Lemma~\ref{lem:transport}, $f(x\cdot_uy)=f(x)\cdot_{u''}f(y)$, where $u''$ is given by the formulas of the theorem. If also $f(x\cdot_uy)=f(x)\cdot_{u'}f(y)$, then for $x=y=L_0$ and $X=f(L_0)$ we get $u''X^2=u'X^2$. The Witt part of $X$ is $\varepsilon L_0$, so $X^2$ is invertible, and $u'=u''$.

(B) and (C) follow from Lemma~\ref{lem:sigma}, since by Theorem~\ref{thm:TdPstructures} the products $\cdot_B$ and $\cdot_{B'}$ $($resp. $\star_B$ and $\star_{B'})$ coincide only if $B=B'$. In (C) the sign $\varepsilon$ can be absorbed into $\mu$, which gives~\eqref{eq:B-act}. For $b=-1$ and $A=A'=0$ the condition in (A) is also~\eqref{eq:B-act}.
\end{proof}

The parameter $k$ in Theorem~\ref{thm:iso}(A) may change the structure constants considerably.

\begin{example}\label{ex:inner}
For every $a\in\C$, the automorphism $\exp(\ad I_1)$ is an isomorphism $\Wu{(1,0)}\to\Wu{\bigl(1,-(1+a)t\bigr)}$; that is, the product $L_n\cdot L_m=L_{n+m}$, $L_n\cdot I_m=I_{n+m}$ is isomorphic to the product
\begin{center}
$L_n\cdot L_m=L_{n+m}-(1+a)I_{n+m+1}$,\qquad $L_n\cdot I_m=I_{n+m}$.
\end{center}
Indeed, for $\varepsilon=\gamma=\mu=1$, $s=0$ and $k=t$ we get $A'=1$ and $B'=-D_a(t)=-(1+a)t$.
\end{example}

For $b=-1$, the first component changes as $A\mapsto\varepsilon A(\gamma t^\varepsilon)$, independently of $(s,\mu,k)$. This substitution preserves the width of $A$ and maps $\supp A$ to $\varepsilon\supp A$. Hence the three cases $A=0$, $\wid(A)=0$ (i.e. $A$ is a monomial), and $\wid(A)\geq1$ are never isomorphic to each other, and we consider them separately. For $A=0$ we have $A'=0$ and $D_a(kA')=0$, so $\Wu{(0,B)}=(\Wm,\cdot_B)$ is isomorphic to $\Wu{(A',B')}$ if and only if $A'=0$ and~\eqref{eq:B-act} holds; in particular, the zero product is isomorphic only to itself.

\subsection{The structures $\cdot_B$ and $\star_B$}
By Theorem~\ref{thm:iso}, the structures $\cdot_B$ $($for $b\neq1)$ and $\star_B$ $($for $b=1)$ are classified by the orbits of the action~\eqref{eq:B-act} on $\Lp\setminus\{0\}$. In the basis, the substitution $B\mapsto\mu B(\gamma t)$ multiplies $\beta_j$ by $\mu\gamma^j$, and the substitution $B\mapsto\mu t^{-2a}B(\gamma t^{-1})$ moves $\mu\gamma^j\beta_j$ to the position $-2a-j$. For $p\in\Z$, $d\geq1$, and $\beta=(\beta_1,\ldots,\beta_{d-1})\in\C^{d-1}$ we put
\begin{center}
$B_{p,\beta}=t^p(1+\beta_1t+\ldots+\beta_{d-1}t^{d-1}+t^{d})$;
\end{center}
thus $L_n\cdot_{B_{p,\beta}}L_m=I_{n+m+p}+\beta_1I_{n+m+p+1}+\ldots+\beta_{d-1}I_{n+m+p+d-1}+I_{n+m+p+d}$.

\begin{theorem}\label{thm:normalB}
Let $\diamond$ denote $\cdot$ if $b\neq1$ and $\star$ if $b=1$, and let $B\neq0$, $p=\deg^-B$, $d=\wid(B)$. Then the width $d$ is an isomorphism invariant of $(\WW,\diamond_B)$, and the following statements hold.
\begin{enumerate}
\item Let $d=0$, i.e. $B=\beta t^p$. Then $(\WW,\diamond_B)\cong(\WW,\diamond_{t^p})$. Moreover, $(\WW,\diamond_{t^j})\cong(\WW,\diamond_{t^{j'}})$ if and only if $j'=j$, or $2a\in\Z$ and $j'=-2a-j$.
\item Let $d\geq1$. Then $(\WW,\diamond_B)\cong(\WW,\diamond_{B_{p,\beta}})$ for some $\beta\in\C^{d-1}$. Moreover, $(\WW,\diamond_{B_{p,\beta}})\cong(\WW,\diamond_{B_{p',\beta'}})$ if and only if there is $\zeta\in\U_d$ such that either $p'=p$ and $\beta'_i=\zeta^i\beta_i$ for all $i$, or $2a\in\Z$, $p'=-2a-p-d$, and $\beta'_i=\zeta^i\beta_{d-i}$ for all $i$.
\end{enumerate}
\end{theorem}
\begin{proof}
Both substitutions in~\eqref{eq:B-act} preserve the width; the first one preserves $\supp B$, and the second one maps $\supp B$ to $-2a-\supp B$.

(A) For $\mu=\beta^{-1}$ and $\gamma=1$ we get $t^p$. The orbit of $t^j$ consists of the monomials $\C^*t^j$ and, if $2a\in\Z$, $\C^*t^{-2a-j}$.

(B) Let $q=p+d$. Choose $\gamma$ with $\gamma^{d}=\beta_p/\beta_q$ and then $\mu=(\beta_p\gamma^p)^{-1}$; then $\mu\gamma^p\beta_p=\mu\gamma^q\beta_q=1$, so $\mu B(\gamma t)=B_{p,\beta}$ for some $\beta$. The substitution $B\mapsto\mu B(\gamma t)$ maps $B_{p,\beta}$ to some $B_{p,\beta'}$ if and only if $\mu\gamma^p=\mu\gamma^q=1$, i.e. $\gamma^d=1$ and $\mu=\gamma^{-p}$; then $\beta'_i=\gamma^i\beta_i$. Further, the coefficient of $t^{-2a-q+i}$ in $\mu t^{-2a}B_{p,\beta}(\gamma t^{-1})$ is $\mu\gamma^{q-i}\beta_{d-i}$ (with $\beta_0=\beta_d=1$). Hence this polynomial is of the form $B_{-2a-q,\beta'}$ if and only if $\gamma^d=1$ and $\mu=\gamma^{-q}$, and then $\beta'_i=\gamma^{-i}\beta_{d-i}=\zeta^i\beta_{d-i}$ with $\zeta=\gamma^{-1}$.
\end{proof}

For $a\notin\Z$ the structures on $\mathcal W(a,0)$ and $\mathcal W(a,1)$ are closely related.

\begin{corollary}\label{cor:psi}
Let $a\notin\Z$. Then the transposed $1$-Poisson algebras $\bigl(\mathcal W(a,0),\cdot_B\bigr)$ and $\bigl(\mathcal W(a,1),\star_{B'}\bigr)$ are isomorphic if and only if $B$ and $B'$ satisfy~\eqref{eq:B-act}.
\end{corollary}
\begin{proof}
The linear map $\psi(L_n)=L_n$, $\psi(I_m)=(m+a)I_m$ is bijective for $a\notin\Z$, and it is an isomorphism of the Lie algebras $\mathcal W(a,0)$ and $\mathcal W(a,1)$: indeed, $[\psi L_n,\psi I_m]=-(m+a)(m+a+n)I_{n+m}=\psi\bigl([L_n,I_m]\bigr)$. Moreover, $\psi(L_n\cdot_BL_m)=\sum_j(n+m+j+a)\beta_jI_{n+m+j}=L_n\star_BL_m$. Hence $\bigl(\mathcal W(a,0),\cdot_B\bigr)\cong\bigl(\mathcal W(a,1),\star_B\bigr)$, and the statement follows from Theorem~\ref{thm:iso}.
\end{proof}

Note that for $a\in\Z$ the Lie algebras $\mathcal W(a,0)$ and $\mathcal W(a,1)$ are not isomorphic: by Lemma~\ref{lem:basic}, the first one has a non-zero center, and the second one is not perfect.

\subsection{The structures $\cdot_u$ with $A\neq0$}
Now $b=-1$ and $u=A+B\eta$ with $A\neq0$. By Theorem~\ref{thm:iso} with $\varepsilon=\gamma=\mu=1$ and $s=0$, we have $\Wu{(A,B)}\cong\Wu{\bigl(A,B-D_a(kA)\bigr)}$ for every $k\in\Lp$. In the basis this means that we may add to $(\beta_j)$ the sequence $\bigl(-(j+a)\sum_ik_{j-i}\alpha_i\bigr)_j$; the next lemma shows how to choose $k$ in order to make $B$ as short as possible. A set $J$ of $d$ consecutive integers is called \emph{admissible} if $-a\in J$ whenever $a\in\Z$; we put $\Lp_J={\rm span}\{t^j:j\in J\}$.

\begin{lemma}\label{lem:window}
Let $\wid(A)=d\geq1$, and let $J$ be an admissible set of $d$ consecutive integers. Then for every $B\in\Lp$ there is a unique $k\in\Lp$ such that $B-D_a(kA)\in\Lp_J$; that is, $\Lp=\Lp_J\oplus D_a(A\Lp)$. In particular, $D_a(kA)=0$ implies $k=0$.
\end{lemma}
\begin{proof}
Let $m_0=\deg^-A$, so that $\alpha_{m_0}\neq0$, $\alpha_{m_0+d}\neq0$, and $\supp A\subset[m_0,m_0+d]$.

\emph{Uniqueness.} Suppose that $D_a(kA)\in\Lp_J$ for some $k\neq0$, and let $k_0=\deg^-k$, $k_1=\deg^+k$. The extreme coefficients of $kA$ are $(kA)_{q}=k_{k_1}\alpha_{m_0+d}\neq0$ for $q=k_1+m_0+d$ and $(kA)_{p}=k_{k_0}\alpha_{m_0}\neq0$ for $p=k_0+m_0$; note that $q-p\geq d$. The coefficient of $t^q$ in $D_a(kA)$ is $(q+a)(kA)_q$. If $q+a\neq0$, then it is non-zero, so $q\in J$; if $q+a=0$, then $a\in\Z$ and $q=-a\in J$. Similarly, $p\in J$. But $J$ consists of $d$ consecutive integers, while $q-p\geq d$; a contradiction.

\emph{Existence.} We show by induction on $n\geq0$ that every $B$ supported in $[j_0-n,\ j_0+d-1+n]$, where $J=\{j_0,\ldots,j_0+d-1\}$, can be reduced to $\Lp_J$. For $n=0$ there is nothing to prove. Let $B$ be supported in $[p,q]$, where $p=j_0-n-1$ and $q=j_0+d+n$. Since $p,q\notin J$, we have $p+a\neq0\neq q+a$. Put
\begin{center}
$k'=\dfrac{\beta_q}{(q+a)\alpha_{m_0+d}}\,t^{q-m_0-d}+\dfrac{\beta_p}{(p+a)\alpha_{m_0}}\,t^{p-m_0}$.
\end{center}
The first summand multiplied by $A$ is supported in $[q-d,q]$, and the second one in $[p,p+d]$. Hence $B-D_a(k'A)$ is supported in $[p,q]$, and its coefficients of $t^p$ and $t^q$ vanish; thus it is supported in $[j_0-n,\ j_0+d-1+n]$, and we can apply the induction hypothesis.
\end{proof}

For $a\notin\Z$ the admissible set $J$ may be chosen arbitrarily. For $a\in\Z$ the condition $-a\in J$ cannot be dropped: for $A=1+t$ and $J=\{1-a\}$ we have $D_a(t^{-a}A)=t^{1-a}\in\Lp_J$. If $A$ is a monomial, then $D_a(A\Lp)=A\,\img D_a$, which is $\Lp$ for $a\notin\Z$, and $\{B:\beta_{-a}=0\}$ for $a\in\Z$.

\begin{theorem}\label{thm:monomial}
Let $b=-1$ and $A=ct^m$, where $c\in\C^*$ and $m\in\Z$. Then the following statements hold.
\begin{enumerate}
\item If $a\notin\Z$, then $\Wu{(ct^m,B)}\cong\Wu{(ct^m,0)}$ for every $B$.
\item If $a\in\Z$, then $\Wu{(ct^m,B)}\cong\Wu{(ct^m,\beta_{-a}t^{-a})}$ for every $B$. Moreover, for every $A$ the condition $\beta_{-a}=0$ is an isomorphism invariant of $\Wu{(A,B)}$.
\item If $\Wu{(ct^m,B)}\cong\Wu{(c't^{m'},B')}$, then $m'=\varepsilon m$ and $c'=\varepsilon\gamma^mc$ for some $\gamma\in\C^*$ and $\varepsilon=\pm1$, where $\varepsilon=-1$ is possible only if $2a\in\Z$.
\item Every algebra $\Wu{(A,B)}$ with a monomial $A$ is isomorphic to exactly one algebra $\Wu{(A,B)}$ with $(A,B)$ from the following table:
\begin{center}
\small
\begin{tabular}{lll}
\toprule
$a$ & $A=t^m$, $m\neq0$ & $A=c\in\C^*$\\
\midrule
$2a\notin\Z$ & $(t^m,0)$, $m\in\Z\setminus\{0\}$ & $(c,0)$, $c\in\C^*$\\
$2a\in\Z$, $a\notin\Z$ & $(t^m,0)$, $m\geq1$ & $(c,0)$, $c\in\C^*/\{\pm1\}$\\
$a\in\Z$ & $(t^m,0)$, $(t^m,t^{-a})$, $m\geq1$ & $(c,0)$, $(c,t^{-a})$, $c\in\C^*/\{\pm1\}$\\
\bottomrule
\end{tabular}
\end{center}
\end{enumerate}
\end{theorem}
\begin{proof}
(A) and the first part of (B) follow from the remark before the theorem and Theorem~\ref{thm:iso}. For the second part of (B), note that the coefficient of $t^{-a}$ in $D_a(kA')$ is zero, and the coefficient of $t^{-a}$ in $\mu t^s B(\gamma t^\varepsilon)$ is $\mu\gamma^{-a}\beta_{-a}$ both for $(\varepsilon,s)=(1,0)$ and for $(\varepsilon,s)=(-1,-2a)$. Part (C) follows from Theorem~\ref{thm:iso}, since $\varepsilon\,c\,(\gamma t^\varepsilon)^m=\varepsilon\gamma^mc\,t^{\varepsilon m}$.

(D) By (A) and (B), we may assume $B=0$, or $a\in\Z$ and $B=\beta t^{-a}$ with $\beta\neq0$; in the latter case $\mu=\beta^{-1}$ gives $B=t^{-a}$. If $m\neq0$, we choose $\gamma$ with $\gamma^mc=1$ and $\mu=\gamma^a$; this gives $A=t^m$ and keeps $B$ unchanged. If $2a\in\Z$, the parameters $\varepsilon=-1$, $s=-2a$, $\gamma=\mu=1$ map $(t^m,0)$ to $(-t^{-m},0)$, and, if $a\in\Z$, $(t^m,t^{-a})$ to $(-t^{-m},t^{-a})$; together with the previous normalization this identifies $m$ with $-m$, and for $m=0$ it identifies $c$ with $-c$. The algebras of the table are pairwise non-isomorphic by (B) and (C).
\end{proof}

From now on let $\wid(A)=d\geq1$. Then the coefficient of $t^i$ in $A(\gamma t)$ is $\gamma^i\alpha_i$. Hence, choosing $\gamma$ suitably, we may assume that $\alpha_e=1$, where $e=\deg^+A$ if $\deg^+A\neq0$ and $e=\deg^-A$ otherwise; two such polynomials $A$ and $\tilde A$ satisfy $\tilde A=A(\gamma t)$ if and only if $\tilde A=A(\zeta t)$ with $\zeta^{|e|}=1$. If $2a\in\Z$, we have in addition the identification $A\sim-A(\gamma t^{-1})$. Fix $A$ and an admissible set $J$ of $d$ consecutive integers, and let $\pi_J\colon\Lp\to\Lp_J$ be the projection along $D_a(A\Lp)$ given by Lemma~\ref{lem:window}. Put
\begin{center}
$H_A^+=\bigl\{\gamma\in\C^*: A(\gamma t)=A\bigr\}$,\qquad $H_A^-=\bigl\{\gamma\in\C^*: -A(\gamma t^{-1})=A\bigr\}$\quad (only if $2a\in\Z$).
\end{center}

\begin{lemma}\label{lem:HA}
Let $g=\gcd(\supp A)$. Then $H_A^+=\U_g$. The set $H_A^-$ is non-empty only if $\supp A=-\supp A$; in this case $\gamma\in H_A^-$ if and only if $\alpha_{j}=-\gamma^{-j}\alpha_{-j}$ for all $j$, and $H_A^-=\gamma_0H_A^+$ for every $\gamma_0\in H_A^-$.
\end{lemma}
\begin{proof}
We have $A(\gamma t)=A$ iff $\gamma^i=1$ for all $i\in\supp A$ iff $\gamma^g=1$. The coefficient of $t^j$ in $-A(\gamma t^{-1})$ is $-\gamma^{-j}\alpha_{-j}$, which gives the description of $H_A^-$; and if $\gamma_0,\gamma\in H_A^-$, then $\gamma/\gamma_0\in H^+_A$.
\end{proof}

\begin{theorem}\label{thm:typeIII}
Let $b=-1$, $\wid(A)=d\geq1$, and let $J$ be an admissible set of $d$ consecutive integers. Then the following statements hold.
\begin{enumerate}
\item Every algebra $\Wu{(A,B)}$ is isomorphic to $\Wu{\bigl(A,\pi_J(B)\bigr)}$, and $\pi_J(B)$ is the unique element of $\Lp_J$ congruent to $B$ modulo $D_a(A\Lp)$.
\item Let $B,B'\in\Lp_J$ and $\tilde A=A(\gamma t)$. Then $\exp(\ad k\eta)\circ\sigma_{1,0,\gamma,\mu}$ is an isomorphism $\Wu{(A,B)}\to\Wu{(\tilde A,B')}$ if and only if $k=0$ and $B'=\mu B(\gamma t)$.
\item For $B,B'\in\Lp_J$, the algebras $\Wu{(A,B)}$ and $\Wu{(A,B')}$ are isomorphic if and only if either $B'=\mu B(\gamma t)$ for some $\mu\in\C^*$ and $\gamma\in H_A^+$, or $B'=\pi_J\bigl(\mu t^{-2a}B(\gamma t^{-1})\bigr)$ for some $\mu\in\C^*$ and $\gamma\in H_A^-$.
\end{enumerate}
Hence the isomorphism classes with the first component $A$ are in bijection with $\{0\}\sqcup\bigl(\Lp_J\setminus\{0\}\bigr)/G_A$, where the group
\begin{center}
$G_A=\bigl\{(1,\gamma,\mu):\gamma\in H_A^+,\ \mu\in\C^*\bigr\}\sqcup\bigl\{(-1,\gamma,\mu):\gamma\in H_A^-,\ \mu\in\C^*\bigr\}$
\end{center}
acts linearly on $\Lp_J\cong\C^d$ as in (C); the non-zero classes form the quotient of the projective space $\mathbf P(\Lp_J)\cong\mathbf P^{d-1}$ by a finite group.
\end{theorem}
\begin{proof}
(A) follows from Lemma~\ref{lem:window} and Theorem~\ref{thm:iso}.

(B) By Theorem~\ref{thm:iso}, these parameters map $(A,B)$ to $\bigl(\tilde A,\ \mu B(\gamma t)-D_a(k\tilde A)\bigr)$. If this is $(\tilde A,B')$, then $D_a(k\tilde A)=\mu B(\gamma t)-B'\in\Lp_J$, and $k=0$ by Lemma~\ref{lem:window} applied to $\tilde A$.

(C) By Theorem~\ref{thm:iso}, $\Wu{(A,B)}\cong\Wu{(A,B')}$ if and only if $A=\varepsilon A(\gamma t^\varepsilon)$ and $B'\equiv\mu t^sB(\gamma t^\varepsilon)$ modulo $D_a(A\Lp)$ for some admissible parameters. For $\varepsilon=1$ this means $\gamma\in H_A^+$ and, by (B), $B'=\mu B(\gamma t)$. For $\varepsilon=-1$ (so $2a\in\Z$ and $s=-2a$) it means $\gamma\in H^-_A$ and $B'=\pi_J\bigl(\mu t^{-2a}B(\gamma t^{-1})\bigr)$. The set $G_A$ is the image of the stabilizer of $A$ under the factorization of $\Aut\Wm$ by its normal subgroup $\bigl\{\exp(\ad k\eta)\bigr\}$, so it is a group. It acts linearly on $\Lp_J\cong\Lp/D_a(A\Lp)$, because for $(\varepsilon,\gamma,\mu)\in G_A$ we have $\mu t^s\phi_{\varepsilon,\gamma}\bigl(D_a(kA)\bigr)=\varepsilon\mu D_a\bigl(t^s\phi_{\varepsilon,\gamma}(k)\phi_{\varepsilon,\gamma}(A)\bigr)=\mu D_a\bigl(t^s\phi_{\varepsilon,\gamma}(k)A\bigr)\in D_a(A\Lp)$. Finally, $G_A$ is finite modulo the scalars $\mu$ by Lemma~\ref{lem:HA}.
\end{proof}

For the orientation-reversing elements of $G_A$ the projection $\pi_J$ can be computed explicitly.

\begin{proposition}\label{prop:flip}
Let $2a\in\Z$, $\wid(A)=d\geq1$, and $H_A^-\neq\varnothing$; then $\supp A\subset[-\frac d2,\frac d2]$ and $\alpha_{\pm d/2}\neq0$. Let $\gamma\in H_A^-$, $\mu\in\C^*$, and $B=\sum_{j\in J}\beta_jt^j$. Then the following statements hold.
\begin{enumerate}
\item If $a\in\frac12+\Z$, take $J=\{j: |j+a|\leq\frac{d-1}2\}$. Then the map $j\mapsto-2a-j$ preserves $J$, and
\begin{center}
$\pi_J\bigl(\mu t^{-2a}B(\gamma t^{-1})\bigr)=\sum_{j\in J}\mu\gamma^{-2a-j}\beta_{-2a-j}\,t^{j}$.
\end{center}
\item If $a\in\Z$, take $J=\{-a-\frac d2+1,\ldots,-a+\frac d2\}$. Then $-2a-J=\bigl(J\setminus\{-a+\frac d2\}\bigr)\cup\{-a-\frac d2\}$, and
\begin{center}
$t^{-a-d/2}\equiv\dfrac{2}{d\,\alpha_{-d/2}}\sum\limits_{-d/2<i\leq d/2}i\,\alpha_i\,t^{i-a}\pmod{D_a(A\Lp)}$,
\end{center}
where the right-hand side lies in $\Lp_J$. Hence $\pi_J\bigl(\mu t^{-2a}B(\gamma t^{-1})\bigr)$ is obtained from $\sum_{j\in J}\mu\gamma^j\beta_jt^{-2a-j}$ by replacing the monomial $t^{-a-d/2}$ by the right-hand side.
\end{enumerate}
\end{proposition}
\begin{proof}
We have $t^{-2a}B(\gamma t^{-1})=\sum_j\gamma^j\beta_jt^{-2a-j}$, which gives (A) after the substitution $j\mapsto-2a-j$. For (B), $D_a(t^{-a}A)=\sum_i\alpha_iD_a(t^{i-a})=\sum_ii\,\alpha_it^{i-a}\in D_a(A\Lp)$; isolating the term with $i=-\frac d2$, whose coefficient is $-\frac d2\alpha_{-d/2}$, we get the congruence, and $i-a\in J$ for $-\frac d2<i\leq\frac d2$.
\end{proof}

\begin{example}\label{ex:typeIII}
Let us consider three particular cases of Theorem~\ref{thm:typeIII}.
\begin{enumerate}
\item Let $A=1+t$. Then $d=1$, $g=1$, and $H_A^-=\varnothing$. With $J=\{0\}$ $($for $a\notin\Z)$, resp. $J=\{-a\}$ $($for $a\in\Z)$, we obtain exactly two classes: $\Wu{(1+t,0)}$ and $\Wu{(1+t,t^{j_0})}$, $j_0\in J$.
\item Let $A=1+t^2$ and $a\notin\Z$. Then $d=2$, $g=2$, $H^+_A=\{\pm1\}$, and $H_A^-=\varnothing$. With $J=\{0,1\}$ the classes are $B=0$ and $B=\beta_0+\beta_1t$ with $[\beta_0:\beta_1]\in\mathbf P^1$ modulo $[\beta_0:\beta_1]\sim[\beta_0:-\beta_1]$; i.e. the one-parameter family $\Wu{(1+t^2,\,1+\lambda t)}$, $\lambda\in\C/\{\pm1\}$, together with $\Wu{(1+t^2,0)}$ and $\Wu{(1+t^2,t)}$.
\item Let $A=t^{-1}+t$ and $a\in\frac12+\Z$. Then $d=2$, $g=1$, and $H_A^-=\{-1\}$. With $J=\{-a-\frac12,-a+\frac12\}$, the flip interchanges the two coordinates of $B$ up to sign; so the classes are $B=0$ and the points of $\mathbf P^1$ modulo this involution.
\end{enumerate}
\end{example}

\subsection{The structures $\circ_w$}
Let $b=1$ and $a\in\Z$. By Lemma~\ref{lem:basic}(A), we may assume $a=0$. Then $\varepsilon_0(P+Q\eta)=Q_0$ is the coefficient of $I_0$, $s=0$ for both values of $\varepsilon$, $\Oo=\C O_3$ with $O_3(P)=D_0^2(P)\eta$, and $\ad(k\eta)(P)=D_0(kP)\eta$.

\begin{theorem}\label{thm:classcirc}
Let $w,w'\in\mathcal W(0,1)\setminus\{0\}$, $w=P+Q\eta$, and $\phi=\phi_{\varepsilon,\gamma}$. Then the following statements hold.
\begin{enumerate}
\item The algebras $\bigl(\mathcal W(0,1),\circ_w\bigr)$ and $\bigl(\mathcal W(0,1),\circ_{w'}\bigr)$ are isomorphic if and only if $f(w)=\mu^2w'$ for some automorphism $f=(\id+N)\sigma_{\varepsilon,0,\gamma,\mu}$ of $\mathcal W(0,1)$, i.e. if and only if
\begin{center}
$w'=\mu^{-2}\biggl(\varepsilon\phi(P)+\Bigl(\mu\phi(Q)+D_0\bigl(k\phi(P)\bigr)+c\,D_0^2\bigl(\phi(P)\bigr)\Bigr)\eta\biggr)$
\end{center}
for some $\varepsilon=\pm1$, $\gamma,\mu\in\C^*$, $k\in\Lp$, and $c\in\C$.
\item Every algebra $\bigl(\mathcal W(0,1),\circ_w\bigr)$ is isomorphic to exactly one of the following algebras:
\begin{enumerate}
\item $\circ_{Q\eta}$, where $Q$ is one of the normal forms of Theorem~\ref{thm:normalB} for $a=0$;
\item $\circ_{L_m}$ and $\circ_{L_m+I_0}$, $m\geq1$;
\item $\circ_{L_0+qI_0}$, $q\in\C$, where $q$ and $q'$ give isomorphic algebras if and only if $q'\in\U_4\,q$;
\item $\circ_{P+Q\eta}$, where $P=B_{p,\beta}$ is a normal form of width $d\geq1$ of Theorem~\ref{thm:normalB} $($with $a=0)$, and $Q\in\Lp_J$ for a fixed set $J\ni0$ of $d$ consecutive integers, taken modulo $\C\pi_J(D_0^2P)$ and modulo the action $Q\mapsto\mu^{-1}\pi_J\bigl(\phi_{\varepsilon,\gamma}(Q)\bigr)$ of the finite group $G_P=\bigl\{(\varepsilon,\gamma,\mu):\varepsilon\mu^{-2}\phi_{\varepsilon,\gamma}(P)=P\bigr\}$; here $\pi_J\colon\Lp\to\Lp_J$ is the projection along $D_0(P\Lp)$.
\end{enumerate}
\end{enumerate}
\end{theorem}
\begin{proof}
(A) Let $f=(\id+N)\sigma_{\varepsilon,0,\gamma,\mu}$ be an automorphism (Corollary~\ref{cor:LieAut}). The maps $\ad(k\eta)$ and $O_3$ produce no terms with $I_0$, and $\sigma_{\varepsilon,0,\gamma,\mu}(I_m)=\mu\gamma^mI_{\varepsilon m}$; hence $\varepsilon_0\circ f=\mu\,\varepsilon_0$. Therefore, $f(x\circ_wy)=\varepsilon_0(x)\varepsilon_0(y)f(w)$ and $f(x)\circ_{w'}f(y)=\mu^2\varepsilon_0(x)\varepsilon_0(y)w'$.

(B) We describe the orbits of the action $w\mapsto\mu^{-2}f(w)$.
\begin{steps}
\item If $P=0$, the action is $Q\mapsto\mu^{-1}\phi(Q)$, which is the action~\eqref{eq:B-act} for $a=0$; this gives (i).
\item If $P\neq0$, the action on $P$ is $P\mapsto\varepsilon\mu^{-2}\phi(P)$, which is again the action~\eqref{eq:B-act} for $a=0$; so we may assume that $P$ is one of the normal forms of Theorem~\ref{thm:normalB}. After that, $Q$ matters modulo $D_0(P\Lp)+\C D_0^2P$, and the stabilizer of $P$ acts on it by $Q\mapsto\mu^{-1}\phi(Q)$.
\item If $P=t^m$, $m\geq1$, then $D_0(t^m\Lp)=\img D_0=\{X:X_0=0\}$, so $Q$ reduces to $Q_0$. The stabilizer of $P$ consists of the elements with $\varepsilon=1$, $\gamma^m=\mu^2$, so $\mu$ is arbitrary, and it acts by $Q_0\mapsto\mu^{-1}Q_0$. Hence $Q_0\in\{0,1\}$, which gives (ii).
\item If $P=1$, then again $Q$ reduces to $q=Q_0$; the stabilizer is given by $\mu^2=\varepsilon$, i.e. $\mu\in\U_4$, and it acts by $q\mapsto\mu^{-1}q$, which gives (iii).
\item If $\wid(P)=d\geq1$, then $\Lp=\Lp_J\oplus D_0(P\Lp)$ by Lemma~\ref{lem:window} (for $a=0$), which gives (iv). The group $G_P$ is finite, since $\gamma^d$ and $\mu^2$ are determined by the extreme coefficients of $P$.
\end{steps}
Algebras from different items are not isomorphic, since the conditions $P=0$, the width of $P$, and $|\deg P|$ for monomial $P$ are invariants.
\end{proof}

\subsection{The classification}
Summarizing the results of this section, we obtain the algebraic classification of all transposed $\delta$-Poisson algebras on $\WW$.

\begin{theorem}\label{thm:classification}
Let $a,b,\delta\in\C$. Every transposed $\delta$-Poisson algebra $\bigl(\WW,\cdot,[\ ,\ ]\bigr)$ is isomorphic to exactly one algebra from the following list.
\begin{enumerate}
\item The algebra with the zero product $($for every $\delta)$.
\item The algebras $(\WW,\cdot_B)$ with $b\neq1$, $\delta=\frac1{1-b}$ $($for $b=-1$ these are the algebras $\Wu{(0,B)})$, and the algebras $(\WW,\star_B)$ with $b=1$, $\delta=1$, where $B$ is one of the following normal forms:
\begin{enumerate}
\item $B=t^j$, $j\in\Z$, where $t^j\sim t^{-2a-j}$ if $2a\in\Z$;
\item $B=B_{p,\beta}$, $p\in\Z$, $d\geq1$, $\beta\in\C^{d-1}$, where $(p,\beta)\sim\bigl(p,(\zeta^i\beta_i)_i\bigr)$ for $\zeta\in\U_d$, and $(p,\beta)\sim\bigl(-2a-p-d,(\zeta^i\beta_{d-i})_i\bigr)$ if $2a\in\Z$.
\end{enumerate}
\item The algebras $\Wu{(A,B)}$ with $b=-1$, $\delta=\frac12$, and a monomial $A$, listed in the table of Theorem~\ref{thm:monomial}.
\item The algebras $\Wu{(A,B)}$ with $b=-1$, $\delta=\frac12$, and $\wid(A)=d\geq1$, where $A$ is taken up to $A\sim A(\gamma t)$ and, if $2a\in\Z$, $A\sim-A(\gamma t^{-1})$, and $B\in\Lp_J$ for an admissible set $J$ of $d$ consecutive integers, taken modulo the action of the group $G_A$ of Theorem~\ref{thm:typeIII}.
\item The algebras $(\WW,\circ_w)$ with $b=1$, $a\in\Z$, $\delta=0$, where $w$ is one of the normal forms of Theorem~\ref{thm:classcirc}(B) $($after the identification $\WW\cong\mathcal W(0,1)$, $I_m\mapsto I_{m+a})$.
\end{enumerate}
\end{theorem}
\begin{proof}
The values of $\delta$ are given by Theorem~\ref{thm:TdPstructures}. Part (B) follows from Theorem~\ref{thm:normalB}, part (C) from Theorem~\ref{thm:monomial}, part (D) from Theorem~\ref{thm:typeIII}, and part (E) from Theorem~\ref{thm:classcirc}. Algebras from different parts are not isomorphic by the remarks at the beginning of this section and after Example~\ref{ex:inner}.
\end{proof}

\section{Derivations and related maps}\label{sec:der}

Throughout this section $\mathfrak A$ denotes one of the algebras $(\WW,\cdot_u)$ with $b\neq1$ (where $u=B\eta$, i.e. $\cdot_u=\cdot_B$, if $b\neq-1$), $(\WW,\star_B)$ with $b=1$, and $(\WW,\circ_w)$ with $b=1$, $a\in\Z$; we write $u=A+B\eta$, so that $A=0$ unless $b=-1$. By Theorem~\ref{thm:LieQDer}, every quasi-derivation of $\WW$ can be written as
\begin{equation}\label{eq:qder-form}
D=d+T_v+(1-b)R_{K\eta}+\Xi',\qquad F=d+R'_v+R_{K\eta}+\Xi,\qquad d=\ad(p+k\eta)+\nu\DI+O,
\end{equation}
where $p,k,v,K\in\Lp$, $\nu\in\C$, $O\in\Oo$, and $(\Xi',\Xi)\in\Ee_{a,b}$; here $\ad(p+k\eta)=\ad(\sum_ip_iL_i+\sum_ik_iI_i)$. We denote by $w_\Xi\in\Lp$ the parameter of the component $\mathfrak q_0(w_\Xi)$ or $\mathfrak q_1(w_\Xi)$ of $(\Xi',\Xi)$ (and $w_\Xi=0$ if there is no such component; in particular, $w_\Xi=0$ if $a\in\Z$ or $b\notin\{0,1\}$). For $b=-1$ we have $O=0$, $(\Xi',\Xi)=0$, $w_\Xi=0$, and $(T_v+2R_{K\eta},R'_v+R_{K\eta})=(2R_w,R_w)$ with $w=v+K\eta$. For $c\in\C$ we put
\begin{center}
$\mathcal L_c(p,\nu)=p\,D_a(B)+c\,D_0(p)\,B-\nu B$,\qquad $S_B^{(c)}=\bigl\{(p,\nu)\in\Lp\times\C:\ \mathcal L_c(p,\nu)=0\bigr\}$;
\end{center}
in the basis, the coefficient of $t^j$ in $\mathcal L_c(p,\nu)$ is $\sum_i\bigl(j+a+(c-1)i\bigr)p_i\beta_{j-i}-\nu\beta_j$.

\subsection{Quasi-derivations and $\delta$-derivations}

\begin{theorem}\label{thm:TPQDer}
Let $(D,F)$ be a quasi-derivation of $\WW$ written in the form~\eqref{eq:qder-form}. Then the following statements hold.
\begin{enumerate}
\item Let $b\neq1$. Then $(D,F)$ is a quasi-derivation of $(\WW,\cdot_u)$ if and only if
\begin{center}
$D_0(pA)=0$\qquad and\qquad $p\,D_a(B)+(b+2)\,D_0(p)\,B+D_a(kA)=\bigl(\nu-(1+b)v+w_\Xi\bigr)B$.
\end{center}
\item Let $b=1$. Then $(D,F)$ is a quasi-derivation of $(\WW,\star_B)$ if and only if
\begin{center}
$p\,D_a(B)+2\,D_0(p)\,B=(\nu-2v+w_\Xi)B$.
\end{center}
\item Let $b=1$ and $a\in\Z$. Then $(D,F)$ is a quasi-derivation of $(\WW,\circ_w)$ if and only if $\varepsilon_a\circ F=\kappa\,\varepsilon_a$ and $D(w)=2\kappa w$ for some $\kappa\in\C$; explicitly, if and only if $v=v_0$ is a constant, $K=-D_a^2(K_2)$, where $\mathfrak p_1(K_2)$ is the $\mathfrak p_1$-component of $(\Xi',\Xi)$, and $D(w)=2(\nu-v_0)w$.
\end{enumerate}
In particular, for $b=-1$ the quasi-derivations of $\Wu{u}$ are the pairs $(d+2R_w,\ d+R_w)$ with $d\in\Der\Wu{u}$ and $w\in\Wm$, and this decomposition is unique: $w=(D-F)(L_0)$.
\end{theorem}
\begin{proof}
\emph{Case $b=-1$.} By Theorem~\ref{thm:LieQDer}(A), $F=d+R_w$ and $D=d+2R_w$ with $d=\ad z+\nu\DI$, $z=p+k\eta$. Since $2w(uxy)=(wx)uy+xu(wy)$, the pair $(2R_w,R_w)$ is a quasi-derivation of $\cdot_u$, and hence $(D,F)$ is a quasi-derivation of $\Wu{u}$ if and only if $d\in\Der\Wu{u}$. Applying twice the third identity of Lemma~\ref{lem:Rw}, we get
\begin{center}
$[z,uxy]-[z,x]uy-ux[z,y]=\bigl([z,u]-2u[z,L_0]\bigr)xy$.
\end{center}
Moreover, $\DI(P+Q\eta)=Q\eta$ is a derivation of the standard product. Therefore,
\begin{center}
$d(x\cdot_uy)-d(x)\cdot_uy-x\cdot_ud(y)=c_d\,xy$,\quad where\quad $c_d=[z,u]-2u[z,L_0]+\nu\DI(u)=-D_0(pA)-\bigl(D_a(pB+kA)-\nu B\bigr)\eta$;
\end{center}
the last equality is a direct computation with~\eqref{eq:bracketA}. The right-hand side vanishes for all $x,y$ if and only if $c_d=0$ (take $x=y=L_0$). Since $D_a(pB)=pD_a(B)+D_0(p)B$, this is the condition in (A) for $b=-1$. The uniqueness of the decomposition follows from Theorem~\ref{thm:LieQDer}(A).

\emph{Case $b\neq-1$.}
\begin{steps}
\item The products $\cdot_B$ and $\star_B$ depend only on the Witt parts of the factors and take values in $\I$. The Witt part of $F(P+Q\eta)$ is $D_0(p)P-pD_0(P)+vP$. The restriction of $D$ to $\I$ is $Q\eta\mapsto\bigl(-pD_a(Q)-bD_0(p)Q+\nu Q+(1-b)vQ+w_\Xi Q\bigr)\eta$ for $b\neq1$; for $b=1$ the component $\mathfrak q_1(w_\Xi)$ acts by $D_a(X)\eta\mapsto D_a(w_\Xi X)\eta$, and the maps {\rm (E6)} vanish on $\img(D_a)\eta$.
\item Using~\eqref{eq:Dc-Leibniz}, we obtain
\begin{center}
$D(x\cdot_By)-F(x)\cdot_By-x\cdot_BF(y)=-\Bigl(pD_a(B)+(b+2)D_0(p)B-\bigl(\nu-(1+b)v+w_\Xi\bigr)B\Bigr)PP'\eta$,\\[1mm]
$D(x\star_By)-F(x)\star_By-x\star_BF(y)=-D_a\Bigl(\bigl(pD_a(B)+2D_0(p)B-(\nu-2v+w_\Xi)B\bigr)PP'\Bigr)\eta$.
\end{center}
The first expression vanishes for all $P,P'$ if and only if the coefficient vanishes; so does the second one, since $D_a(XPP')=0$ for $PP'\in\{1,t\}$ implies $X\in\C t^{-a}\cap\C t^{-a-1}=0$. This proves (A) and (B).
\item Let us consider $\circ_w$. If $\varepsilon_a(x)=0$ and $\varepsilon_a(y)=1$, then $0=D(x\circ_wy)=\varepsilon_a\bigl(F(x)\bigr)w$; hence $\varepsilon_a\circ F$ vanishes on $\ker\varepsilon_a$, i.e. $\varepsilon_a\circ F=\kappa\varepsilon_a$, and then the condition becomes $D(w)=2\kappa w$. The maps $\ad(p+k\eta)$ and $O$ take values in $\Lp+\img(D_a)\eta\subset\ker\varepsilon_a$. Hence, for $F$ as in~\eqref{eq:qder-form},
\begin{center}
$\varepsilon_a\bigl(F(x)\bigr)=\nu Q_{-a}-(vQ)_{-a}+(KP+K_2D_0^2P)_{-a}=\nu Q_{-a}-\sum_iv_iQ_{-a-i}+\sum_i\bigl(K_{-a-i}+i^2(K_2)_{-a-i}\bigr)P_i$.
\end{center}
This is equal to $\kappa Q_{-a}$ for all $P,Q$ if and only if $v=v_0$ is a constant, $\kappa=\nu-v_0$, and $K_{-a-i}=-i^2(K_2)_{-a-i}$ for all $i$, i.e. $K=-D_a^2(K_2)$.
\end{steps}
\end{proof}

As special cases we obtain the $\delta$-derivations and, in particular, the derivations of $\mathfrak A$.

\begin{corollary}\label{cor:TPdelta}
Let $\delta\in\C$. A linear map $\varphi$ is a $\delta$-derivation of $\mathfrak A$ if and only if one of the following holds:
\begin{enumerate}
\item $\delta=1$ and $\varphi$ is a derivation of $\mathfrak A$; the derivations are given by
\begin{enumerate}
\item $\Der(\WW,\cdot_u)=\bigl\{\ad(p+k\eta)+\nu\DI+O:\ D_0(pA)=0,\ pD_a(B)+(b+2)D_0(p)B+D_a(kA)=\nu B\bigr\}$; for $b\neq-1$ this is $\bigl\{\ad p+\nu\DI:(p,\nu)\in S_B^{(b+2)}\bigr\}\oplus\Nn$;
\item $\Der(\WW,\star_B)=\bigl\{\ad p+\nu\DI:(p,\nu)\in S_B^{(2)}\bigr\}\oplus\Nn$;
\item $\Der(\WW,\circ_w)=\bigl\{d\in\Der\WW:\ d(w)=2\nu_dw\bigr\}$, where $\nu_d$ is the coefficient of $\DI$ in $d$;
\end{enumerate}
\item $\delta=\frac12$, and $\varphi=R_w$ $(w\in\Wm)$ if $b=-1$, resp. $\varphi=c\,\id$ $(c\in\C)$ if $b\neq-1$;
\item $\mathfrak A=(\WW,\cdot_B)$, $b\notin\{0,\pm1\}$, $\delta=\frac1{1-b}$, and $\varphi=R_{K\eta}$ $(K\in\Lp)$;
\item $\mathfrak A=(\WW,\star_B)$, $a\in\Z$, $\delta=0$, and $\varphi=\varepsilon_a(\cdot)\,u$ $(u\in\WW)$;
\item $\mathfrak A=(\WW,\circ_w)$, $\delta=0$, $\varepsilon_a(w)=0$, and $\varphi=\varepsilon_a(\cdot)\,u$ $(u\in\WW)$;
\item $\varphi=0$.
\end{enumerate}
In particular, for $b=-1$ every quasi-derivation of $\Wu{u}$ is the sum of a derivation and a $\frac12$-derivation, and $\QDer\Wu{u}\cong\Der\Wu{u}\oplus\Wm$.
\end{corollary}
\begin{proof}
A $\delta$-derivation of $\mathfrak A$ is a $\delta$-derivation of $\WW$, so it is one of the maps listed in Corollary~\ref{cor:LieDelta}. For $\delta\neq0$ the pair $(\delta^{-1}\varphi,\varphi)$ is a quasi-derivation of $\mathfrak A$, to which Theorem~\ref{thm:TPQDer} applies.
\begin{steps}
\item A derivation $d$ of $\WW$ is written in the form~\eqref{eq:qder-form} with $v=0$, $K=0$, and $(\Xi',\Xi)=0$; so Theorem~\ref{thm:TPQDer} gives (A)(i) and (A)(ii). Every $N\in\Nn$ is a derivation of $\cdot_B$ and of $\star_B$, since $N$ does not change the Witt parts and vanishes on $\I$. In (A)(iii), $\varepsilon_a\bigl(d(x)\bigr)=\nu_d\varepsilon_a(x)$, since $\ad(p+k\eta)$ and $O$ take values in $\ker\varepsilon_a$; so Theorem~\ref{thm:TPQDer}(C) gives the condition $d(w)=2\nu_dw$.
\item For $b=-1$, $R_w$ is a $\frac12$-derivation of $\Wm$, and $2R_w(x\cdot_uy)=(wx)\cdot_uy+x\cdot_u(wy)$; for $b\neq-1$, $\varphi=c\,\id$ is a $\frac12$-derivation of every algebra.
\item For $\varphi=R_{K\eta}$ we have $\varphi(x\cdot_By)=0=\varphi(x)\cdot_By$, since $R_{K\eta}$ vanishes on $\I$ and takes values in $\I$.
\item For $\delta=0$ the condition on the product is $\varphi(x* y)=0$. For $\star_B$ it holds, since $x\star_By\in\img(D_a)\eta\subset\ker\varepsilon_a$, and for $\circ_w$ it reads $\varepsilon_a(x)\varepsilon_a(y)\varepsilon_a(w)u=0$.
\end{steps}
\end{proof}

\subsection{Derivations of the normal forms}
By Corollary~\ref{cor:TPdelta}(A), for $A=0$ (in particular, for all structures $\cdot_B$ and $\star_B$) the derivations are determined by the spaces $S_B^{(c)}$, where $c=b+2$ for $\cdot_B$ and $c=2$ for $\star_B$. For $b=-1$ we have $c=1$, and we write $S_B=S_B^{(1)}=\bigl\{(p,\nu): D_a(pB)=\nu B\bigr\}$.

\begin{proposition}\label{prop:SB}
Let $c\in\C$ and $B\in\Lp\setminus\{0\}$. Then the following statements hold.
\begin{enumerate}
\item If $B=\beta t^j$, then $S_B^{(c)}=\C(1,j+a)\oplus\bigoplus\C(t^e,0)$, where the sum is taken over all $e\in\Z\setminus\{0\}$ with $j+a+ce=0$. Thus $\dim S_B^{(c)}=2$ if $c\neq0$ and $-\frac{j+a}{c}\in\Z\setminus\{0\}$; $\dim S_B^{(c)}=1$ if $c\neq0$ and $-\frac{j+a}{c}\notin\Z\setminus\{0\}$, or $c=0\neq j+a$; and $S_B^{(c)}=\Lp\times\{0\}$ if $c=0=j+a$.
\item If $\wid(B)\geq1$ and $c\neq0$, then $\dim S_B^{(c)}\leq2$. Moreover, $(p,0)\in S_B^{(c)}$ with $p\neq0$ if and only if $p^c\,t^aB$ is a constant $($as a multivalued function$)$, and $c\,[p,q]=\nu q-\nu'p$ for all $(p,\nu),(q,\nu')\in S_B^{(c)}$, where $[p,q]=D_0(p)q-pD_0(q)$.
\item If $\wid(B)\geq1$ and $c=0$, then $S_B^{(0)}=\C\bigl(B/D_a(B),1\bigr)$ if $D_a(B)$ divides $B$ in $\Lp$, and $S_B^{(0)}=0$ otherwise.
\end{enumerate}
\end{proposition}
\begin{proof}
(A) For $B=\beta t^j$ we have $\mathcal L_c(p,\nu)=\beta\sum_e(j+a+ce)p_et^{e+j}-\nu\beta t^j$, which gives the statement.

(B) Let $c\neq0$. For $(p,\nu),(q,\nu')\in S_B^{(c)}$ we have $0=q\mathcal L_c(p,\nu)-p\mathcal L_c(q,\nu')=\bigl(c[p,q]-\nu q+\nu'p\bigr)B$, which gives the last statement. If $\nu=\nu'=0$, then $[p,q]=0$, i.e. $D_0(p/q)=0$ and $p\in\C q$; hence the kernel of the map $(p,\nu)\mapsto\nu$ on $S_B^{(c)}$ has dimension at most one, and $\dim S_B^{(c)}\leq2$. The equation $cD_0(p)/p=-D_a(B)/B$ integrates to $p^ct^aB={\rm const}$.

(C) For $c=0$ the equation reads $pD_a(B)=\nu B$, and $D_a(B)\neq0$ for non-monomial $B$.
\end{proof}

The bound in (B) is attained: for $b=-\frac52$ (so $c=-\frac12$), $a=\frac12$, and $B=1-t^{-1}$ one checks that
\begin{center}
$S_B^{(-1/2)}=\C(t-2+t^{-1},\,0)\oplus\C(2-2t^{-1},\,1)$
\end{center}
(here $t-2+t^{-1}=tB^2$ and $(tB^2)^{-1/2}t^{1/2}B=1$), so that $\Der\bigl(\mathcal W(\frac12,-\frac52),\cdot_B\bigr)$ contains, besides $\Nn$, two linearly independent derivations with non-zero Witt parts, $\ad(L_1-2L_0+L_{-1})$ and $\ad(2L_0-2L_{-1})+\DI$.

For $b=-1$ we obtain the following explicit description; here, for $a\in\Z$ and $B$ with $\beta_{-a}=0$, we write $D_a^{-1}B=\sum_{j\neq-a}\frac{\beta_j}{j+a}t^j$.

\begin{theorem}\label{thm:der-classes}
Let $b=-1$. For the algebras of Theorem~\ref{thm:classification} the following statements hold.
\begin{enumerate}
\item $\Der\Wu{0}=\Der\Wm=\{\ad z+\nu\DI:z\in\Wm,\ \nu\in\C\}$.
\item $\Der\Wu{(0,B)}=\bigl\{\ad(k\eta):k\in\Lp\bigr\}\oplus\bigl\{\ad p+\nu\DI:(p,\nu)\in S_B\bigr\}$, where:
\begin{enumerate}
\item for $B=t^j$: $S_B=\C(1,\,j+a)$ if $a\notin\Z$; $S_B={\rm span}\bigl\{(1,\,j+a),\,(t^{-a-j},0)\bigr\}$ if $a\in\Z$ and $j\neq-a$; and $S_B=\C(1,0)$ if $a\in\Z$ and $j=-a$;
\item for $\wid(B)\geq1$: $S_B=0$ if $a\notin\Z$. If $a\in\Z$, then $\dim S_B\leq1$, and $S_B\neq0$ if and only if $\beta_{-a}=0$ and $B$ divides $D_a^{-1}B+\kappa t^{-a}$ in $\Lp$ for some $($necessarily unique$)$ $\kappa\in\C$; in this case $S_B=\C(p_B,1)$ with $p_B=(D_a^{-1}B+\kappa t^{-a})/B$.
\end{enumerate}
\item For a monomial $A=ct^m$ we have:
\begin{center}
\small
\begin{tabular}{p{0.32\linewidth}p{0.48\linewidth}p{0.06\linewidth}}
\toprule
algebra & $\Der$ & $\dim$\\
\midrule
$\Wu{(ct^m,0)}$, $a\notin\Z$ & ${\rm span}\{\ad L_{-m},\ \DI\}$ & $2$\\
$\Wu{(ct^m,0)}$, $a\in\Z$ & ${\rm span}\{\ad L_{-m},\ \ad I_{-a-m},\ \DI\}$ & $3$\\
$\Wu{(ct^m,t^{-a})}$, $a\in\Z$ & ${\rm span}\{\ad L_{-m}-c^{-1}\ad I_{-a-2m},\ \ad I_{-a-m}\}$ & $2$\\
\bottomrule
\end{tabular}
\end{center}
\item If $\wid(A)\geq1$, then $\Der\Wu{(A,B)}=\C\DI$ for $B=0$, and $\Der\Wu{(A,B)}=0$ for $B\in\Lp_J\setminus\{0\}$ $($equivalently, for $B\notin D_a(A\Lp))$.
\end{enumerate}
\end{theorem}
\begin{proof}
(B) For $A=0$ the conditions of Corollary~\ref{cor:TPdelta}(A) reduce to $D_a(pB)=\nu B$, and $k$ is arbitrary.

(i) We have $D_a(pt^j)=\sum_e(e+j+a)p_et^{e+j}$; so $D_a(pt^j)=\nu t^j$ if and only if $\nu=(j+a)p_0$ and $(e+j+a)p_e=0$ for $e\neq0$.

(ii) Let $(p,\nu)\in S_B$ with $p\neq0$. Since $\wid(pB)=\wid(p)+\wid(B)$, $pB$ is not a monomial. If $\nu=0$, then $pB\in\ker D_a\subset\C t^{-a}$, a contradiction; thus the map $(p,\nu)\mapsto\nu$ is injective on $S_B$, and $\dim S_B\leq1$. If $a\notin\Z$ and $\nu\neq0$, then comparing the highest coefficients of $D_a(pB)$ and $\nu B$ we get $\deg^+p\leq0$, and comparing the lowest coefficients we get $\deg^-p\geq0$; so $p=p_0$ is a constant and $(j+a)p_0=\nu$ for all $j\in\supp B$, which is impossible for two distinct $j$. If $a\in\Z$ and $\nu=1$, then $D_a(pB)=B$ forces $\beta_{-a}=0$, and then $pB-D_a^{-1}B\in\ker D_a=\C t^{-a}$. Conversely, such $p$ satisfies $D_a(pB)=B$. If two values $\kappa\neq\kappa'$ were possible, then $B$ would divide $(\kappa-\kappa')t^{-a}$ and would be a monomial.

(C) By Corollary~\ref{cor:TPdelta}(A), $D_0(pct^m)=0$ forces $p=\lambda t^{-m}$, and the remaining condition is $D_a(\lambda t^{-m}B+ckt^m)=\nu B$. For $B=0$ this means $kt^m\in\ker D_a$, which gives $k=0$ for $a\notin\Z$ and $k\in\C t^{-a-m}$ for $a\in\Z$. For $B=t^{-a}$ the coefficient of $t^{-a}$ gives $\nu=0$, and then $\lambda t^{-m-a}+ckt^m\in\C t^{-a}$, i.e. $k=\kappa t^{-a-m}-\lambda c^{-1}t^{-a-2m}$.

(D) The condition $D_0(pA)=0$ means $pA\in\C$, which is possible only for $p=0$, since $\wid(A)\geq1$. If $B=0$, then $D_a(kA)=0$, and $k=0$ by Lemma~\ref{lem:window}. If $B\notin D_a(A\Lp)$, then $\nu=0$, and again $k=0$. A non-zero $B\in\Lp_J$ does not belong to $D_a(A\Lp)$ by Lemma~\ref{lem:window}.
\end{proof}

\begin{example}\label{ex:SB}
Let $a\in\Z$, $r\geq2$, and $\rho\in\C^*$.
\begin{enumerate}
\item For $B=t^{1-a}(t-\rho)^{r-1}$ we have $S_B=\C(\frac{t-\rho}{rt},\,1)$: indeed, $pB=\frac1r t^{-a}(t-\rho)^r$, $D_a(t^{-a}G)=t^{-a}D_0(G)$, and $D_0\bigl((t-\rho)^r\bigr)=rt(t-\rho)^{r-1}$.
\item For $B=t^{-a-r}(t-\rho)^{r-1}$ we have $S_B=\C(\frac{t-\rho}{r\rho},\,1)$, since $D_0\bigl((1-\rho t^{-1})^r\bigr)=r\rho\,t^{-r}(t-\rho)^{r-1}$.
\item For $a=-2$ and $B=1+t$ we get $p_B=-\frac12(1+t)$, and $\ad\bigl(-\frac12(L_0+L_1)\bigr)+\DI$ is a derivation of $\Wu{(0,1+t)}$ which is not of the form $\ad(k\eta)$.
\end{enumerate}
\end{example}

For the structures $\circ_w$, Corollary~\ref{cor:TPdelta}(A)(iii) gives, for instance, the following.

\begin{example}\label{ex:circ-der}
Let $a=0$ and $b=1$, and let $E=O_3$, i.e. $E(L_n)=n^2I_n$. A derivation $d=\ad(p+k\eta)+\nu\DI+cE$ of $\mathcal W(0,1)$ is a derivation of $\bigl(\mathcal W(0,1),\circ_w\bigr)$ if and only if the following holds:
\begin{enumerate}
\item for $w=L_m$, $m\geq1$: $-mp_0=2\nu$, $k_0=-cm$, $p_e=0$ for $e\notin\{0,m\}$, and $k_e=0$ for $e\notin\{0,-m\}$; so $\Der(\circ_{L_m})$ is $4$-dimensional, spanned by $\ad L_0-\frac m2\DI$, $\ad L_m$, $\ad I_{-m}$, and $E-m\,\ad I_0$;
\item for $w=L_m+I_0$, $m\geq1$: in addition, $\nu=0=p_0$ and $k_0=p_m-cm$; so $\Der(\circ_{L_m+I_0})$ is $3$-dimensional;
\item for $w=L_0+qI_0$: $\nu=0$ and $p,k\in\C$; so $\Der(\circ_{L_0+qI_0})={\rm span}\{\ad L_0,\ad I_0,E\}$.
\end{enumerate}
This follows by comparing the coefficients in $d(w)=2\nu w$, using $d(L_m)=\sum_e(e-m)p_eL_{e+m}+\sum_e(e+m)k_eI_{e+m}+cm^2I_m$ and $d(I_0)=\nu I_0-\sum_eep_eI_e$.
\end{example}

\section{Automorphisms and related maps}\label{sec:aut}

We keep the notation of Section~\ref{sec:der}.

\subsection{Quasi-automorphisms and automorphisms}

\begin{theorem}\label{thm:TPQAut}
Let $(\mathsf A,F)$ be a quasi-automorphism of $\WW$ written as in Theorem~\ref{thm:LieQAut}, where $(\Theta',\Theta)$ is a twist. Then the following statements hold.
\begin{enumerate}
\item Let $b\notin\{0,1\}$, so that $(\Theta',\Theta)$ is of type {\rm (T1)} with parameters $(\lambda,k,\varepsilon,\gamma,\mu)$. Then $(\mathsf A,F)$ is a quasi-automorphism of $(\WW,\cdot_B)$ if and only if $\mu\gamma^i\beta_i=\beta_{\varepsilon i+s-(1+b)k}$ for all $i$, that is,
\begin{center}
$\mu\,t^{s}B(\gamma t^\varepsilon)=t^{(1+b)k}B$.
\end{center}
\item Let $b=0$, so that $(\Theta',\Theta)$ is of type {\rm (T2)} with parameters $(\lambda,k,e,\varepsilon,\gamma,\mu)$. Then $(\mathsf A,F)$ is a quasi-automorphism of $(\WW,\cdot_B)$ if and only if $\varepsilon\mu\,t^{e}B(\gamma t^\varepsilon)=\lambda t^{k}B$.
\item Let $b=1$, so that $(\Theta',\Theta)$ is of type {\rm (T3)} with parameters $(\lambda,k,e,\varepsilon,\gamma,\mu)$. Then $(\mathsf A,F)$ is a quasi-automorphism of $(\WW,\star_B)$ if and only if $\varepsilon\mu\,t^{e}B(\gamma t^\varepsilon)=\lambda t^{k}B$.
\item Let $b=1$ and $a\in\Z$. Then $(\mathsf A,F)$ is a quasi-automorphism of $(\WW,\circ_w)$ if and only if $\varepsilon_a\circ F=\kappa\,\varepsilon_a$ and $\mathsf A(w)=\kappa^2w$ for some $\kappa\in\C^*$; explicitly, if and only if $k=0$, the $R_{K\eta}$- and $\mathfrak p_1(K_2)$-components of $N$ satisfy $K=-D_a^2(K_2)$, and $\mathsf A(w)=(\mu\gamma^{-a})^2w$.
\item Let $b=-1$ and $u\in\Wm$. Then a pair $(\mathsf A,F)$ of bijective linear maps is a quasi-automorphism of $\Wu{u}$ if and only if $F=R_w\circ f$ and $\mathsf A=R_{w^2}\circ f$ for some $f\in\Aut\Wu{u}$ and $w\in\Wm^\times$.
\end{enumerate}
\end{theorem}
\begin{proof}
\begin{steps}
\item The Witt part of $F(L_n)$ is $\lambda\varepsilon\gamma^nL_{\varepsilon n+k}$, since $N$ and $\Phi$ take values in $\I$; and $\mathsf A$ acts on $\I$ as $\Theta'$ does (up to $\Phi'$, which vanishes on $\img(D_a)\eta$), since $N'$ vanishes on $\I$.
\item For (A): $\mathsf A(L_n\cdot_BL_m)=\lambda^2\mu\sum_i\beta_i\gamma^{n+m+i}I_{\varepsilon(n+m+i)+s+(1-b)k}$ and $F(L_n)\cdot_BF(L_m)=\lambda^2\gamma^{n+m}\sum_j\beta_jI_{\varepsilon(n+m)+2k+j}$. Comparing the coefficients of $I_{\varepsilon(n+m)+2k+j}$ we get the condition.
\item For (B): $\mathsf A(L_n\cdot_BL_m)=\lambda\varepsilon\mu\sum_i\beta_i\gamma^{n+m+i}I_{\varepsilon(n+m+i)+k+e}$, and $F(L_n)\cdot_BF(L_m)$ is as in (2).
\item For (C): in the notation $x=P+Q\eta$ we have $\mathsf A\bigl(D_a(X)\eta\bigr)=\lambda\varepsilon\mu D_a\bigl(t^{k+e}\phi_{\varepsilon,\gamma}(X)\bigr)\eta$, so $\mathsf A(x\star_By)=\lambda\varepsilon\mu D_a\bigl(t^{k+e}\phi_{\varepsilon,\gamma}(BPP')\bigr)\eta$, while $F(x)\star_BF(y)=\lambda^2D_a\bigl(t^{2k}B\phi_{\varepsilon,\gamma}(PP')\bigr)\eta$. It remains to note that $D_a(XPP')=0$ for all $P,P'$ implies $X=0$.
\item For (D), the first part is proved as Theorem~\ref{thm:TPQDer}(C): taking $x=y\in\ker\varepsilon_a$ we get $\varepsilon_a\bigl(F(x)\bigr)^2w=0$, so $\ker\varepsilon_a\subset\ker(\varepsilon_a\circ F)$. Here $\Phi=0$, and $F=(\id+N)\Theta$. By (T3) with $k+e=s$, the coefficient of $I_{-a}$ in $\Theta(x)$ is $\mu\gamma^{-a+\varepsilon k}y_{-a+\varepsilon k}$, where $x=\sum_nx_nL_n+\sum_ny_nI_n$; it is proportional to $y_{-a}$ if and only if $k=0$, and then $\kappa=\mu\gamma^{-a}$. Finally, the coefficient of $I_{-a}$ in $N(x)$ is computed as in Theorem~\ref{thm:TPQDer}(C).
\item For (E): by Corollary~\ref{cor:LieQAut-m}, $F=R_w\circ f$ and $\mathsf A=R_{w^2}\circ f$ with $f\in\Aut\Wm$. Since $F(x)\cdot_uF(y)=R_{w^2}\bigl(f(x)\cdot_uf(y)\bigr)$ and $R_{w^2}$ is injective, the relation $\mathsf A(x\cdot_uy)=F(x)\cdot_uF(y)$ is equivalent to $f(x\cdot_uy)=f(x)\cdot_uf(y)$.
\end{steps}
\end{proof}

Note that (A) is applicable also to $b=-1$ and $u=B\eta$: then $(1+b)k=0$, in accordance with (E). Taking $\mathsf A=F$ (so $\lambda=1$, $k=0$, and $\Theta=\sigma$, see Corollary~\ref{cor:LieAut}), or using Theorem~\ref{thm:iso} with equal parameters, we obtain the automorphisms.

\begin{corollary}\label{cor:TPAut}
Let $f=(\id+N)\sigma_{\varepsilon,s,\gamma,\mu}$ be an automorphism of $\WW$, where $N\in\Nn$, and $N=\ad(k\eta)$ if $b=-1$. Then the following statements hold.
\begin{enumerate}
\item Let $b\neq1$. Then $f\in\Aut(\WW,\cdot_u)$ if and only if $A(t)=\varepsilon A(\gamma t^{\varepsilon})$ and $B(t)=\mu t^{s}B(\gamma t^{\varepsilon})-D_a(kA)$; for $b\neq-1$ this means $\mu t^sB(\gamma t^\varepsilon)=B$.
\item Let $b=1$. Then $f\in\Aut(\WW,\star_B)$ if and only if $\varepsilon\mu t^sB(\gamma t^\varepsilon)=B$.
\item Let $b=1$ and $a\in\Z$. Then $f\in\Aut(\WW,\circ_w)$ if and only if $f(w)=(\mu\gamma^{-a})^2w$.
\end{enumerate}
In particular, $\Aut(\WW,\cdot_u)$ is the stabilizer of $u$ under the action of Theorem~\ref{thm:iso}(A), and $\Aut(\WW,\diamond_B)=\exp(\Nn)\rtimes\Stab(B)$, where $\Stab(B)$ is the stabilizer of $B$ under the action~\eqref{eq:B-act} $($twisted by $\varepsilon$ for $\star_B)$.
\end{corollary}

\begin{remark}
For $b=-1$, the decomposition $F=R_w\circ f$ is unique, and the map $(\mathsf A,F)\mapsto F$ identifies the group of quasi-automorphisms of $\Wu{u}$ with the semidirect product $\{R_w : w\in\Wm^\times\}\rtimes\Aut\Wu{u}$; for instance, $\sigma_{\varepsilon,s,\gamma,\mu}\circ R_w=R_{w'}\circ\sigma_{\varepsilon,s,\gamma,\mu}$ with $w'=\phi_{\varepsilon,\gamma}(w_1)+\varepsilon\mu t^s\phi_{\varepsilon,\gamma}(w_2)\eta$, where $w=w_1+w_2\eta$.
\end{remark}

\subsection{Automorphisms of the normal forms}

\begin{theorem}\label{thm:aut-classes}
Let $b=-1$. For the algebras of Theorem~\ref{thm:classification} the following statements hold.
\begin{enumerate}
\item $\Aut\Wu{0}=\Aut\Wm$.
\item $\Aut\Wu{(0,B)}=\bigl\{\exp(\ad k\eta)\circ\sigma_{\varepsilon,s,\gamma,\mu} : k\in\Lp,\ \mu t^sB(\gamma t^\varepsilon)=B\bigr\}\cong\Lp\rtimes\Stab(B)$, where:
\begin{enumerate}
\item for $B=t^j$, $\Stab(B)=\bigl\{(1,0,\gamma,\gamma^{-j})\bigr\}\cong\C^*$, together with $\bigl\{(-1,-2a,\gamma,\gamma^{a})\bigr\}$ if $a\in\Z$ and $j=-a$;
\item for $B=B_{p,\beta}$ of width $d\geq1$, $\Stab(B)$ consists of the elements $(1,0,\gamma,\gamma^{-p})$ with $\gamma^{\,i}=1$ for all $i\in\supp B-p$, together with, if $2a\in\Z$ and $2p+d=-2a$, the elements $(-1,-2a,\gamma,\gamma^{-p-d})$ with $\gamma^d=1$ and $\beta_i=\gamma^{-i}\beta_{d-i}$ for all $i$.
\end{enumerate}
\item For a monomial $A=ct^m$ we have:
\begin{center}
\small
\begin{tabular}{p{0.3\linewidth}p{0.6\linewidth}}
\toprule
algebra & $\Aut$\\
\midrule
$\Wu{(ct^m,0)}$, $a\notin\Z$ & $\{\sigma_{1,0,\gamma,\mu}:\gamma\in\U_{|m|},\ \mu\in\C^*\}$\\
$\Wu{(ct^m,0)}$, $a\in\Z$ & $\bigl\{\exp(\kappa\ad I_{-a-m})\sigma_{1,0,\gamma,\mu}:\gamma\in\U_{|m|},\ \mu\in\C^*,\ \kappa\in\C\bigr\}$\\
$\Wu{(ct^m,t^{-a})}$, $a\in\Z$ & $\bigl\{\exp(\kappa\ad I_{-a-m})\sigma_{1,0,\gamma,\gamma^{a}}:\gamma\in\U_{|m|},\ \kappa\in\C\bigr\}$\\
\bottomrule
\end{tabular}
\end{center}
\item Let $\wid(A)=d\geq1$ and $B\in\Lp_J$. Then $\Aut\Wu{(A,B)}$ is the union of the sets
\begin{center}
$\{\sigma_{1,0,\gamma,\mu}:\gamma\in H_A^+,\ \mu\gamma^j\beta_j=\beta_j\text{ for all }j\}$\quad and\\
$\Bigl\{\exp(\ad k_{\gamma,\mu}\eta)\,\sigma_{-1,-2a,\gamma,\mu}:\gamma\in H_A^-,\ \pi_J\bigl(\mu t^{-2a}B(\gamma t^{-1})\bigr)=B\Bigr\}$,
\end{center}
where $k_{\gamma,\mu}$ is the unique solution of $D_a(kA)=\mu t^{-2a}B(\gamma t^{-1})-B$. In particular, $\Aut\Wu{(A,0)}\cong\U_g\times\C^*$ $($extended by $\Z_2$ if $H_A^-\neq\varnothing)$, and for $B\neq0$ the group $\Aut\Wu{(A,B)}$ is finite of order $g'$ or $2g'$, where $g=\gcd(\supp A)$, $g'=\gcd\bigl(g,\{j-j_1:j\in\supp B\}\bigr)$, and $j_1\in\supp B$.
\end{enumerate}
\end{theorem}
\begin{proof}
(A) is clear, since $\cdot_0=0$. (B) For $A=0$ the condition of Corollary~\ref{cor:TPAut} becomes $\mu t^sB(\gamma t^\varepsilon)=B$, with $k$ arbitrary; the stabilizers were found in the proof of Theorem~\ref{thm:normalB}.

(C) The condition $\varepsilon\gamma^mc\,t^{\varepsilon m}=ct^m$ forces $\varepsilon=1$ and $\gamma^m=1$. For $B=0$ the second condition is $kA\in\ker D_a$; hence $k=0$, resp. $k\in\C t^{-a-m}$. For $B=t^{-a}$, comparing the coefficients of $t^{-a}$ we get $\mu=\gamma^a$, and then $D_a(kA)=0$.

(D) By Corollary~\ref{cor:TPAut}, $\gamma\in H_A^{\pm}$. For $\varepsilon=1$, Theorem~\ref{thm:typeIII}(B) gives $k=0$ and $\mu B(\gamma t)=B$. For $\varepsilon=-1$, the condition is $\pi_J\bigl(\mu t^{-2a}B(\gamma t^{-1})\bigr)=B$, and $k$ is unique by Lemma~\ref{lem:window}. If $B\neq0$, the conditions $\mu\gamma^j=1$ for $j\in\supp B$ and $\gamma^g=1$ give a cyclic group of order $g'$, and the orientation-reversing elements form at most one coset of it.
\end{proof}

\begin{remark}\label{rem:standard}
The transposed Poisson algebra of~\cite{ls26} is $\Wu{(1,0)}$. By Theorem~\ref{thm:monomial}, $\Wu{(1,0)}\cong\Wu{(1,B)}$ for every $B$ if $a\notin\Z$, and if and only if $\beta_{-a}=0$ if $a\in\Z$. Theorems~\ref{thm:aut-classes} and~\ref{thm:der-classes} give $\Aut\Wu{(1,0)}\cong(\C^*)^2$ and $\Der\Wu{(1,0)}={\rm span}\{\ad L_0,\DI\}$ if $a\notin\Z$, and $\Aut\Wu{(1,0)}\cong\C\rtimes(\C^*)^2$ and $\Der\Wu{(1,0)}={\rm span}\{\ad L_0,\ad I_{-a},\DI\}$ if $a\in\Z$, in accordance with~\cite{ls26}.
\end{remark}

\begin{example}
Let $B=t^j$ and $b\neq1$. Then $\mu t^sB(\gamma t^\varepsilon)=\mu\gamma^jt^{s+\varepsilon j}$; so $\Aut(\WW,\cdot_{t^j})=\bigl\{(\id+N)\sigma_{1,0,\gamma,\gamma^{-j}}:N\in\Nn,\ \gamma\in\C^*\bigr\}\cong\exp(\Nn)\rtimes\C^*$, unless $a\in\Z$ and $j=-a$; in the latter case also the elements $(\id+N)\sigma_{-1,-2a,\gamma,\gamma^{a}}$ occur, and $\Aut(\WW,\cdot_{t^{-a}})\cong\exp(\Nn)\rtimes(\C^*\rtimes\Z_2)$. For $B=B_{p,\beta}$ of width $d\geq1$ the group $\Stab(B)$ is finite: it consists of the maps $\sigma_{1,0,\zeta,\zeta^{-p}}$ with $\zeta\in\U_d$ and $\zeta^i\beta_i=\beta_i$ for all $i$, and, if $2a\in\Z$, of the orientation-reversing elements described in the proof of Theorem~\ref{thm:normalB}.
\end{example}

The results of Sections~\ref{sec:der} and~\ref{sec:aut} for $b=-1$ are summarized in Table~\ref{tab:summary}. In all cases $\QDer\Wu{u}\cong\Der\Wu{u}\oplus\Wm$ via $(D,F)=(d+2R_w,d+R_w)$, and $\QAut\Wu{u}\cong\Wm^\times\rtimes\Aut\Wu{u}$ via $(\mathsf A,F)=(R_{w^2}f,R_wf)$.

\begin{table}[ht]
\centering
\small
\renewcommand{\arraystretch}{1.3}
\begin{tabular}{>{\raggedright\arraybackslash}p{0.24\linewidth}>{\raggedright\arraybackslash}p{0.29\linewidth}>{\raggedright\arraybackslash}p{0.39\linewidth}}
\toprule
algebra & $\Aut$ & $\Der$\\
\midrule
$u=0$ & $\Aut\Wm$ & $\Der\Wm$\\
$u=t^j\eta$ & $\Lp\rtimes\Stab(t^j)$, $\Stab\cong\C^*$ (or $\C^*\rtimes\Z_2$ if $j=-a\in\Z$) & $\ad(\I)\oplus\bigl\{\ad p+\nu\DI:(p,\nu)\in S_{t^j}\bigr\}$, $\dim S_{t^j}\in\{1,2\}$ \\
$u=B_{p,\beta}\eta$ & $\Lp\rtimes(\text{finite group})$ & $\ad(\I)$, plus at most one more dimension if $a\in\Z$\\
$u=ct^m$, $a\notin\Z$ & $\U_{|m|}\times\C^*$ & ${\rm span}\{\ad L_{-m},\DI\}$\\
$u=ct^m$, $a\in\Z$ & $\C\rtimes(\U_{|m|}\times\C^*)$ & ${\rm span}\{\ad L_{-m},\ad I_{-a-m},\DI\}$\\
$u=ct^m+t^{-a}\eta$, $a\in\Z$ & $\C\rtimes\U_{|m|}$ & ${\rm span}\{\ad L_{-m}-c^{-1}\ad I_{-a-2m},\ \ad I_{-a-m}\}$\\
$u=A$, $\wid(A)\geq1$ & $\U_g\times\C^*$ ($\rtimes\Z_2$ if $H_A^-\neq\varnothing$) & $\C\DI$\\
$u=A+B\eta$, $B\in\Lp_J\setminus\{0\}$ & finite of order $g'$ or $2g'$ & $0$\\
\bottomrule
\end{tabular}
\caption{Automorphisms and derivations of the transposed Poisson algebras $\Wu{u}$}\label{tab:summary}
\end{table}

\section{Local and $2$-local derivations and automorphisms}\label{sec:local}

In this section we prove that the Lie algebras $\WW$ and all transposed $\delta$-Poisson algebras on them have no local or $2$-local derivations and automorphisms other than the usual ones. The main tool is the following simple observation: the bracket of $\sum_ik_iI_i$ with $\sum_nP_nL_n$ is computed by a linear map whose image can be controlled by elementary recurrences for the coefficients.

\subsection{Auxiliary lemmas}\label{sec:local-aux}
For $c\in\C$ and $P\in\Lp$ we consider the linear maps $M_c(P)$ and $M(P)$ of $\Lp$ defined by
\begin{center}
$M_c(P)k=P\,D_c(k)-D_0(P)\,k$,\qquad $M(P)k=P\,D_a(k)+b\,D_0(P)\,k$;
\end{center}
thus $M_c(t^n)t^i=(i+c-n)t^{n+i}$ and $M(t^n)t^i=(i+a+bn)t^{n+i}$. Note that $M=M_a$ for $b=-1$, and $M_0(P)p=[p,P]$ is the Witt bracket. By~\eqref{eq:bracketA}, for $z=p+k\eta$ and $x=P+Q\eta$ we have
\begin{equation}\label{eq:bracketM}
[z,x]=[p,P]+\bigl(M(P)k-M(p)Q\bigr)\eta ;
\end{equation}
in particular, $[\sum_ik_iI_i,\sum_nP_nL_n]=\sum_j\bigl(M(P)k\bigr)_jI_j$. Every $O\in\Oo$ maps $P\in\Lp$ to an element of $\I$, which we write as $O(P)=O^\flat(P)\eta$. We put
\begin{center}
$V(P)=\img M(P)+\bigl\{O^\flat(P):O\in\Oo\bigr\}\subset\Lp$;
\end{center}
thus $\bigl\{N(P):N\in\Nn\bigr\}=V(P)\eta$. Finally, let $\mathcal P$ be the set of Laurent polynomials $\alpha t^n+\beta t^m$ with $\alpha,\beta\in\C^*$, $n<m$, $\gcd(n,m)=1$, and $m\neq-n$; for $P\in\mathcal P$, the equality $\varepsilon P(\gamma t^\varepsilon)=P$ holds only for $\varepsilon=\gamma=1$.

\begin{lemma}\label{lem:Mprop}
Let $c\in\C$ and $P,k\in\Lp$. Then the following statements hold.
\begin{enumerate}
\item $M_c(1)=D_c$, and $M_c(t^iP)=t^i\,M_{c-i}(P)$ for $i\in\Z$.
\item If $m\in\Z$ and $m+c=0$, then $M_c(P)(t^mX)=t^m\,M_0(P)X$.
\item $\phi_{1,\gamma}\bigl(M_c(P)k\bigr)=M_c(\phi_{1,\gamma}P)(\phi_{1,\gamma}k)$ and $\phi_{1,\gamma}\bigl(M(P)k\bigr)=M(\phi_{1,\gamma}P)(\phi_{1,\gamma}k)$.
\item The coefficient of $t^i$ in $M_c(1+t^n)k$ is $(i+c)k_i+(i+c-2n)k_{i-n}$.
\item If $P,k\neq0$, $n=\deg^+P$, and $d=\deg^+k$, then $M_c(P)k$ and $M(P)k$ have no terms of degree $>n+d$, and their coefficients of $t^{n+d}$ are $(d+c-n)P_nk_d$ and $(d+a+bn)P_nk_d$, respectively. The same holds for the lowest terms.
\end{enumerate}
\end{lemma}
\begin{proof}
All statements follow directly from the formulas $M_c(t^n)t^i=(i+c-n)t^{n+i}$ and $M(t^n)t^i=(i+a+bn)t^{n+i}$.
\end{proof}

\begin{lemma}\label{lem:recurrence}
Let $(a_r)_{r\in\Z}$ be a finitely supported sequence of complex numbers, $\theta\in\C$, and $e\in\C^*$, such that
\begin{center}
$(\theta+r)a_r+(\theta+r-2)a_{r-1}=e\,\delta_{r,0}$\qquad for all $r\in\Z$.
\end{center}
Then $\theta=1$.
\end{lemma}
\begin{proof}
Assume that $\theta\neq1$. The sequence is non-zero; let $r_0\leq r_1$ be the smallest and the largest index with $a_r\neq0$. The equations for $r=r_1+1$ and $r=r_0$ read
\begin{center}
$(\theta+r_1-1)a_{r_1}=e\,\delta_{r_1,-1}$\qquad and\qquad $(\theta+r_0)a_{r_0}=e\,\delta_{r_0,0}$.
\end{center}
Note that if $a_{r-1}=0$, $r\neq0$, and $\theta+r\neq0$, then $a_r=0$; and if $a_{r-1}\neq0$, $r\neq0$, and $\theta+r-2\neq0$, then $a_r\neq0$.

Let $r_1=-1$. Then $r_0\neq0$, so $\theta=-r_0$ with $r_0\leq-1$; $r_0=-1$ gives $\theta=1$, and $r_0=-2$ gives $\theta=2$ and $0=(\theta-2)a_{-1}=e$. So $r_0\leq-3$. The equation for $r=r_0+2$ gives $a_{r_0+2}=0$, and then $a_{r_0+3}=\ldots=a_{-1}=0$, which contradicts $(\theta-2)a_{-1}=e$.

Let $r_1\neq-1$. Then $\theta=1-r_1$, and $r_1\neq0$. If $r_0=0$, then $\theta a_0=e$, so $r_1\neq1$ and $r_1\geq2$; the equation for $r=r_1-1$ gives $a_{r_1-2}=0$, while $a_0\neq0$ gives $a_1,\ldots,a_{r_1-2}\neq0$, a contradiction. If $r_0\neq0$, then $\theta=-r_0$, so $r_0=r_1-1$ and $r_1\neq1$; hence $a_0=a_{-1}=0$, and the equation for $r=0$ gives $e=0$.
\end{proof}

\begin{lemma}\label{lem:monomial}
Let $n\in\Z\setminus\{0\}$, $j\in\Z$, $e\in\C^*$, and $k\in\Lp$. If the coefficients of $M_c(1+t^n)k$ and of $e\,t^j$ coincide at all exponents $j+rn$, $r\in\Z$, then $j+c=n$. In particular, $t^j\in\img M_c(1+t^n)$ only if $j+c=n$.
\end{lemma}
\begin{proof}
Put $a_r=k_{j+rn}$. By Lemma~\ref{lem:Mprop}(D), $(j+rn+c)a_r+(j+rn+c-2n)a_{r-1}=e\,\delta_{r,0}$; dividing by $n$ we obtain the recurrence of Lemma~\ref{lem:recurrence} with $\theta=(j+c)/n$.
\end{proof}

\begin{lemma}\label{lem:chain}
Let $i,n\in\Z$, $i\neq n$, $c\in\C$, and $y\in\Lp$. If for every $s\in\C^*$ there is $k\in\Lp$ with $M_c(t^i+st^n)k=s\,y$, then $y_j=0$ whenever $j+c\neq n+i$.
\end{lemma}
\begin{proof}
By Lemma~\ref{lem:Mprop}(A) we may assume $i=0$. Let $U=\img M_c(1+t^n)$. For $\gamma\in\C^*$ take $s=\gamma^{-n}$ and apply $\phi_{1,\gamma}$; by Lemma~\ref{lem:Mprop}(C), $\phi_{1,\gamma}(y)=\sum_j\gamma^jy_jt^j\in U$ for all $\gamma\in\C^*$. Taking finitely many values of $\gamma$ and inverting a Vandermonde matrix, we get $y_jt^j\in U$ for every $j$. If $y_j\neq0$, then $t^j\in U$, and Lemma~\ref{lem:monomial} gives $j+c=n$.
\end{proof}

\begin{lemma}\label{lem:localinner}
Let $c\in\C$, and let $T\colon\Lp\to\Lp$ be a linear map such that $T(P)\in\img M_c(P)$ for every $P\in\Lp$. Then there is $k_0\in\Lp$ with $T(P)=M_c(P)k_0$ for all $P$.
\end{lemma}
\begin{proof}
\begin{steps}
\item $T(1)=M_c(1)k_1$ for some $k_1$; replacing $T$ by $T-M_c(\cdot)k_1$ we may assume $T(1)=0$.
\item Let $y=T(t)$. For $s\in\C^*$ we have $T(1+st)=sy\in\img M_c(1+st)$, so, by Lemma~\ref{lem:chain}, $y$ is supported in $\{j:j+c=1\}$. Put $k_2=-t^{-1}y$; then $M_c(1)k_2=0$ and $M_c(t)k_2=y$. Replacing $T$ by $T-M_c(\cdot)k_2$ we may assume $T(1)=T(t)=0$.
\item Let $n\notin\{0,1\}$. For $i\in\{0,1\}$, $T(t^i+st^n)=sT(t^n)\in\img M_c(t^i+st^n)$; so, by Lemma~\ref{lem:chain}, $T(t^n)$ is supported both in $\{j:j+c=n\}$ and in $\{j:j+c=n+1\}$. Hence $T(t^n)=0$.
\end{steps}
\end{proof}

\begin{lemma}\label{lem:kernels}
Let $P\in\Lp\setminus\{0\}$. Then the following statements hold.
\begin{enumerate}
\item If $M_0(P)p=0$, i.e. $[p,P]=0$, then $p\in\C P$.
\item If $M_c(P)w=0$, then $w=0$ for $c\notin\Z$, and $w\in\C t^{-c}P$ for $c\in\Z$.
\item $\dim\ker M(P)\leq1$. If $a\in\Z$ and $b\in\Z_{\leq0}$, then $\ker M(P)=\C t^{-a}P^{-b}$. If $P$ has a simple root $\zeta\neq0$ and $\ker M(P)\neq0$, then $a\in\Z$ and $b\in\Z_{\leq0}$.
\item The image of $M(P)$ has codimension at least $\wid(P)$ in $\Lp$.
\end{enumerate}
\end{lemma}
\begin{proof}
(B) Let $w\neq0$, $n=\deg^+P$, and $d=\deg^+w$. By Lemma~\ref{lem:Mprop}(E), $(d+c-n)P_nw_d=0$, so $m=d-n=-c\in\Z$. By~\eqref{eq:Dc-Leibniz}, $M_c(P)(t^mP)=(m+c)t^mP^2=0$. Hence $w'=w-\frac{w_d}{P_n}t^mP$ lies in the kernel and $w'_d=0$; if $w'\neq0$, the same argument gives $\deg^+w'=d$, a contradiction. Part (A) is the case $c=0$ of (B).

(C) If $k\in\ker M(P)$ is non-zero, then $\deg^+k=-a-bn$ by Lemma~\ref{lem:Mprop}(E); so two elements of the kernel are proportional (otherwise a non-zero combination would have a smaller degree). If $a\in\Z$ and $b\in\Z_{\leq0}$, then $t^{-a}P^{-b}\in\Lp$ and, by~\eqref{eq:Dc-Leibniz}, $M(P)(t^{-a}P^{-b})=P^{1-b}D_a(t^{-a})=0$. Finally, let $M(P)k=0$ with $k\neq0$, and let $\zeta\neq0$ be a simple root of $P$. Considered as rational functions, $D_0(P)/P$ and $D_0(k)/k$ have at $\zeta$ simple poles with residues $\zeta$ and $\zeta\operatorname{ord}_\zeta(k)$; since $D_0(k)/k+a=-bD_0(P)/P$, we get $\operatorname{ord}_\zeta(k)=-b$, so $b\in\Z_{\leq0}$. Then $D_a(P^bk)=P^{b-1}M(P)k=0$, so $P^bk\in\C t^{-a}$, and $a\in\Z$.

(D) Let $m=\deg^-P$, $n=\deg^+P$, and let $e_1\ll0\ll e_2$. If $M(P)k$ is supported in $[m+e_1,n+e_2]$, then the extreme coefficients of Lemma~\ref{lem:Mprop}(E) show that $k$ is supported in $[e_1,e_2]$. Hence $\img M(P)\cap\Lp_{[m+e_1,n+e_2]}=M(P)\bigl(\Lp_{[e_1,e_2]}\bigr)$ has codimension at least $n-m$ in $\Lp_{[m+e_1,n+e_2]}$. If $\img M(P)+U=\Lp$ for a subspace $U$ of dimension $<n-m$, then, choosing the segment $[m+e_1,n+e_2]$ so large that it contains the supports of a basis of $U$, we get a contradiction.
\end{proof}

\begin{lemma}\label{lem:wittlocaut}
Let $T\colon\Lp\to\Lp$ be a linear map such that for every $P$ there are $\varepsilon_P=\pm1$ and $\gamma_P\in\C^*$ with $T(P)=\varepsilon_P\phi_{\varepsilon_P,\gamma_P}(P)$. Then $T=\varepsilon\phi_{\varepsilon,\gamma}$ for some $\varepsilon=\pm1$ and $\gamma\in\C^*$; that is, every local automorphism of $\Witt$ is an automorphism.
\end{lemma}
\begin{proof}
Write $T(t^n)=\varepsilon_n\gamma_n^nt^{\varepsilon_nn}$. For $m\neq n$, the hypothesis for $t^m+t^n$ gives $\varepsilon_m\gamma_m^mt^{\varepsilon_mm}+\varepsilon_n\gamma_n^nt^{\varepsilon_nn}=\varepsilon\gamma^mt^{\varepsilon m}+\varepsilon\gamma^nt^{\varepsilon n}$ for some $\varepsilon,\gamma$, and the monomials on both sides coincide, either in the same order or swapped. Using the pairs $(0,1)$ and $(0,n)$ we get $\varepsilon_n=E:=\varepsilon_1$ for all $n$; using the pairs $(1,n)$ we get $\gamma_n^n=\gamma_1^n$ for all $n$ (the swapped case occurs only for $n=-1$ and gives the same conclusion). Hence $T=E\phi_{E,\gamma_1}$.
\end{proof}

The next lemma is the main computational tool for arbitrary $b$.

\begin{lemma}\label{lem:twopoint}
Let $j\in\Z$, $n<m$ be integers, $r=m-n$, and put $c_l=j+a+bn+lr$ and $c'_l=j+a+bm+lr$. Suppose that $u_nt^{n+j}+u_mt^{m+j}\in\img M(t^n+t^m)$. Then the following statements hold.
\begin{enumerate}
\item If $c_0=0$ and $c_l\neq0$ for all $l<0$, then $u_n=0$.
\item If $c_l\neq0$ for all $l\notin\{0,1\}$ and $c'_l\neq0$ for all $l\neq0$, then $u_nc'_0=u_mc_0$.
\end{enumerate}
\end{lemma}
\begin{proof}
Let $M(t^n+t^m)k=u_nt^{n+j}+u_mt^{m+j}$ and $a_l=k_{j+lr}$. Comparing the coefficients of $t^{n+j+lr}$ we get
\begin{center}
$c_la_l+c'_{l-1}a_{l-1}=u_n\delta_{l,0}+u_m\delta_{l,1}$\qquad for all $l\in\Z$.
\end{center}
If $a_l=0$ for all $l$, then $u_n=u_m=0$. Otherwise, let $[l_0,l_1]$ be the smallest segment containing the support of $(a_l)$. (A) If $l_0<0$, then the equation for $l=l_0$ gives $c_{l_0}a_{l_0}=0$, a contradiction; so $a_{-1}=0$, and the equation for $l=0$ gives $u_n=c_0a_0=0$. (B) The equation for $l=l_1+1$ gives $c'_{l_1}a_{l_1}=u_n\delta_{l_1,-1}+u_m\delta_{l_1,0}$, and the equation for $l=l_0$ gives $c_{l_0}a_{l_0}=u_n\delta_{l_0,0}+u_m\delta_{l_0,1}$. Hence $l_1\in\{-1,0\}$ and $l_0\in\{0,1\}$, i.e. $l_0=l_1=0$. Thus $c_0a_0=u_n$ and $c'_0a_0=u_m$.
\end{proof}

For a finite set $S\subset\Z$ we put $\Lp_S={\rm span}\{t^N:N\in S\}$.

\begin{lemma}\label{lem:separation}
For every finite set $S\subset\Z$ there is $P\in\mathcal P$ such that $V(P)\cap\Lp_S=0$.
\end{lemma}
\begin{proof}
For $N\in S$ and $n\in\Z$ put $A_N(n)=N+a+(b-1)n$. Choose $n\neq0$ such that $A_N(n)\neq0$ for all $N\in S$ (if $b=1$, for all $N\in S\setminus\{-a\}$) and $n\neq N+a$ for all $N\in S$; this excludes finitely many values. Then choose a prime number $r$ so large that $r>2|n|$, $r$ is greater than the diameter of $S$, $r>|N-n+a|$ for $N\in S$ (if $a\in\Z$), and, for all $N\in S$ with $A_N(n)\neq0$, $r>|A_N(n)|$ and $A_N(n)+(b+l)r\neq0$ for all $l\in\Z$ (the last condition holds for large $r$: if $b\in\Z$, since $r\nmid A_N(n)$, and if $b\notin\Z$, since $|b+l|$ is bounded from below). Let $P=t^n+t^{n+r}$; then $P\in\mathcal P$.

The map $M(P)$ sends the span of $\{t^i:i\in R\}$ to the span of $\{t^i:i\in R+n\}$ for every residue class $R$ modulo $r$, and the elements $O^\flat(P)$ are supported in the class $n-a+r\Z$. By the choice of $r$, all elements of $S$ lie in different classes, none of them in the class $n-a+r\Z$. Hence, if $Y\in V(P)\cap\Lp_S$, then $Y_Nt^N\in\img M(P)$ for every $N\in S$. Let $N\in S$ with $A_N(n)\neq0$, and apply Lemma~\ref{lem:twopoint}(B) with $j=N-n$, $u_n=Y_N$, and $u_{n+r}=0$: here $c_l=A_N(n)+lr$ and $c'_l=A_N(n)+(b+l)r$, so the hypotheses hold, and $Y_Nc'_0=0$ with $c'_0\neq0$. Thus $Y_N=0$. Finally, if $b=1$ and $N=-a\in S$, then $Y_{-a}=0$, since for $b=1$ we have $\img M(P)=D_a(P\Lp)\subset\img D_a$.
\end{proof}

\begin{corollary}\label{cor:scalar}
Let $H\colon\Lp\to\Lp$ be a linear map such that for every $Q\in\Lp$ and every $P\in\mathcal P$ there is $\nu\in\C$ with $H(Q)-\nu Q\in V(P)$. Then $H=\nu_0\,\id$ for some $\nu_0\in\C$.
\end{corollary}
\begin{proof}
Fix $Q$ and let $S=\supp H(Q)\cup\supp Q$. For the polynomial $P$ of Lemma~\ref{lem:separation} we get $H(Q)-\nu Q\in V(P)\cap\Lp_S=0$. Thus $H(Q)\in\C Q$ for every $Q$, and $H$ is a scalar map.
\end{proof}

For $b\neq-1$ we also need the analogue of Lemma~\ref{lem:localinner} for the maps $M(P)$ and $V(P)$.

\begin{lemma}\label{lem:crossing}
Let $b\in\{0,1,2\}$, $r\geq1$, $n\leq0\leq n+2r$, $P=t^n+t^{n+r}+t^{n+2r}$, and $g\in\Lp$. If $PD_0(g)+bD_0(P)g$ is supported in $\{n,n+r,n+2r\}$, then $g$ is a constant.
\end{lemma}
\begin{proof}
Let $g\neq0$, $g_0=\deg^-g$, and $g_1=\deg^+g$. The coefficient of $t^{n+2r+g_1}$ in $PD_0(g)+bD_0(P)g$ is $\bigl(g_1+b(n+2r)\bigr)g_{g_1}$, and the coefficient of $t^{n+g_0}$ is $(g_0+bn)g_{g_0}$. Since $b\geq0$ and $n\leq0\leq n+2r$, the first one is non-zero if $g_1>0$, and the second one is non-zero if $g_0<0$. Hence $g_0\geq0\geq g_1$, i.e. $g$ is a constant.
\end{proof}

\begin{lemma}\label{lem:localinner-b}
Let $b\neq-1$, and let $U\colon\Lp\to\Lp$ be a linear map such that $U(P)\in V(P)$ for every $P\in\Lp$. Then there is $N\in\Nn$ such that $N(P)=U(P)\eta$ for all $P\in\Lp$.
\end{lemma}
\begin{proof}
\begin{steps}
\item \emph{Reduction to homogeneous maps.} By Lemma~\ref{lem:Mprop}(C) and the explicit form of $\Oo$, we have $V(\phi_{1,\gamma}P)=\phi_{1,\gamma}V(P)$. Write $U=\sum_jU_j$, where $U_j(t^n)=u_{n,j}t^{n+j}$; the sum is finite on every $P$, since $U(P)\in\Lp$. Then $\phi_{1,\gamma}^{-1}U\phi_{1,\gamma}=\sum_j\gamma^{-j}U_j$, and $\phi_{1,\gamma}^{-1}U(\phi_{1,\gamma}P)\in V(P)$. Taking finitely many values of $\gamma$ and inverting a Vandermonde matrix, we get $U_j(P)\in V(P)$ for all $j$ and $P$. We will show that $U_j(P)\eta=N_j(P)$, where $N_j=\kappa_j\ad I_j+O_j$ with $O_j\in\Oo$, and $O_j=0$ unless $a\in\Z$, $b\in\{0,1,2\}$, and $j=-a$. Since $\ad(I_j)(L_n)=(j+a+bn)I_{n+j}$ and $U(t^n)\in\Lp$, only finitely many $\kappa_j$ are non-zero; hence $N=\sum_jN_j\in\Nn$. So we may assume that $U(t^n)=u_nt^{n+j}$ for some fixed $j$. Put $C(n)=j+a+bn$.
\item \emph{The general case: $a\notin\Z$, or $b\notin\{0,1,2\}$, or $j\neq-a$.} Let $n\in\Z$ and $r>|j+a|$. For $P=t^n+t^{n+r}$, the elements of $\bigl\{O^\flat(P):O\in\Oo\bigr\}$ are supported in the class $n-a+r\Z$, while $U(P)=u_nt^{n+j}+u_{n+r}t^{n+r+j}$ is supported in the class $n+j+r\Z$; if $\Oo\neq0$, then $j+a\neq0$, and these classes are different. Hence $U(P)\in\img M(P)$, and we can apply Lemma~\ref{lem:twopoint} with $c_l=C(n)+lr$ and $c'_l=C(n+r)+lr=C(n)+(b+l)r$. If $C(n)=0$, then Lemma~\ref{lem:twopoint}(A) gives $u_n=0$. If $C(n)\neq0$, then for all sufficiently large $r$ the hypotheses of Lemma~\ref{lem:twopoint}(B) hold (as in the proof of Lemma~\ref{lem:separation}), and we get $u_nC(n+r)=u_{n+r}C(n)$. Hence, for any $n,n'$ with $C(n)C(n')\neq0$, choosing a sufficiently large $m$ with $C(m)\neq0$, we get $u_n/C(n)=u_m/C(m)=u_{n'}/C(n')$. Thus $u_n=\kappa C(n)$ for all $n$, i.e. $U(P)\eta=\kappa\ad(I_j)(P)$.
\item \emph{The exceptional case: $a\in\Z$, $b\in\{0,1,2\}$, and $j=-a$.} Write $U(P)=t^{-a}u(P)$, so that $u(t^n)=u_nt^n$. Since $M(P)(t^{-a}g)=t^{-a}\bigl(PD_0(g)+bD_0(P)g\bigr)$, the condition $U(P)\in V(P)$ means that $u(P)-O'(P)=PD_0(g)+bD_0(P)g$ for some $g$, where $O'(P)\in{\rm span}\{P,D_0P\}$ for $b=0$, $O'(P)\in\C D_0^2P$ for $b=1$, and $O'(P)\in\C D_0^3P$ for $b=2$. Let $P=t^n+t^{n+r}+t^{n+2r}$ with $n\leq0\leq n+2r$. Then $u(P)-O'(P)$ is supported in $\{n,n+r,n+2r\}$, so $g$ is a constant by Lemma~\ref{lem:crossing}. Hence, for every such triple $T=\{n,n+r,n+2r\}$ there are $\alpha,\beta\in\C$ with
\begin{center}
$u_m=\alpha+\beta m$\quad $(b=0)$,\qquad $u_m=\alpha m+\beta m^2$\quad $(b=1)$,\qquad $u_m=\alpha m+\beta m^3$\quad $(b=2)$\qquad for $m\in T$.
\end{center}
We show that $\alpha,\beta$ do not depend on $T$. The triples $(m-r,m,m+r)$ with $r\geq|m|$ are of the required form.

\emph{Let $b=0$.} Then $u_{m-r}-2u_m+u_{m+r}=0$ for $r\geq|m|$. For $m=0$ and $m=1$ this gives $u_{-r}=2u_0-u_r$ and $u_{r+1}-u_{r-1}=2(u_1-u_0)$ for $r\geq1$; hence $u_m=u_0+m(u_1-u_0)$ for all $m$.

\emph{Let $b=1$.} The triple $(-1,0,1)$ gives $u_0=0$. For $m\neq0$ put $v_m=u_m/m$; then $v_{m-r}-2v_m+v_{m+r}=0$ for $r>|m|$. Taking $(m,r)=(1,s+1)$ and $(m,r)=(q,q+s)$ with $q,s\geq1$, we get $v_{-s}+v_{s+2}=2v_1$ and $v_{-s}+v_{2q+s}=2v_q$; hence $v_{2q+s}-v_{s+2}=2(v_q-v_1)$. For $q=2$ this gives $v_{k+2}-v_k=2\delta$ for $k\geq3$, where $\delta=v_2-v_1$; then for arbitrary $q\geq2$ we get $v_q=v_1+(q-1)\delta$, and $v_{-s}=2v_1-v_{s+2}=v_1-(s+1)\delta$. Thus $u_m=\alpha m+\beta m^2$ for all $m$, with $\beta=\delta$ and $\alpha=v_1-\delta$.

\emph{Let $b=2$.} The triples $(-r,0,r)$ give $u_0=0$ and $u_{-r}=-u_r$. For $m\neq0$ put $w_m=u_m/m$; then $w_{-m}=w_m$, and for every triple $T$ as above not containing $0$ the points $(m^2,w_m)$, $m\in T$, lie on a line. Let $L$ be the line through $(1,w_1)$ and $(4,w_2)$. The triple $(-1,2,5)$ shows that $(25,w_5)\in L$; the triple $(-3,1,5)$ shows that $(9,w_3)\in L$; and the triples $(2-q,1,q)$ with $q\geq4$ show by induction that $(q^2,w_q)\in L$, since $\bigl((q-2)^2,w_{q-2}\bigr)\in L$ and $(q-2)^2\neq1$. Hence $w_m=\alpha+\beta m^2$ for all $m\neq0$, i.e. $u_m=\alpha m+\beta m^3$ for all $m$.

Finally, $u_m=\alpha+\beta m$ for $b=0$ means $U(P)\eta=\alpha O_1(P)+\beta O_2(P)$; $u_m=\alpha m+\beta m^2$ for $b=1$ means $U(P)\eta=\alpha\ad(I_{-a})(P)+\beta O_3(P)$; and $u_m=\alpha m+\beta m^3$ for $b=2$ means $U(P)\eta=\frac\alpha2\ad(I_{-a})(P)+\beta O_4(P)$.
\end{steps}
\end{proof}

\subsection{Test elements}\label{sec:test}
\noindent{\bf The case $b=-1$.} Fix $j_0\in\{0,1\}$ with $j_0+a\notin\{1,3,5,7\}$, and put, for $i=0,1,2,3$,
\begin{center}
$P_i=t^i(1+t)$,\qquad $v_i=P_i+t^{j_0}\eta=L_i+L_{i+1}+I_{j_0}$,\qquad $\Pi_i=\bigl\{t^i(1+t)(\alpha+\beta t):\alpha,\beta\in\C\bigr\}$.
\end{center}

\begin{lemma}\label{lem:test-m}
Let $b=-1$. Then the following statements hold.
\begin{enumerate}
\item $t^{j_0}\notin\img M_a(P_i)$ for $i=0,1,2,3$.
\item If $\lambda P_i-\lambda'P_{i+1}=0$, then $\lambda=\lambda'=0$; $\Pi_0\cap\Pi_2=0$; and $P_2,P_3\notin\Pi_0$.
\item If $X\in\Lp\setminus\{0\}$, $c\in\C$, and $D_c\bigl((\alpha+\beta t)(1+t)X\bigr)=0$, then $\alpha=\beta=0$.
\item Let $x=P+Q\eta$ with $P\neq0$ and $Q\notin\img M_a(P)$. If $d=\ad z+\nu\DI\in\Der\Wm$ and $d(x)=0$, then $\nu=0$ and $z=\lambda x+w\eta$ with $M_a(P)w=0$.
\item If $f\in\Aut\Wm$ and $f(v_i)=v_i$, then $f=\exp(\ad k\eta)$ with $M_a(P_i)k=0$.
\end{enumerate}
\end{lemma}
\begin{proof}
(A) If $M_a(P_i)k=t^{j_0}$, then, by Lemma~\ref{lem:Mprop}(A) and Lemma~\ref{lem:monomial} (with $n=1$), $j_0+a=1+2i$, contrary to the choice of $j_0$.
(B) We have $\lambda P_i-\lambda'P_{i+1}=t^i(1+t)(\lambda-\lambda't)$. If $(1+t)(\alpha+\beta t)=t^2(1+t)(\gamma+\delta t)$, then $\alpha+\beta t=\gamma t^2+\delta t^3$, so all coefficients vanish.
(C) If $\alpha+\beta t\neq0$, then $(\alpha+\beta t)(1+t)X$ has width at least $1$, whereas $\ker D_c\subset\C t^{-c}$ consists of monomials.
(D) By~\eqref{eq:bracketM}, $M_0(P)p=0$, so $p=\lambda P$ by Lemma~\ref{lem:kernels}(A), and $M_a(P)(k-\lambda Q)=-\nu Q$; since $Q\notin\img M_a(P)$, we get $\nu=0$.
(E) By Corollary~\ref{cor:LieAut}, the Witt part of $f(v_i)$ is $\varepsilon\bigl(\gamma^iL_{\varepsilon i}+\gamma^{i+1}L_{\varepsilon(i+1)}\bigr)=L_i+L_{i+1}$, so $\varepsilon=1$, $\gamma=1$, and $s=0$. The $\I$-part gives $M_a(P_i)k=(1-\mu)t^{j_0}$, so $\mu=1$ by (A).
\end{proof}

\begin{lemma}\label{lem:2locder-core-m}
Let $b=-1$, let $\Delta$ be a $2$-local derivation of $\Wm$, and let $i\in\{0,2\}$ be such that $\Delta(v_i)=\Delta(v_{i+1})=0$. Then for every $x=P+Q\eta$ one of the following holds: $\Delta(x)=0$; or $P\in\Pi_i\setminus\{0\}$; or $P=0$, $a\in\Z$, and $Q\in t^{-a}\Pi_i$.
\end{lemma}
\begin{proof}
Choose derivations $d,d'$ with $\Delta(x)=d(x)$, $d(v_i)=0$, and $\Delta(x)=d'(x)$, $d'(v_{i+1})=0$. By Lemma~\ref{lem:test-m}(A),(D), $d=\ad(\lambda v_i+w\eta)$ and $d'=\ad(\lambda'v_{i+1}+w'\eta)$ with $M_a(P_i)w=0=M_a(P_{i+1})w'$.

\emph{Let $P=0$.} Then $\Delta(x)=-\lambda M_a(P_i)Q\,\eta=-\lambda'M_a(P_{i+1})Q\,\eta$, so $M_a(\lambda P_i-\lambda'P_{i+1})Q=0$. If $\lambda P_i-\lambda'P_{i+1}=0$, then $\lambda=0$ and $\Delta(x)=0$. Otherwise, by Lemma~\ref{lem:kernels}(B), either $Q=0$, or $a\in\Z$ and $Q\in t^{-a}\Pi_i$.

\emph{Let $P\neq0$.} The Witt parts give $\lambda P_i-\lambda'P_{i+1}=\nu P$ by Lemma~\ref{lem:kernels}(A). If $\nu\neq0$, then $P\in\Pi_i$. If $\nu=0$, then $\lambda=\lambda'=0$ and $\Delta(x)=M_a(P)w\,\eta=M_a(P)w'\,\eta$. If $w=0$ or $w'=0$, then $\Delta(x)=0$. Otherwise $a\in\Z$, $w=\kappa t^{-a}P_i$, $w'=\kappa't^{-a}P_{i+1}$ with $\kappa\neq0$, and, by Lemma~\ref{lem:Mprop}(B), $M_0(P)(\kappa P_i-\kappa'P_{i+1})=0$; so $\kappa P_i-\kappa'P_{i+1}=\nu'P$ with $\nu'\neq0$, and $P\in\Pi_i$.
\end{proof}

\begin{lemma}\label{lem:2locaut-core-m}
Let $b=-1$, let $\Delta$ be a $2$-local automorphism of $\Wm$, and let $i\in\{0,2\}$ be such that $\Delta(v_i)=v_i$ and $\Delta(v_{i+1})=v_{i+1}$. Then $\Delta(x)=x$ for every $x=P+Q\eta$ with $P\notin\Pi_i\setminus\{0\}$.
\end{lemma}
\begin{proof}
By Lemma~\ref{lem:test-m}(E), $\Delta(x)=x+M_a(P)k\,\eta=x+M_a(P)k'\,\eta$ with $M_a(P_i)k=0=M_a(P_{i+1})k'$. If $M_a(P)k\neq0$, then, by Lemma~\ref{lem:kernels}(B), $a\in\Z$, $k=\kappa t^{-a}P_i$, $k'=\kappa't^{-a}P_{i+1}$ with $\kappa\neq0$, and, by Lemma~\ref{lem:Mprop}(B) and Lemma~\ref{lem:kernels}(A), $\kappa P_i-\kappa'P_{i+1}=\lambda P$ with $\lambda\neq0$. Hence $P\in\Pi_i\setminus\{0\}$.
\end{proof}

\medskip
\noindent{\bf The case $b\neq-1$.} We fix the polynomials $P_e=t^e(1+t+t^2)$, $e\in\Z$; they have width $2$ and the simple roots $e^{\pm2\pi i/3}$. By Lemma~\ref{lem:kernels}(D), $V(P_e)\neq\Lp$: for $b\neq0$ this follows from $\dim\Oo\leq1<2$, and for $b=0$ from $V(P)=P\Lp+\C t^{-a}D_0(P)$ (we have $\img M(P)=P\img D_a$ and $\Lp=\img D_a+\C t^{-a}$). An element $x=P+Q\eta$ is called a \emph{test element} if $P=P_e$ for some $e\in\Z$ and $Q\notin V(P)$. For $e\in\{0,3\}$ we put $\Pi_e=\bigl\{t^e(1+t+t^2)(\alpha+\beta t):\alpha,\beta\in\C\bigr\}$; clearly, $\Pi_0\cap\Pi_3=0$ and $P_3,P_4\notin\Pi_0$. Let $\Nn_P=\bigl\{N\in\Nn:N(P)=0\bigr\}$.

\begin{lemma}\label{lem:ann}
Let $b\neq-1$, and let $x=P+Q\eta$ be a test element. Then the following statements hold.
\begin{enumerate}
\item If $d\in\Der\WW$ and $d(x)=0$, then $d=\lambda\ad x+N$ with $\lambda\in\C$ and $N\in\Nn_P$.
\item If $f\in\Aut\WW$ and $f(x)=x$, then $f=\id+N$ with $N\in\Nn_P$.
\item Let $e\in\{0,1,3,4\}$. Then $\Nn_{P_e}=0$, unless $a\in\Z$ and $b\in\Z_{<0}$; in the latter case $\Nn_{P_e}=\C\ad(t^{-a}P_e^{-b}\eta)$.
\end{enumerate}
\end{lemma}
\begin{proof}
(A) Write $d=\ad(p+k\eta)+\nu\DI+O$. The Witt part of $d(x)$ is $[p,P]$, so $p=\lambda P$. The $\I$-part gives $M(P)(k-\lambda Q)+\nu Q+O^\flat(P)=0$, so $\nu Q\in V(P)$ and $\nu=0$. Then $N=\ad\bigl((k-\lambda Q)\eta\bigr)+O\in\Nn$ and $N(P)=0$.

(B) By Corollary~\ref{cor:LieAut}, $f=(\id+N)\sigma_{\varepsilon,s,\gamma,\mu}$, and $\varepsilon\phi_{\varepsilon,\gamma}(P_e)=P_e$. Comparing the supports and the coefficients we get $\varepsilon=1$ and $\gamma=1$ (for $\varepsilon=-1$ one would need $e=-1$, but $-\phi_{-1,\gamma}(t^{-1}+1+t)$ has constant term $-1$); hence $s=0$. The $\I$-part gives $(\mu-1)Q\in V(P)$, so $\mu=1$.

(C) If $\Oo=0$, then $\Nn_P=\bigl\{\ad(k\eta):M(P)k=0\bigr\}$, and the statement follows from Lemma~\ref{lem:kernels}(C). Let $\Oo\neq0$, i.e. $a\in\Z$ and $b\in\{0,1,2\}$, and write $k=t^{-a}g$. For $b=0$ we have $\Nn=\bigl\{R_{K\eta}+c\,t^{-a}D_0(\cdot)\eta\bigr\}$, and $KP+ct^{-a}D_0(P)=0$ forces $c=0$ (as $P$ does not divide $D_0(P)$) and $K=0$. For $b=1$, an element $N=\ad(k\eta)+cO_3$ satisfies $N(P)=t^{-a}D_0\bigl(gP+cD_0(P)\bigr)\eta$; so $N(P)=0$ means $gP+cD_0(P)=\kappa\in\C$, i.e. $S=1+t+t^2$ divides $\kappa t^{-e}-c(t+2t^2)$. Evaluating at the roots $\omega,\bar\omega$ of $S$ we get $\kappa\omega^{-e}=c(\omega+2\omega^2)$ and $\kappa\omega^{e}=c(\omega^2+2\omega)$; since $(\omega+2\omega^2)/(\omega^2+2\omega)=-\omega^2$ is not a cube root of unity, $c=0$, then $\kappa=0$ and $g=0$. For $b=2$, an element $N=\ad(k\eta)+cO_4$ satisfies $N(P)=0$ if and only if $PD_0(g)+2D_0(P)g+cD_0^3(P)=0$, i.e.
\begin{center}
$D_0(P^2g)=-cPD_0^3(P)$.
\end{center}
For $P=P_e$ the constant term of $PD_0^3(P)$ is zero, so $PD_0^3(P)=D_0(G)$ for some $G\in\Lp$, and $P^2g+cG=\kappa\in\C$. Evaluating at the roots $\omega,\omega^2$ of $S=1+t+t^2$, which are roots of $P_e$, we get $cG(\omega)=\kappa=cG(\omega^2)$. A direct computation gives
\begin{center}
$G(\omega)-G(\omega^2)=-\frac32(1+2\omega)$ for $e\in\{0,3\}$,\qquad $G(\omega)-G(\omega^2)=\frac32(1+2\omega)$ for $e\in\{1,4\}$
\end{center}
(and $0$ for $e=2$); hence $c=0$. Then $P^2g=\kappa$, and since $P^2$ is not a monomial, $\kappa=0$ and $g=0$.
\end{proof}

\begin{lemma}\label{lem:2loc-core}
Let $b\neq-1$, let $v_e=P_e+Q_e\eta$ $(e=0,1,3,4)$ be test elements, and let $i\in\{0,3\}$. Then the following statements hold.
\begin{enumerate}
\item Let $\Delta$ be a $2$-local derivation of $\WW$ with $\Delta(v_i)=\Delta(v_{i+1})=0$. Then for every $x=P+Q\eta$ one of the following holds: $\Delta(x)=0$; or $P\in\Pi_i\setminus\{0\}$; or $P=0$, $a\in\Z$, $b\in\Z_{<0}$, and $Q\in\C t^{-a}R^{-b}$ for some $R\in\Pi_i\setminus\{0\}$.
\item Let $\Delta$ be a $2$-local automorphism of $\WW$ with $\Delta(v_i)=v_i$ and $\Delta(v_{i+1})=v_{i+1}$. Then $\Delta(x)=x$ for every $x=P+Q\eta$ with $P\notin\Pi_i\setminus\{0\}$.
\end{enumerate}
\end{lemma}
\begin{proof}
Let us first show the following claim: \emph{if $N\in\Nn_{P_i}$, $N'\in\Nn_{P_{i+1}}$, and $N(P)=N'(P)\neq0$, then $P\in\C P_i\cup\C P_{i+1}$.} By Lemma~\ref{lem:ann}(C), we may assume that $a\in\Z$, $m=-b\geq2$, $N=\kappa\ad(t^{-a}P_i^m\eta)$, and $N'=\kappa'\ad(t^{-a}P_{i+1}^m\eta)$. Since $P_{i+1}=tP_i$, the condition $N(P)=N'(P)$ means $M(P)\bigl(t^{-a}P_i^m(\kappa-\kappa't^m)\bigr)=0$, so $P_i^m(\kappa-\kappa't^m)=\rho P^m$ for some $\rho\in\C$ by Lemma~\ref{lem:kernels}(C). If $\rho=0$, then $\kappa=\kappa'=0$ and $N(P)=0$. If $\rho\neq0$, then $q=P/P_i$ is a Laurent polynomial with $q^m=(\kappa-\kappa't^m)/\rho$. Comparing the widths, we get $\wid(q)\leq1$; and if $q=\alpha t^l+\beta t^{l+1}$ with $\alpha\beta\neq0$, then $q^m$ has $m+1\geq3$ non-zero terms, a contradiction. Hence $q$ is a monomial, i.e. $q\in\C$ or $q\in\C t$, as claimed.

(A) Choose derivations $d,d'$ with $\Delta(x)=d(x)$, $d(v_i)=0$, and $\Delta(x)=d'(x)$, $d'(v_{i+1})=0$. By Lemma~\ref{lem:ann}(A), $d=\lambda\ad v_i+N$ and $d'=\lambda'\ad v_{i+1}+N'$ with $N\in\Nn_{P_i}$ and $N'\in\Nn_{P_{i+1}}$. Let $P=0$. Then $\Delta(x)=-\lambda M(P_i)Q\,\eta=-\lambda'M(P_{i+1})Q\,\eta$, so $M(R)Q=0$ for $R=\lambda P_i-\lambda'P_{i+1}\in\Pi_i$. If $R=0$, then $\lambda=0$ and $\Delta(x)=0$. If $R\neq0$ and $Q\neq0$, then $R$ has a simple root $\zeta\neq0$ (one of the roots of $1+t+t^2$), so $a\in\Z$, $b\in\Z_{\leq0}$, and $Q\in\C t^{-a}R^{-b}$ by Lemma~\ref{lem:kernels}(C); for $b=0$ this gives $\Delta(x)=-\lambda P_iD_a(Q)\eta=0$. Let $P\neq0$. Then the Witt parts give $\lambda P_i-\lambda'P_{i+1}=\nu P$. If $\nu\neq0$, then $P\in\Pi_i$. If $\nu=0$, then $\lambda=\lambda'=0$ and $\Delta(x)=N(P)=N'(P)$, which is zero unless $P\in\Pi_i$, by the claim.

(B) For every $x$ there are automorphisms $g,g'$ with $\Delta(x)=g(x)=g'(x)$, $g(v_i)=v_i$, and $g'(v_{i+1})=v_{i+1}$. By Lemma~\ref{lem:ann}(B), $g=\id+N$ and $g'=\id+N'$ with $N\in\Nn_{P_i}$ and $N'\in\Nn_{P_{i+1}}$. Hence $\Delta(x)-x=N(P)=N'(P)$, which is zero unless $P\in\Pi_i$, by the claim.
\end{proof}

\subsection{Local and $2$-local derivations}

\begin{theorem}\label{thm:LieLocDer}
Every local derivation of the Lie algebra $\WW$ is a derivation.
\end{theorem}
\begin{proof}
Let $\Delta$ be a local derivation. By Theorem~\ref{thm:LieDer} and~\eqref{eq:bracketM}, for every $x=P+Q\eta$ there are $p_x,k_x\in\Lp$, $\nu_x\in\C$, and $O_x\in\Oo$ with
\begin{equation}\label{eq:locder}
\Delta(x)=[p_x,P]+\bigl(M(P)k_x-M(p_x)Q+\nu_xQ+O_x^\flat(P)\bigr)\eta .
\end{equation}
\begin{steps}
\item The Witt part $T(P)$ of $\Delta(P)$ lies in $\img M_0(P)$; by Lemma~\ref{lem:localinner}, $T=M_0(\cdot)p_0$, and, replacing $\Delta$ by $\Delta-\ad p_0$, we may assume $\Delta(\Lp)\subset\I$.
\item Now $\Delta(P)=U(P)\eta$ with $U(P)\in V(P)$ by~\eqref{eq:locder} with $Q=0$. For $b=-1$ we have $V(P)=\img M_a(P)$, and Lemma~\ref{lem:localinner} gives $U(P)\eta=\ad(k_0\eta)(P)$; for $b\neq-1$, Lemma~\ref{lem:localinner-b} gives $U(P)\eta=N_0(P)$ with $N_0\in\Nn$. Subtracting this derivation, we may assume $\Delta(\Lp)=0$.
\item By~\eqref{eq:locder} with $P=0$, $\Delta(\I)\subset\I$; write $\Delta(Q\eta)=H(Q)\eta$. For $x=P+Q\eta$ with $P\in\mathcal P$ we have $\Delta(x)=H(Q)\eta$; so $[p_x,P]=0$, $p_x=\lambda P$, and $H(Q)-\nu_xQ\in V(P)$ by~\eqref{eq:locder}. By Corollary~\ref{cor:scalar}, $H=\nu_0\,\id$.
\end{steps}
Thus the original map is the derivation $\ad p_0+N_0+\nu_0\DI$ (with $N_0=\ad(k_0\eta)$ for $b=-1$).
\end{proof}

\begin{theorem}\label{thm:TPLocDer}
Let $\mathfrak A$ be a transposed $\delta$-Poisson algebra on $\WW$. Then every local derivation of $\mathfrak A$ is a derivation of $\mathfrak A$.
\end{theorem}
\begin{proof}
For the zero product this is Theorem~\ref{thm:LieLocDer}. Let $\Delta$ be a local derivation of $\mathfrak A$. It is a local derivation of $\WW$, hence a derivation $d=\ad(p+k\eta)+\nu\DI+O$ of $\WW$ by Theorem~\ref{thm:LieLocDer}.

\emph{Case $b=-1$, $\mathfrak A=\Wu{u}$, $u=A+B\eta$.} For $i\in\{0,1\}$ choose $d_i=\ad z_i+\nu_i\DI\in\Der\Wu{u}$ with $d(v_i)=d_i(v_i)$. By Lemma~\ref{lem:test-m}(D), $\nu=\nu_i$ and $p+k\eta-z_i=\lambda_iv_i+w_i\eta$ with $M_a(P_i)w_i=0$. Since the conditions of Corollary~\ref{cor:TPdelta}(A) are affine in $(p,k,\nu)$, we get
\begin{center}
$D_0(pA)=\lambda_iD_0(P_iA)$,\qquad $D_a(pB+kA)-\nu B=\lambda_iD_a(P_iB+t^{j_0}A)+D_a(w_iA)$\qquad $(i=0,1)$.
\end{center}
Let $A\neq0$. Then $D_0\bigl((\lambda_0-\lambda_1t)(1+t)A\bigr)=0$, so $\lambda_0=\lambda_1=0$ by Lemma~\ref{lem:test-m}(C), and $D_0(pA)=0$. Then $D_a(pB+kA)-\nu B=D_a(w_0A)=D_a(w_1A)$. If $w_0=0$ or $w_1=0$, we are done. Otherwise $a\in\Z$ and $w_i=\kappa_it^{-a}P_i$; since $D_a(t^{-a}X)=t^{-a}D_0(X)$, we get $D_0\bigl((\kappa_0-\kappa_1t)(1+t)A\bigr)=0$, so $\kappa_0=0$, i.e. $w_0=0$. Let $A=0$. Then $D_a(pB)-\nu B=\lambda_0D_a(P_0B)=\lambda_1D_a(P_1B)$; hence $B=0$ or $\lambda_0=0$ by Lemma~\ref{lem:test-m}(C), and in both cases $D_a(pB)=\nu B$.

\emph{Case $b\neq-1$.}
\begin{steps}
\item \emph{The products $\cdot_B$ and $\star_B$.} Let $c=b+2$ for $\cdot_B$ and $c=2$ for $\star_B$; by Corollary~\ref{cor:TPdelta}, we have to show that $Y=\mathcal L_c(p,\nu)$ is zero. For $e\in\{0,1,2\}$ choose test elements $x_e=P_e+Q_e\eta$ and derivations $d_e\in\Der\mathfrak A$ with $d(x_e)=d_e(x_e)$. By Lemma~\ref{lem:ann}(A), $d-d_e=\lambda_e\ad x_e+N_e$, so $(p,\nu)-(p_e,\nu_e)=(\lambda_eP_e,0)$, and, since $\mathcal L_c(p_e,\nu_e)=0$,
\begin{center}
$Y=\lambda_e\,\mathcal L_c(P_e,0)=\lambda_e\,t^eZ_e$,\quad where\quad $Z_e=\mathcal L_c(1+t+t^2,0)+ce(1+t+t^2)B$.
\end{center}
If $Y\neq0$, then $\lambda_e\neq0$ for all $e$, and the relation $Z_2=2Z_1-Z_0$ gives $Y(\lambda_2^{-1}t^{-2}-2\lambda_1^{-1}t^{-1}+\lambda_0^{-1})=0$, which is impossible. Thus $Y=0$.
\item \emph{The products $\circ_w$.} By Corollary~\ref{cor:TPdelta}(A)(iii), we have to show $d(w)=2\nu w$. Let $x_s=w+sI_{-a}$, where $s\in\C$ is such that $\varepsilon_a(x_s)\neq0$, and choose $d_s\in\Der(\WW,\circ_w)$ with $d(x_s)=d_s(x_s)$. Applying $\varepsilon_a$ we get $\nu=\nu_{d_s}$; so $g_s=d-d_s=\ad(p_s+k_s\eta)+O_s$ and $g_s(x_s)=0$. Hence $d(w)-2\nu w=g_s(w)=-s\,g_s(I_{-a})=s\,t^{-a}D_0(p_s)\eta\in\I$. If $w=P_w+Q_w\eta$ with $P_w\neq0$, then $d(w)=d_w(w)=2\nu_{d_w}w$ for some $d_w\in\Der(\WW,\circ_w)$, so $d(w)-2\nu w=2(\nu_{d_w}-\nu)w\in\I$ gives $\nu_{d_w}=\nu$ and $d(w)=2\nu w$. If $P_w=0$ and $\varepsilon_a(w)\neq0$, we take $s=0$, and then $d(w)-2\nu w=0$. If $P_w=0$ and $\varepsilon_a(w)=0$, then $g_s(x_s)=-D_a\bigl(p_s(Q_w+st^{-a})\bigr)\eta=0$ gives $p_s(Q_w+st^{-a})\in\C t^{-a}$; since $Q_w+st^{-a}$ is not a monomial for $s\neq0$, we get $p_s=0$, and again $d(w)=2\nu w$.
\end{steps}
\end{proof}

\begin{theorem}\label{thm:2locder}
Every $2$-local derivation of the Lie algebra $\WW$ is a derivation. For every transposed $\delta$-Poisson algebra $\mathfrak A$ on $\WW$, every $2$-local derivation of $\mathfrak A$ is a derivation of $\mathfrak A$.
\end{theorem}
\begin{proof}
Let $\Delta$ be a $2$-local derivation of $\WW$.

\emph{Case $b=-1$.} Subtracting a suitable derivation, we may assume $\Delta(v_0)=\Delta(v_1)=0$. By Lemma~\ref{lem:2locder-core-m} with $i=0$ and Lemma~\ref{lem:test-m}(B), $\Delta(v_2)=\Delta(v_3)=0$. If $\Delta(x)\neq0$, then, applying Lemma~\ref{lem:2locder-core-m} with $i=0$ and $i=2$, we get $P\in(\Pi_0\cap\Pi_2)\setminus\{0\}$, or $P=0$ and $Q\in t^{-a}(\Pi_0\cap\Pi_2)=0$; both are impossible. Hence $\Delta=0$.

\emph{Case $b\neq-1$.} Subtracting a suitable derivation, we may assume $\Delta(v_0)=\Delta(v_1)=0$. By Lemma~\ref{lem:2loc-core}(A) with $i=0$, $\Delta(v_3)=\Delta(v_4)=0$, since $P_3,P_4\notin\Pi_0$. If $\Delta(x)\neq0$, then, applying Lemma~\ref{lem:2loc-core}(A) with $i=0$ and $i=3$, we get either $P\in(\Pi_0\cap\Pi_3)\setminus\{0\}$, which is impossible, or $P=0$ and $0\neq Q\in\C t^{-a}R^{-b}\cap\C t^{-a}R'^{-b}$ with $R\in\Pi_0\setminus\{0\}$, $R'\in\Pi_3\setminus\{0\}$. In the latter case $(R/R')^{-b}\in\C^*$, so $R\in\C R'$, which contradicts $\Pi_0\cap\Pi_3=0$. Hence $\Delta=0$.

Thus $\Delta$ is a derivation of $\WW$. If $\Delta$ is a $2$-local derivation of $\mathfrak A$, then it is a derivation of $\WW$ and a local derivation of $\mathfrak A$; hence it is a derivation of $\mathfrak A$ by Theorem~\ref{thm:TPLocDer}.
\end{proof}

\subsection{Local and $2$-local automorphisms}

\begin{theorem}\label{thm:LieLocAut}
Every local automorphism of the Lie algebra $\WW$ is an automorphism.
\end{theorem}
\begin{proof}
Let $\Delta$ be a local automorphism, $\Delta(x)=f_x(x)$ with $f_x=(\id+N_x)\sigma_x\in\Aut\WW$.
\begin{steps}
\item Every automorphism preserves $\I$; so $\Delta(\I)\subset\I$, and $\Delta$ induces a local automorphism of $\Witt=\WW/\I$, which is an automorphism $\varepsilon\phi_{\varepsilon,\gamma}$ by Lemma~\ref{lem:wittlocaut}. If $\varepsilon=-1$, then $f_x$ has $\varepsilon=-1$ for $x=P$ with $\supp P\neq-\supp P$, so $2a\in\Z$ by Corollary~\ref{cor:LieAut}. Composing with $\sigma_{\varepsilon,s,\gamma,1}^{-1}$, we may assume that the Witt part of $\Delta(P)$ is $P$ for every $P$.
\item Then $\sigma_x(P)=P$, so $\Delta(P)=P+N_x(P)$, i.e. $\Delta(P)=P+U(P)\eta$ with $U(P)\in V(P)$ for all $P$. By Lemma~\ref{lem:localinner} (for $b=-1$) or Lemma~\ref{lem:localinner-b} (for $b\neq-1$), there is $N_0\in\Nn$ with $U(P)\eta=N_0(P)$; composing with $(\id+N_0)^{-1}=\id-N_0$, we may assume $\Delta(P)=P$ for all $P$.
\item Write $\Delta(Q\eta)=H(Q)\eta$. For $x=P+Q\eta$ with $P\in\mathcal P$, the automorphism $\sigma_x$ fixes $P$, so $\sigma_x=\sigma_{1,0,1,\mu_x}$, and $\Delta(x)=P+H(Q)\eta=P+(\mu_xQ)\eta+N_x(P)$. Hence $H(Q)-\mu_xQ\in V(P)$, and $H=\mu_0\,\id$ by Corollary~\ref{cor:scalar}; here $\mu_0\neq0$, since $\Delta(I_0)\neq0$.
\end{steps}
Thus the original map is the automorphism $\sigma_{\varepsilon,s,\gamma,1}(\id+N_0)\sigma_{1,0,1,\mu_0}$.
\end{proof}

\begin{theorem}\label{thm:TPLocAut}
Let $\mathfrak A$ be a transposed $\delta$-Poisson algebra on $\WW$. Then every local automorphism of $\mathfrak A$ is an automorphism of $\mathfrak A$.
\end{theorem}
\begin{proof}
For the zero product this is Theorem~\ref{thm:LieLocAut}. Let $\Delta$ be a local automorphism of $\mathfrak A$; by Theorem~\ref{thm:LieLocAut}, $\Delta=f\in\Aut\WW$.

\emph{Case $b=-1$, $\mathfrak A=\Wu{u}$.} For $i\in\{0,1\}$ choose $g_i\in\Aut\Wu{u}$ with $f(v_i)=g_i(v_i)$. By Lemma~\ref{lem:test-m}(E), $f=g_i\circ\exp(\ad k_i\eta)$ with $M_a(P_i)k_i=0$; so $\exp\bigl(\ad(k_1-k_0)\eta\bigr)\in\Aut\Wu{u}$, i.e. $D_a\bigl((k_1-k_0)A\bigr)=0$ by Corollary~\ref{cor:TPAut}. We claim that $D_a(k_0A)=0$. This is clear if $A=0$, $k_0=0$, or $k_1=0$. Otherwise, by Lemma~\ref{lem:kernels}(B), $a\in\Z$, $k_i=\kappa_it^{-a}P_i$, and $D_0\bigl((\kappa_0-\kappa_1t)(1+t)A\bigr)=0$; so $\kappa_0=0$ by Lemma~\ref{lem:test-m}(C), a contradiction. Hence $f=g_0\circ\exp(\ad k_0\eta)\in\Aut\Wu{u}$.

\emph{Case $b\neq-1$.}
\begin{steps}
\item For $\cdot_B$ and $\star_B$, let $x$ be a test element and $f_x\in\Aut\mathfrak A$ with $f(x)=f_x(x)$. By Lemma~\ref{lem:ann}(B), $f_x^{-1}f=\id+N$ with $N\in\Nn$, and $\id+N\in\Aut\mathfrak A$ by Lemma~\ref{lem:sigma}; hence $f=f_x(\id+N)\in\Aut\mathfrak A$.
\item For $\circ_w$, let $\kappa_g$ denote the scalar with $\varepsilon_a\circ g=\kappa_g\varepsilon_a$ for $g\in\Aut\WW$ (see the proof of Theorem~\ref{thm:classcirc}). Let $x_s=w+sI_{-a}$ with $\varepsilon_a(x_s)\neq0$, and $f_s\in\Aut\mathfrak A$ with $f(x_s)=f_s(x_s)$. Then $g=f_s^{-1}f$ fixes $x_s$, so $\kappa_g=1$, and $g=(\id+N)\sigma_{\varepsilon,s',\gamma,\mu}$ with $\mu\gamma^{-a}=\kappa_g=1$ fixes $I_{-a}$. Hence $g(w)=w$, and $f(w)=f_s(w)=\kappa_{f_s}^2w=\kappa_f^2w$, since $\kappa_f=\kappa_{f_s}\kappa_g=\kappa_{f_s}$. By Corollary~\ref{cor:TPAut}(C), $f\in\Aut\mathfrak A$.
\end{steps}
\end{proof}

\begin{theorem}\label{thm:2locaut}
Every $2$-local automorphism of the Lie algebra $\WW$ is an automorphism. For every transposed $\delta$-Poisson algebra $\mathfrak A$ on $\WW$, every $2$-local automorphism of $\mathfrak A$ is an automorphism of $\mathfrak A$.
\end{theorem}
\begin{proof}
Let $\Delta$ be a $2$-local automorphism of $\WW$. For $b=-1$ we use the test elements $v_0,v_1,v_2,v_3$ and Lemma~\ref{lem:2locaut-core-m}, and for $b\neq-1$ the test elements $v_0,v_1,v_3,v_4$ and Lemma~\ref{lem:2loc-core}(B). Composing $\Delta$ with a suitable automorphism, we may assume that $\Delta$ fixes the first two test elements. By the corresponding lemma, $\Delta$ fixes the other two test elements, and then, applying the lemma to both pairs, $\Delta(x)=x$ for all $x$ with $P\notin(\Pi_0\cap\Pi_2)\setminus\{0\}$, resp. $P\notin(\Pi_0\cap\Pi_3)\setminus\{0\}$, i.e. for all $x$. Hence $\Delta$ is an automorphism of $\WW$. If $\Delta$ is a $2$-local automorphism of $\mathfrak A$, then it is an automorphism of $\WW$ and a local automorphism of $\mathfrak A$; hence it is an automorphism of $\mathfrak A$ by Theorem~\ref{thm:TPLocAut}.
\end{proof}

Combining Theorems~\ref{thm:LieLocDer}--\ref{thm:2locaut}, we obtain the following statement.

\begin{corollary}\label{cor:local}
Let $a,b,\delta\in\C$, and let $\mathfrak A=\bigl(\WW,\cdot,[\ ,\ ]\bigr)$ be a transposed $\delta$-Poisson algebra. Then the local and $2$-local derivations of $\mathfrak A$ coincide with its derivations, and the local and $2$-local automorphisms of $\mathfrak A$ coincide with its automorphisms. All of them are given explicitly by Corollaries~\ref{cor:TPdelta} and~\ref{cor:TPAut} $($see also Theorems~\ref{thm:der-classes} and~\ref{thm:aut-classes} for $b=-1)$; for the zero product one obtains the derivations and the automorphisms of the Lie algebra $\WW$ $($Theorem~\ref{thm:LieDer} and Corollary~\ref{cor:LieAut}$)$.
\end{corollary}

\section*{Declarations}

\textbf{Competing Interests.} The authors have no competing interests to declare that are relevant to the content of this article.

\textbf{Funding Information.} The work is supported by FCT 2023.08031.CEECIND and UID/00212/2025.

\textbf{Author contribution.} All authors contributed equally to the conception and design of the study.  

\textbf{Data Availability Statement.} Data sharing is not applicable to this article as no datasets were generated or analysed during the current study.

\end{document}